\documentclass[a4paper,11pt]{article}

\usepackage[dvipsnames,table]{xcolor} 
\usepackage[T1]{fontenc}
\usepackage[utf8]{inputenc}
\definecolor{DeepBlue}{RGB}{0, 51, 102}
\usepackage{amsmath, amsthm, amstext, amscd, mathtools}
\usepackage{amssymb}
\let\Bbbk\relax 

\usepackage{newpxtext} % Palatino
\usepackage{newpxmath} % after amssymb
\usepackage[mathscr]{eucal} 
\usepackage[scaled=0.92]{helvet} 
\usepackage{microtype}
\usepackage{geometry}
\usepackage{titlesec}
\titleformat{\section}{\normalfont\sffamily\Large\bfseries}{\thesection.}{0.5em}{}
\titleformat{\subsection}{\normalfont\sffamily\large\bfseries}{\thesubsection.}{0.5em}{}

\usepackage[affil-it]{authblk}

\usepackage{graphicx}
\usepackage{tikz}
\usetikzlibrary{patterns,shapes,decorations.pathmorphing, decorations.pathreplacing,calc,arrows,arrows.meta,cd, trees, positioning, quotes}
\usepackage{tikz-cd}
\usepackage[all]{xy}
\usepackage{caption}
\usepackage{enumerate}
\usepackage{lscape}
\usepackage{comment}
\usepackage{tabularx} 
\usepackage{booktabs} 
\usepackage{longtable}
\tikzset{
    ancestral_tree/.style={
        level 1/.style={sibling distance=8.5cm},
        level 2/.style={sibling distance=4.5cm},
        level 3/.style={sibling distance=2.5cm},
        level 4/.style={sibling distance=1.8cm},
        level distance=2.1cm
    },
    treenode/.style={draw, circle, font=\small, inner sep=1pt, minimum size=24pt},
    leafnode/.style={treenode, fill=gray!20},
    index_label/.style={font=\small, text=blue!80!black},
    every edge/.style = {draw, ->, shorten >=1pt, shorten <=1pt},
    edge label/.style = {font=\scriptsize\sffamily, sloped, midway, above, inner sep=1pt, text=red!80!black}
}

\newtheorem{theorem}{Theorem}[section]

\newtheorem{lemma}[theorem]{Lemma}
\newtheorem{proposition}[theorem]{Proposition}
\newtheorem{definition-theorem}[theorem]{Definition-Theorem}
\newtheorem{definition-proposition}[theorem]{Definition-Proposition}

\theoremstyle{definition}
\newtheorem{definition}[theorem]{Definition}

\newtheorem{remark}[theorem]{Remark}
\newtheorem{example}[theorem]{Example}

\newtheorem{claim}{Claim}
\newtheorem*{claim*}{Claim}
\newtheorem*{setting*}{Setting}

\usepackage[unicode, colorlinks=true, linkcolor=RoyalBlue, citecolor=RoyalBlue, urlcolor=cyan]{hyperref}
\providecommand{\bm}[1]{\boldsymbol{#1}} 
\newcommand{\Z}{\mathbb{Z}}

\renewcommand{\k}{\Bbbk}
\let\orgi\i
\renewcommand{\i}{\boldsymbol{i}}
\renewcommand{\j}{\boldsymbol{j}}

\newcommand{\soc}{\operatorname{soc}\nolimits}

\newcommand{\Hom}{\operatorname{Hom}\nolimits}
\newcommand{\rad}{\operatorname{rad}\nolimits}
\newcommand{\End}{\operatorname{End}\nolimits}
\newcommand{\E}{\operatorname{E}\nolimits}

\newcommand{\RHom}{\mathbf{R}\strut\kern-.2em\operatorname{Hom}\nolimits}

\newcommand{\Image}{\operatorname{Im}\nolimits}

\newcommand{\y}{\vec y}
\newcommand{\x}{\vec x}

\DeclareMathOperator{\moduleCategory}{\mathsf{mod}} \renewcommand{\mod}{\moduleCategory}

\DeclareMathOperator{\proj}{\mathsf{proj}}

\DeclareMathOperator{\ind}{\mathsf{ind}}

\DeclareMathOperator{\thick}{\mathsf{thick}}

\DeclareMathOperator{\add}{\mathsf{add}}

\newcommand{\cut}{\ar@{-}@[|(5)]}

\newcommand{\silt}{\mathsf{silt}}

\newcommand{\tstr}{\mathsf{t\mbox{-}str}}

\newcommand{\Db}{\mathsf{D}^{\mathrm b}}
\newcommand{\Kb}{\mathsf{K}^{\mathrm b}}

\newcommand{\suc}[2]{\operatorname{suc}(#1,#2)}

\numberwithin{equation}{section}

\newcommand{\complex}[1]{P(#1)}
\newcommand{\modu}[1]{\begin{smallmatrix}#1\end{smallmatrix}}
\newcommand{\smat}[1]{\left[\begin{smallmatrix}#1\end{smallmatrix}\right]}


\begin{document}
\title{The preprojective algebra of type $\mathsf{A}_3$ is silting-discrete}
\author{Ryoichi Kase}
\affil{Department of Information Science and Engineering, Okayama University of Science, 1-1 Ridaicho, Kita-ku, Okayama-shi, Okayama 700-0005, Japan\\ \texttt{r-kase@ous.ac.jp}}
\date{}
% \thanks{aaa}
\maketitle
\begin{abstract}
We prove that the preprojective algebra of type $\mathsf{A}_3$ is silting-discrete. 
Specifically, we completely determine the isomorphism classes of the endomorphism algebras of all basic silting objects and explicitly describe their Auslander--Reiten quivers. 
As a consequence, we show that the heart of every bounded $t$-structure on the bounded derived category contains only finitely many indecomposable objects. 
In the Appendix, we also observe that the preprojective algebras of the remaining non-weakly symmetric Dynkin types $\mathsf{A}_n$ ($n \ge 4$), $\mathsf{D}_{2m+1}$ ($m \ge 2$), and $\mathsf{E}_6$ are not silting-discrete.
\end{abstract}

\tableofcontents

\section{Introduction}
The study of derived categories plays a fundamental role in various areas of mathematics,
ranging from algebraic geometry and mathematical physics to representation theory. In the latter field,
the classification of derived equivalence classes of finite-dimensional algebras is a central problem.
Since Rickard demonstrated that derived equivalences are characterized by tilting complexes \cite{Ri1},
this problem essentially reduces to the classification of such complexes.
A powerful tool for this study is mutation.
In the case of symmetric algebras,
mutation is defined via Okuyama--Rickard complexes \cite{O,Ri2}.
In \cite{AI}, Aihara and Iyama established that mutation is
well-defined for silting objects, which were introduced by Keller and Vossieck \cite{KV}.

The notion of silting-discreteness was introduced by Aihara \cite{Ai}.
Silting-discrete algebras are known to satisfy several important properties,
such as silting connectedness, the existence of completions for presilting objects \cite{Ai},
a natural bijection between bounded $t$-structures on the derived category and
silting objects \cite{KV, KY, AMY}, and the contractibility
of the space of Bridgeland stability conditions \cite{PSZ,AMY}.
In weakly symmetric algebras, silting objects coincide with tilting objects \cite{AD}.
Furthermore, a weakly symmetric algebra $A$
is silting-discrete if and only if every algebra
derived equivalent to $A$ is $2$-silt finite \cite{AM}.
This equivalence provides an effective criterion
for verifying silting-discreteness.
Known examples of silting-discrete algebras include representation-finite (weakly)
symmetric algebras \cite{Ai}, preprojective algebras of type $\mathsf{X}$ ($\mathsf{X}=\mathsf{D}_{2n}, \mathsf{E}_7, \mathsf{E}_8$) \cite{AM,AK,AD},
Brauer odd-cycle algebras \cite{AAC}, and contraction algebras \cite{Aug}.
On the other hand, for algebras that are not weakly symmetric, techniques
based on derived equivalences cannot be applied. 
Therefore, the verification of silting-discreteness seems to require more direct approaches.
Examples of such algebras include local algebras,
path algebras of Dynkin type, 
and the preprojective algebra of type $\mathsf{A}_2$ \cite{AI,Ai}.

Although preprojective algebras of general Dynkin type are known to be $2$-silt finite \cite{M} 
and have been expected to be silting-discrete, this question has remained open for the non-weakly 
symmetric types (see, e.g., \cite[Remark 1.6.5]{HW}).
In this paper, we focus on the preprojective algebra of type $\mathsf{A}_3$ and prove that it is 
indeed silting-discrete.
Specifically, we completely determine the isomorphism classes of algebras arising as endomorphism
algebras of silting objects and explicitly describe all of their Auslander--Reiten quivers (Theorem~\ref{theorem:silting_discrete} and Table~\ref{tab:ar_quivers}).
As a consequence, we show that the heart of each bounded $t$-structure contains only finitely many indecomposable objects.
Furthermore, in the Appendix, we observe that the preprojective algebras of the remaining non-weakly symmetric
Dynkin types---namely, $\mathsf{A}_n$ ($n \ge 4$), $\mathsf{D}_{2m+1}$ ($m \ge 2$), and $\mathsf{E}_6$---
are in fact not silting-discrete (Theorem~\ref{thm:not_silting_discrete}).

We make two remarks regarding these results. First, although the preprojective algebra of type $\mathsf{A}_3$
is a representation-finite self-injective algebra, Aihara and Honma \cite{AiH} showed that representation-finite
self-injective algebras are not necessarily silting-discrete. 
Second, the perfect derived category of a derived preprojective algebra associated with a 
Dynkin quiver is known to be silting-discrete \cite{AMY}.

\paragraph{Acknowledgements.}
The author would like to thank Yuya Mizuno for valuable discussions and for kindly 
sharing the AI-generated idea for types $\mathsf{A}_4$ and $\mathsf{A}_n$, 
which led to the results in the Appendix.
The author is also grateful to Takahide Adachi for reading the manuscript and providing helpful comments.
Finally, the author thanks Issei Enomoto for kindly
sharing his independent proof of
Theorem~\ref{thm:not_silting_discrete}.
\paragraph{Use of artificial intelligence (AI).}
In preparing this manuscript, AI (Gemini and ChatGPT) was used for the following purposes:
\begin{itemize}
  \item \textbf{Core idea and observation in the Appendix:} The construction for type $\mathsf{A}_4$ 
  and the suggestion for general type $\mathsf{A}_n$ were provided by AI (and communicated to the author by Yuya Mizuno). 
  The arguments for types $\mathsf{D}_{2m+1}$ and $\mathsf{E}_6$ are also based on the same idea.
  \item \textbf{Language editing:} AI tools were used for English proofreading and editing throughout the manuscript.
  \item \textbf{Typesetting and formatting:} AI tools were used to assist in writing LaTeX code 
  for some of the figures and tables.
\end{itemize}
The author has verified all mathematical statements and proofs and takes full responsibility 
for the content of this paper.
\section{Preliminaries}
In this section, we review the notions of 
silting objects, silting mutation, $t$-structures,
and silting-discreteness. 
Let $\Bbbk$ be an algebraically closed field, 
and let $A$ be a finite-dimensional algebra over $\Bbbk$. 
We denote by $\Kb(\proj A)$ the bounded homotopy category of finite-dimensional projective right $A$-modules.
For a quiver $Q$ and arrows $x \colon i \to j$ and $y \colon j \to k$ in $Q$, we 
denote their composition in the path algebra $\Bbbk Q$ by $xy \colon i \to k$.
For $A = \Bbbk Q / I$, we set $P_i := e_i A$ for each vertex $i$ of $Q$, 
and we identify $\Hom_A(P_j, P_i)$ with $e_i A e_j$ via left multiplication.
\subsection{Silting objects and silting mutation}
In this subsection, we recall the definitions of silting objects and silting mutations.
\begin{definition}
Let $T\in \Kb(\proj A)$.
\begin{enumerate}[{\upshape (1)}]
  \item $T$ is \emph{presilting} if $\Hom_{\Kb(\proj A)}(T,T[i])=0$ for all $i\ge 1$.
  \item $T$ is \emph{silting} if it is presilting and $\thick T=\Kb(\proj A)$, where $\thick T$ is the 
  smallest thick subcategory containing $T$.
  \item $T$ is \emph{tilting} if it is silting and $\Hom_{\Kb(\proj A)}(T,T[i])=0$ for all $i\le -1$. 
\end{enumerate}
\end{definition}
\begin{example}
  $A\in \Kb(\proj A)$ is a tilting object.  
\end{example}
It is known that a tilting object controls derived equivalences.
\begin{theorem}[{\cite{Ri1}}]
  \label{theorem:ri}
  Let $A$ and $B$ be finite-dimensional $\k$-algebras.
  The following statements are equivalent.
  \begin{enumerate}[{\upshape (a)}]
    \item $A$ and $B$ are derived equivalent.
    \item $\Kb(\proj A)$ and $\Kb(\proj B)$ are equivalent as triangulated categories.
    \item There is a tilting object $T\in \Kb(\proj A)$ such that $\End_{\Kb(\proj A)}(T)\cong B$.
  \end{enumerate} 
  Furthermore, for a tilting object $T\in \Kb(\proj A)$,
  there exists a functor $F:\Kb(\proj A)\to \Kb(\proj \End_{\Kb(\proj A)}(T))$
  which induces an equivalence of triangulated categories 
  and satisfies $F(T)\simeq \End_{\Kb(\proj A)}(T)$.  
\end{theorem}
We denote by $\silt A$ the set of (isomorphism classes of) basic silting objects of $A$. 
The silting mutation defined below provides a method for inductively constructing silting objects.
\begin{definition}[{\cite[Theorem~2.31, Proposition~2.33]{AI}}]
  Let $T\in \silt A$ with $T = U\oplus X$.
  Take a minimal left $\add U$-approximation $f:X\to U'$ of $X$ and consider the following triangle:
  \[
  X\xrightarrow{f} U' \xrightarrow{g} Y \xrightarrow{h} X[1].  
  \]
  We call this triangle the \emph{exchange triangle}.
  Then $\mu_X T:= U\oplus Y$ is also a basic silting object, and
  it is called a \emph{left mutation} of $T$ 
  with respect to $X$. Moreover, the mutation 
  $\mu_X T$ is said to be \emph{irreducible} if $X$ 
  is indecomposable.
\end{definition}
For two basic silting objects $T$ and $T'$, we write $T'\le T$ if $\Hom_{\Kb(\proj A)}(T,T'[i])= 0$
for all positive integers $i$. Then the relation $\le$ gives a partial order on $\silt A$ 
(\cite[Theorem 2.11]{AI}). Furthermore, the Hasse quiver of $(\silt A,\le)$ coincides with the 
quiver given by irreducible left mutations (\cite[Theorem 2.35]{AI}).
This quiver is called the \emph{silting quiver} of $A$.
\begin{example}
  \label{example:siltingquiver}
  Let $A$ be the preprojective algebra of type $\mathsf{A}_3$:
  \[
  \xymatrix{1\ar@<1mm>^a[r]&2\ar^{a^\ast}@<1mm>[l]\ar^b@<1mm>[r]&3\ar^{b^\ast}@<1mm>[l]}/\langle aa^\ast,a^\ast a-bb^\ast, b^\ast b\rangle
  \]
  For a sequence of morphisms $f_i:R_{i+1}\to R_i$ ($i=0,1,\dots,k-1$) in $\proj A$, 
  we denote by $P(f_0,\dots,f_{k-1})$ the $(k+1)$-term object $[R_{k} \xrightarrow{f_{k-1}} \cdots \xrightarrow{f_0} R_0]\in \Kb(\proj A)$.  
  For example, $P\left(\left[\begin{smallmatrix}a^\ast & b \end{smallmatrix}\right], \left[\begin{smallmatrix}ab \\ 0\end{smallmatrix}\right]\right)$
  is the following $3$-term object:
 \[
  \xymatrix@R=6pt{
    P_3 \ar[r]^{ab} & P_{1} \ar^{a^\ast }[rd] & \\
                    & P_{3} \ar^{b}[r] & P_2
    }
  \] 
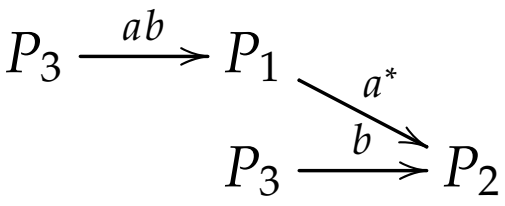
  Figure~\ref{fig:mutation_quiver} illustrates the (irreducible) mutation sequences starting from $A=P_1\oplus P_2\oplus P_3$ of length at most $3$.
  \begin{figure}
    \caption{Examples of silting mutations for the preprojective algebra of type $\mathsf{A}_3$}
    \label{fig:mutation_quiver}
    \centering
  \begin{tikzpicture}[
    % every node/.style={circle, draw},
    level distance=3cm, 
    edge from parent/.style={draw,-{Latex[length=1mm, width=2mm]}},
    grow cyclic, 
    level 1/.style={sibling angle=120}, 
    level 2/.style={sibling angle=60},  
    level 3/.style={sibling angle=40},  
  ]
  \coordinate (nroot) at (0,0);
  \foreach \x in {1,2,3}{
    \coordinate (n1-\x) at ($ (nroot) + ({120*(\x-1)}:1.5) $);
    \foreach \y in {1,2,3}{
      \coordinate (n2-\x-\y) at ($ (n1-\x) + ({120*(\x-1)+60*(\y-2)}:2) $);
      \foreach \z in {1,2,3}{
        \coordinate (n3-\x-\y-\z) at ($ (n2-\x-\y) + ({120*(\x-1)+60*(\y-2)+30*(\z-2)}:2) $);
      }
    }
  }
  \node (o) at (nroot)  {\scalebox{0.4}{$P_1|P_2|P_3$}};

  \node (1) at (n1-1)  {\scalebox{0.4}{$\complex{a^\ast}|P_2|P_3$}};
  \node (1-1) at (n2-1-1)  {\scalebox{0.4}{$\complex{a^\ast a, a^\ast}|P_2|P_3$}};
  \node (1-1-1) at (n3-1-1-1)  {\scalebox{0.4}{$\complex{b^\ast, a^\ast a, a^\ast}|P_2|P_3$}};
  \node (1-1-2) at (n3-1-1-2)  {\scalebox{0.4}{$\complex{a^\ast a, a^\ast}|\complex{a^\ast}[1]|P_3$}};
  \node (1-1-3) at (n3-1-1-3)  {\scalebox{0.4}{$\complex{a^\ast a, a^\ast}|P_2|\complex{b}$}};
  \node (1-2) at (n2-1-2)  {\scalebox{0.4}{$\complex{a^\ast}|\complex{b^\ast a^\ast }|P_3$}};
  \node (1-2-1) at (n3-1-2-1)  {\scalebox{0.4}{$\complex{b^\ast}|\complex{b^\ast a^\ast }|P_3$}};
  \node (1-2-2) at (n3-1-2-2)  {\scalebox{0.4}{$\complex{a^\ast}|\complex{\left[\begin{smallmatrix}b & a^\ast \end{smallmatrix}\right],\left[\begin{smallmatrix}b^\ast a^\ast  \\ 0 \end{smallmatrix}\right]}|P_3$}};
  \node (1-2-3) at (n3-1-2-3)  {\scalebox{0.4}{$\complex{a^\ast}|\complex{b^\ast a^\ast }|P_1[1]$}};
  \node (1-3) at (n2-1-3)  {\scalebox{0.4}{$\complex{a^\ast}|P_2|\complex{b}$}};
  \node (1-3-1) at (n3-1-3-1)  {\scalebox{0.4}{$\complex{a^\ast a, a^\ast}|P_2|\complex{b}$}};
  \node (1-3-2) at (n3-1-3-2)  {\scalebox{0.4}{$\complex{a^\ast}|\complex{\left[\begin{smallmatrix}a^\ast & b \end{smallmatrix}\right]}|\complex{b}$}};
  \node (1-3-3) at (n3-1-3-3)  {\scalebox{0.4}{$\complex{a^\ast}|P_2|\complex{a^\ast a,b}$}};

  \node (2) at (n1-2)  {\scalebox{0.4}{$P_1|\complex{\left[\begin{smallmatrix}a\\ b^\ast \end{smallmatrix}\right]}|P_3$}};
  \node (2-1) at (n2-2-1)  {\scalebox{0.4}{$\complex{b^\ast}|\complex{\left[\begin{smallmatrix}a\\ b^\ast \end{smallmatrix}\right]}|P_3$}};
  \node (2-1-1) at (n3-2-1-1)  {\scalebox{0.4}{$\complex{\left[\begin{smallmatrix}a & 0\\  b^\ast & 0 \end{smallmatrix}\right],\left[\begin{smallmatrix}a^\ast a  \\ b^\ast \end{smallmatrix}\right]}|\complex{\left[\begin{smallmatrix}a\\ b^\ast \end{smallmatrix}\right]}|P_3$}};
  \node (2-1-2) at (n3-2-1-2)  {\scalebox{0.4}{$\complex{b^\ast}|\complex{b^\ast a^\ast }|P_3$}};
  \node (2-1-3) at (n3-2-1-3)  {\scalebox{0.4}{$\complex{b^\ast}|\complex{\left[\begin{smallmatrix}a\\ b^\ast \end{smallmatrix}\right]}|\complex{a}$}};
  \node (2-2) at (n2-2-2)  {\scalebox{0.4}{$P_1|\complex{\left[\begin{smallmatrix}b^\ast a^\ast & 0 \\ 0 & ab \end{smallmatrix}\right],\left[\begin{smallmatrix}a\\ b^\ast \end{smallmatrix}\right]}|P_3$}};
  \node (2-2-1) at (n3-2-2-1)  {\scalebox{0.4}{$\complex{\left[\begin{smallmatrix}b^\ast a^\ast & 0 \end{smallmatrix}\right],\left[\begin{smallmatrix}a\\ b^\ast \end{smallmatrix}\right]}|\complex{\left[\begin{smallmatrix}b^\ast a^\ast & 0 \\ 0 & ab \end{smallmatrix}\right],\left[\begin{smallmatrix}a\\ b^\ast \end{smallmatrix}\right]}|P_3$}};
  \node (2-2-2) at (n3-2-2-2)  {\scalebox{0.4}{$P_1|\complex{\left[\begin{smallmatrix}ab & 0 \\ 0 & b^\ast a^\ast \end{smallmatrix}\right],\left[\begin{smallmatrix}b^\ast a^\ast & 0 \\ 0 & ab \end{smallmatrix}\right],\left[\begin{smallmatrix}a\\ b^\ast \end{smallmatrix}\right]}|P_3$}};
  \node (2-2-3) at (n3-2-2-3)  {\scalebox{0.4}{$P_1|\complex{\left[\begin{smallmatrix}b^\ast a^\ast & 0 \\ 0 & ab \end{smallmatrix}\right],\left[\begin{smallmatrix}a\\ b^\ast \end{smallmatrix}\right]}|\complex{\left[\begin{smallmatrix} 0 & ab \end{smallmatrix}\right],\left[\begin{smallmatrix}a\\ b^\ast \end{smallmatrix}\right]}$}};
  \node (2-3) at (n2-2-3)  {\scalebox{0.4}{$P_1|\complex{\left[\begin{smallmatrix}a\\ b^\ast \end{smallmatrix}\right]}|\complex{a}$}};
  \node (2-3-1) at (n3-2-3-1)  {\scalebox{0.4}{$\complex{b^\ast}|\complex{\left[\begin{smallmatrix}a\\ b^\ast \end{smallmatrix}\right]}|\complex{a}$}};
  \node (2-3-2) at (n3-2-3-2)  {\scalebox{0.4}{$P_1|\complex{ab}|\complex{a}$}};
  \node (2-3-3) at (n3-2-3-3)  {\scalebox{0.4}{$P_1|\complex{\left[\begin{smallmatrix}a\\ b^\ast \end{smallmatrix}\right]}|\complex{\left[\begin{smallmatrix}a & 0\\ b^\ast &0 \end{smallmatrix}\right],\left[\begin{smallmatrix}a^\ast a\\ a \end{smallmatrix}\right]}$}};

  \node (3) at (n1-3)  {\scalebox{0.4}{$P_1|P_2|\complex{b}$}};
  \node (3-1) at (n2-3-1)  {\scalebox{0.4}{$\complex{a^\ast}|P_2|\complex{b}$}};
  \node (3-1-1) at (n3-3-1-1)  {\scalebox{0.4}{$\complex{a^\ast a, a^\ast}|P_2|\complex{b}$}};
  \node (3-1-2) at (n3-3-1-2)  {\scalebox{0.4}{$\complex{a^\ast}|\complex{\left[\begin{smallmatrix}a^\ast & b \end{smallmatrix}\right]}|\complex{b}$}};
  \node (3-1-3) at (n3-3-1-3)  {\scalebox{0.4}{$\complex{a^\ast}|P_2|\complex{a^\ast a,b}$}};
  \node (3-2) at (n2-3-2)  {\scalebox{0.4}{$P_1|\complex{ab}|\complex{b}$}};
  \node (3-2-1) at (n3-3-2-1)  {\scalebox{0.4}{$P_3[1]|\complex{ab}|\complex{b}$}};
  \node (3-2-2) at (n3-3-2-2)  {\scalebox{0.4}{$P_1|\complex{\left[\begin{smallmatrix}a^\ast & b \end{smallmatrix}\right],\left[\begin{smallmatrix}ab  \\ 0 \end{smallmatrix}\right]}|\complex{b}$}};
  \node (3-2-3) at (n3-3-2-3)  {\scalebox{0.4}{$P_1|\complex{ab}|\complex{a}$}};
  \node (3-3) at (n2-3-3) {\scalebox{0.4}{$P_1|P_2|\complex{a^\ast a,b}$}};
  \node (3-3-1) at (n3-3-3-1) {\scalebox{0.4}{$\complex{a^\ast}|P_2|\complex{a^\ast a,b}$}};
  \node (3-3-2) at (n3-3-3-2) {\scalebox{0.4}{$P_1|\complex{b}[1]|\complex{a^\ast a,b}$}};
  \node (3-3-3) at (n3-3-3-3) {\scalebox{0.4}{$P_1|P_2|\complex{a, a^\ast a,b}$}};
  \foreach \x in {1,2,3}{
    \draw[very thick,->] (o)--(\x);
    \foreach \y in {1,2,3}{
        \draw[very thick,->] (\x)--(\x-\y);
        \foreach \z in {1,2,3}{
            \draw[very thick,->] (\x-\y)--(\x-\y-\z);
                % \foreach \w in {1,2,3}{
                %     \draw [edge from parent] (n3-\x-\y-\z)--(n4-\x-\y-\z-\w);
                % }
        }
    }
}
\end{tikzpicture}
\end{figure}
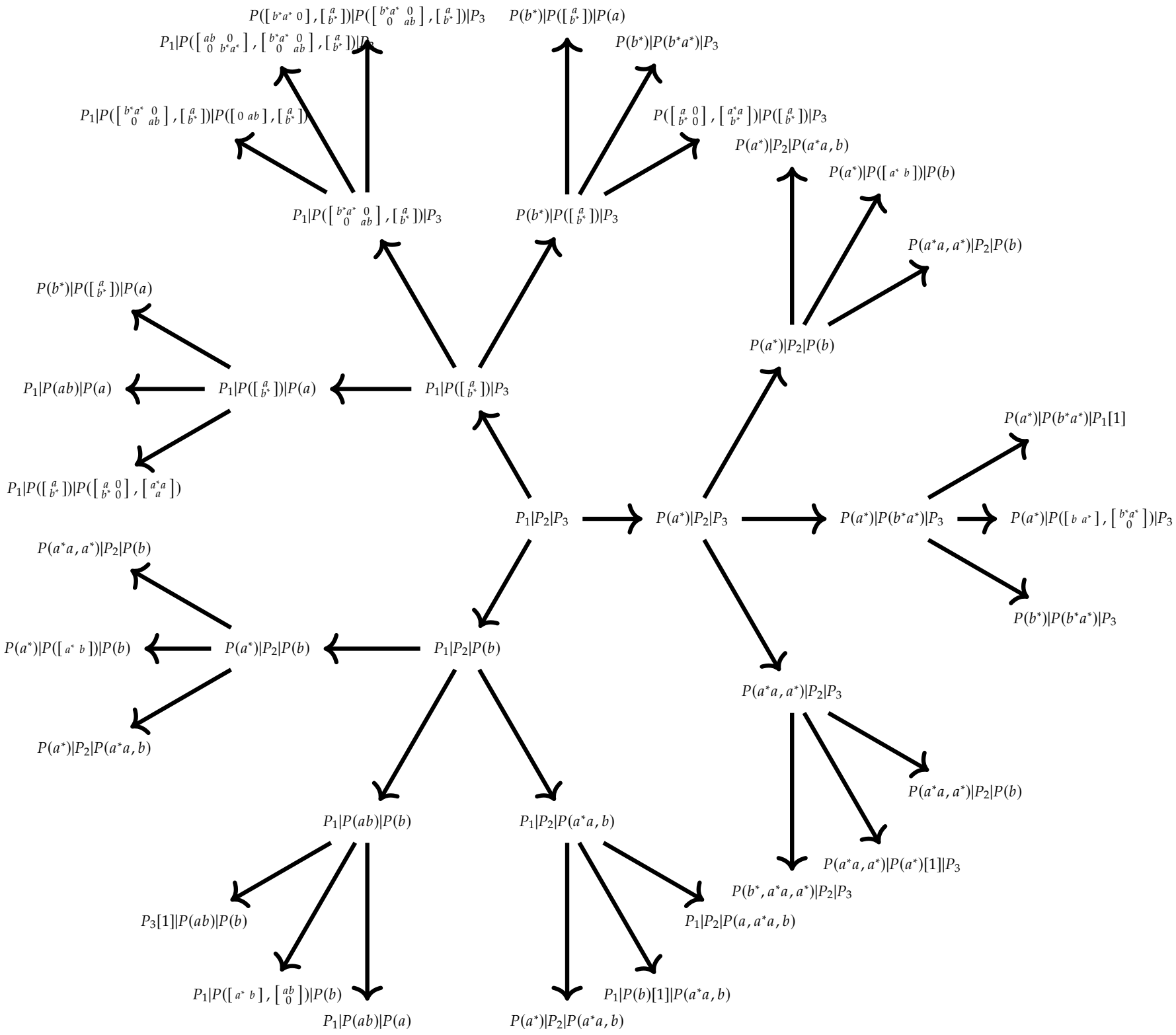
\end{example}  
\subsection{$t$-structures}
In this subsection, we recall the notion of $t$-structures, introduced
by Beilinson--Bernstein--Deligne \cite{BBD}.
Let $\mathsf{D}:=\Db(\mod A)$ be the bounded derived category of $\mod A$. 
\begin{definition}
  Let $(\mathsf{D}^{\le 0}, \mathsf{D}^{\ge 0})$ be a pair of strict full subcategories of $\mathsf{D}$. 
  For an integer $k$, we set $\mathsf{D}^{\le k}:=\mathsf{D}^{\le 0}[-k]$ and $\mathsf{D}^{\ge k}:=\mathsf{D}^{\ge 0}[-k]$.
  \begin{enumerate}[{\upshape (1)}]
    \item The pair $(\mathsf{D}^{\le 0}, \mathsf{D}^{\ge 0})$ is a \emph{$t$-structure} on $\mathsf{D}$ if the following conditions are satisfied. 
    \begin{enumerate}[{\upshape (i)}]
      \item $\mathsf{D}^{\le 0}\subseteq \mathsf{D}^{\le 1}$ and $\mathsf{D}^{\ge 0}\supseteq \mathsf{D}^{\ge 1}$. 
      \item $\Hom_{\mathsf{D}}(\mathsf{D}^{\le 0},\mathsf{D}^{\ge 1})=0$.
      \item For each $X\in \mathsf{D}$, there is a triangle $
            X^{\le 0}\to  X \to X^{\ge 1} \to X^{\le 0}[1]
            $ such that 
            $X^{\le 0}\in \mathsf{D}^{\le 0}$ and $X^{\ge 1}\in \mathsf{D}^{\ge 1}$.
    \end{enumerate}
    \item The $t$-structure $(\mathsf{D}^{\le 0}, \mathsf{D}^{\ge 0})$ is said to be \emph{bounded} if 
          $\mathsf{D}=\bigcup_{k\in \Z} \mathsf{D}^{\le k}=\bigcup_{k\in \Z} \mathsf{D}^{\ge k}$.
          We denote by $\tstr A$ the set of all bounded $t$-structures on $\mathsf{D}$. 
    \item The category $\mathsf{D}^{\le 0}\cap \mathsf{D}^{\ge 0}$ is called the \emph{heart} of the $t$-structure $(\mathsf{D}^{\le 0}, \mathsf{D}^{\ge 0})$.
  \end{enumerate}
\end{definition}
The heart of a $t$-structure is an abelian category (\cite{BBD}).
The following theorem establishes that the module category of the endomorphism algebra of a 
silting object is equivalent to the heart of a bounded $t$-structure.
\begin{theorem}[{\cite[Lemma~5.3, Theorem~6.1]{KY}}]
  \label{theorem:silting_t-str}
  There is an injection $\Psi:\silt A \to \tstr A$ such that 
  the heart of $\Psi(T)$ is equivalent to
  $\mod \End_{\Kb(\proj A)}(T)$.
\end{theorem}

\subsection{Silting-discrete algebras}
In this subsection, we recall the notion of silting-discrete algebras.
For a basic silting object $S$ of $A$ and $k\in \Z_{\ge 1}$,
we define the subset $\silt_S^k A$ of $\silt A$ as follows:
\[
\silt_S^k A:=\{T\in \silt A\mid S\ge T \ge S[k-1]\}
\]
In the rest of this paper, we set $\silt^k A:=\silt_A^k A$.
\begin{definition}
  A finite-dimensional algebra $A$ is \emph{silting-discrete} if
  for any basic silting object $S$, the set $\silt_S^k A$
  is finite for every $k\in \Z_{\ge 1}$.
\end{definition}
\begin{example}
  The following finite-dimensional $\k$-algebras are silting-discrete:
  \begin{itemize}
    \item Local algebras \cite{AI}
  % \cite[Theorem 2.26]{AI})
    \item Representation-finite hereditary algebras \cite{Ai}
    % (see \cite[Example 3.7]{Ai})
    \item Representation-finite symmetric algebras \cite{Ai}
    %(see \cite[Theorem 5.6]{Ai})
    \item Preprojective algebras of type $\mathsf{A}_2$, $\mathsf{D}_{2n}$, $\mathsf{E}_7$, and $\mathsf{E}_8$
    \cite{AI,AM,AK,AD}
  \end{itemize}
  Further examples of silting-discrete algebras can be found in {\cite{AAC,AiH,Aug}}.
\end{example}
For silting-discrete algebras, it is known that every bounded $t$-structure can be obtained from silting objects.
\begin{theorem}[{\cite[Theorem~7.1]{AMY}}]
  \label{theorem:AMY}
  $A$ is silting-discrete if and only if the map $\Psi$ in Theorem~\ref{theorem:silting_t-str}
  is bijective.
\end{theorem}
In this paper, we use the following criterion for silting-discreteness.
\begin{theorem}[{\cite[Theorem~2.4]{AM}}, {\cite[Corollary~2.8]{DIJ}}]
  \label{theorem:criterion_silt_discrete}
  Let $A$ be a finite-dimensional algebra.
  The following statements are equivalent.
  \begin{enumerate}[{\upshape (a)}]
    \item $A$ is silting-discrete.
    \item The set $\silt^2_S A$ is finite for any basic silting object 
    $S$ which is given by iterated irreducible left mutation from $A$.
    \item The set $\silt^2\End_{\Kb(\proj A)}(S)$ is finite for any
    basic silting object $S$ which is given by iterated irreducible left mutation from $A$. 
  \end{enumerate}
\end{theorem}
 \section{Silting-discreteness of preprojective algebras of type $\mathsf{A}_3$}
 Let $A$ be the preprojective algebra of type $\mathsf{A}_3$:
 \[
   \xymatrix{1\ar@<1mm>^a[r]&2\ar^{a^\ast}@<1mm>[l]\ar^b@<1mm>[r]&3\ar^{b^\ast}@<1mm>[l]}/\langle aa^\ast,a^\ast a-bb^\ast, b^\ast b\rangle
 \]
 The main theorem of this paper is the following.
 \begin{theorem}
  \label{theorem:silting_discrete}
  Let $A$ be the preprojective algebra of type $\mathsf{A}_3$.
  \begin{enumerate}[{\upshape (1)}]
    \item The isomorphism classes of the endomorphism algebras of silting objects 
    in $\Kb(\proj A)$ obtained by iterated irreducible left mutations from $A$
    are given in Table~\ref{tab:ar_quivers}.
    \item $A$ is silting-discrete and the isomorphism classes of the endomorphism algebras of 
     silting objects in $\Kb(\proj A)$ are given in Table~\ref{tab:ar_quivers}.
    \item The heart of each bounded $t$-structure of $\Db(\mod A)$ contains only finitely many indecomposable objects.
  \end{enumerate}
  \end{theorem}
\renewcommand{\arraystretch}{2.5}
\begin{longtable}{|>{\centering\arraybackslash}m{1cm}|>{\centering\arraybackslash}m{4.5cm}|>{\centering\arraybackslash}m{8cm}|}

    \caption{Endomorphism algebras and their Auslander--Reiten quivers} \label{tab:ar_quivers} \\
    \hline
    No. & Algebra & Auslander--Reiten Quiver \\ \hline
    \endfirsthead

    \hline
    \multicolumn{3}{|c|}{{\small Table \thetable\ (Continued)}} \\ \hline
    No. & Algebra & Auslander--Reiten Quiver \\ \hline
    \endhead

    \hline
    \endfoot

    \hline
    \endlastfoot
        1&
        \raisebox{-3ex}{$\dfrac{\Bbbk[\xymatrix@1{1\ar@<.5mm>[r]^a & 2\ar^{a^\ast}@<.5mm>[l] \ar@<.5mm>[r]^b & 3\ar^{b^\ast}@<.5mm>[l]}]}{a a^\ast,\, a^\ast a-bb^\ast,\, b^\ast b}$} & 
        \begin{tikzcd}[
         column sep=0.6cm, 
         row sep=0.2cm,    
        ampersand replacement=\&,
        nodes={scale=0.5}, 
        every arrow/.append style={nodes={scale=0.5}}
    ]
                \& \& \& \modu{3\\2\\1} \arrow[dr] \& \& \& \\
                \modu{3} \arrow[dr] \& \& \arrow[ll,dashed]\modu{2\\1} \arrow[ur]\arrow[dr] \& \& \arrow[ll,dashed]\modu{3\\2} \arrow[dr] \& \& \arrow[ll,dashed]\modu{1} \\
                \modu{2\\1 \ 3 \\ 2} \arrow[r] \& \modu{2\\1 \ 3} \arrow[rrrr, dashed, bend left=20] \arrow[ur] \arrow[dr] \& \& \arrow[ll,dashed]\modu{2} \arrow[ur] \arrow[dr] \& \& \arrow[ll,dashed]\modu{1 \ 3\\2} \arrow[ur]\arrow[r]\arrow[dr] \& \modu{2\\1 \ 3 \\ 2} \\
                \modu{1} \arrow[ur] \& \& \arrow[ll,dashed]\modu{2\\3} \arrow[ur] \arrow[dr] \& \& \arrow[ll,dashed]\modu{1\\2} \arrow[ur] \& \& \arrow[ll,dashed]\modu{3} \\
                \& \& \& \modu{1\\2\\3} \arrow[ur] \& \& \& 
        \end{tikzcd}
         \\
        \hline
        2& 
        \raisebox{-3ex}{$\dfrac{\Bbbk[\xymatrix@1{1\ar@<.5mm>[r]^a & 2\ar^{a^\ast}@<.5mm>[l] \ar@<.5mm>[r]^b & 3\ar^{b^\ast}@<.5mm>[l]}]}{a a^\ast,\, ab,\, a^\ast a-bb^\ast,\, b^\ast b}$} & 
            \begin{tikzcd}[
         column sep=0.6cm, 
         row sep=0.2cm,    
        ampersand replacement=\&,
        nodes={scale=0.5}, 
        every arrow/.append style={nodes={scale=0.5}}
    ]
                \& \& \& \modu{3\\2\\1} \arrow[dr] \& \& \& \\
                \modu{3} \arrow[dr] \& \& \arrow[ll,dashed]\modu{2\\1} \arrow[ur]\arrow[dr] \& \& \arrow[ll,dashed]\modu{3\\2} \arrow[dr] \& \& \arrow[ll,dashed]\modu{1} \\
                \modu{2\\1 \ 3 \\ 2} \arrow[r] \& \modu{2\\1 \ 3}\arrow[rrrr, dashed, bend left=20] \arrow[ur] \arrow[dr] \& \& \arrow[ll,dashed]\modu{2} \arrow[ur] \arrow[dr] \& \& \arrow[ll,dashed]\modu{1 \ 3\\2}\arrow[ur]\arrow[r]\arrow[dr] \& \modu{2\\1 \ 3 \\ 2} \\
                \modu{1} \arrow[ur] \& \& \arrow[ll,dashed]\modu{2\\3} \arrow[ur] \& \& \modu{1\\2} \arrow[ur] \& \& \arrow[ll,dashed]\modu{3} 
            \end{tikzcd}
        \\
        \hline
        3&
        \raisebox{-3ex}{$\dfrac{\Bbbk[\xymatrix@1{1\ar^{a}[r] & 2\ar^{b}[r] & 3\ar@/_12pt/_{c}[ll]}]}{abc,\, bca}$} & 
               \begin{tikzcd}[
         column sep=0.6cm, 
         row sep=0.2cm,    
        ampersand replacement=\&,
        nodes={scale=0.5}, 
        every arrow/.append style={nodes={scale=0.5}}
    ]
                \& \& \& \modu{3\\1\\2\\3} \arrow[dr] \& \& \& \\
                \modu{2\\3\\1} \arrow[dr] \& \& \modu{1\\2\\3} \arrow[ur]\arrow[dr] \& \& \arrow[ll,dashed]\modu{3\\1\\2} \arrow[dr] \& \& \modu{2\\3\\1} \\
                \& \modu{2 \\ 3} \arrow[ur] \arrow[dr] \arrow[rrrr, dashed, bend left=20] \& \& \arrow[ll,dashed]\modu{1\\2} \arrow[ur] \arrow[dr] \& \& \arrow[ll,dashed]\modu{3\\1} \arrow[ur]\arrow[dr] \& \\
                \modu{3} \arrow[ur] \& \& \arrow[ll,dashed]\modu{2} \arrow[ur] \& \& \arrow[ll,dashed]\modu{1} \arrow[ur] \& \& \arrow[ll,dashed]\modu{3}
            \end{tikzcd}
       \\    
       \hline
        4&
        \raisebox{-3ex}{$\dfrac{\Bbbk[\xymatrix@1{1\ar^a[r] & 2\ar^b@<.5mm>[r] & 3\ar^{b^\ast}@<.5mm>[l]}]}{bb^\ast,\, b^\ast b}$} & 
               \begin{tikzcd}[
         column sep=0.6cm, 
         row sep=0.2cm,    
        ampersand replacement=\&,
        nodes={scale=0.5}, 
        every arrow/.append style={nodes={scale=0.5}}
    ]
                \& \& \& \modu{3\\2} \arrow[dr] \& \& \arrow[ll,dashed]\modu{1} \& \\
                \modu{3} \arrow[dr] \& \& \arrow[ll,dashed]\modu{2} \arrow[ur]\arrow[dr] \& \& \arrow[ll,dashed]\modu{1\ 3\\2} \arrow[ur]\arrow[dr] \& \& \\
                \& \modu{2\\ 3} \arrow[ur] \arrow[dr] \& \& \arrow[ll,dashed]\modu{1\\2} \arrow[ur] \& \& \arrow[ll,dashed]\modu{3} \& \\
                \& \& \modu{1\\2\\3} \arrow[ur] \& \& \& \& 
            \end{tikzcd}
       \\
       \hline
        5&
        \raisebox{-3ex}{$\dfrac{\Bbbk[\xymatrix@1{1\ar^a[r] & 2\ar^b@<.5mm>[r] & 3\ar^{b^\ast}@<.5mm>[l]}]}{ab,\, bb^\ast}$} & 
               \begin{tikzcd}[
         column sep=0.6cm, 
         row sep=0.2cm,    
        ampersand replacement=\&,
        nodes={scale=0.5}, 
        every arrow/.append style={nodes={scale=0.5}}
    ]
                \& \& \modu{3\\2\\3}  \arrow[dr] \& \& \& \\
                 \&\modu{2\\3} \arrow{ur}\arrow{dr}\&   \& \arrow[ll,dashed]\modu{3\\2} \arrow[dr] \& \& \arrow[ll,dashed] \modu{1} \\
                \modu{3} \arrow[ur] \&  \& \arrow[ll,dashed]\modu{2}\arrow{ur}\arrow{dr}\&  \& \arrow[ll,dashed]\modu{1\ 3\\2}\arrow{ur}\arrow{dr}\&  \\
                 \& \&   \& \modu{1\\ 2}\arrow{ur} \&  \& \arrow[ll,dashed]\modu{3} 
            \end{tikzcd}
       \\
       \hline
        6&
        \raisebox{-3ex}{$\dfrac{\Bbbk[\xymatrix@1{1\ar^a[r] & 2\ar^b@<.5mm>[r] & 3\ar^{b^\ast}@<.5mm>[l]}]}{ab,\, bb^\ast,\, b^\ast b}$} & 
               \begin{tikzcd}[
         column sep=0.6cm, 
         row sep=0.2cm,    
        ampersand replacement=\&,
        nodes={scale=0.5}, 
        every arrow/.append style={nodes={scale=0.5}}
    ]
                \&\modu{3\\2} \arrow{dr}\&  \& \arrow[ll,dashed]\modu{1} \& \& \\
                 \modu{2}\arrow{ur}\arrow{dr}\& \& \arrow[ll,dashed] \modu{1\ 3\\2} \arrow{ur}\arrow{dr}  \&  \& \&  \\
                 \&\modu{1\\2} \arrow{ur} \& \& \arrow[ll,dashed]\modu{3}\arrow{dr} \& \& \arrow[ll,dashed]\modu{2}  \\
                 \& \&   \& \& \modu{2\\3}\arrow{ur} \&  
            \end{tikzcd}
       \\
       \hline
        7&
        \raisebox{-3ex}{$\dfrac{\Bbbk[\xymatrix@1{1 & \ar^{a^\ast}[l]2\ar^b@<.5mm>[r] & 3\ar^{b^\ast}@<.5mm>[l]}]}{bb^\ast,\, b^\ast a^\ast}$} & 
               \begin{tikzcd}[
         column sep=0.6cm, 
         row sep=0.2cm,    
        ampersand replacement=\&,
        nodes={scale=0.5}, 
        every arrow/.append style={nodes={scale=0.5}}
    ]
                \modu{3}\arrow{dr}\& \& \arrow[ll,dashed] \modu{2\\1}  \arrow[dr] \& \& \& \\
                 \&\modu{2\\1\ 3} \arrow{ur}\arrow{dr}\&   \&  \arrow[ll,dashed]\modu{2} \arrow[dr] \& \& \arrow[ll,dashed] \modu{3} \\
                \modu{1} \arrow[ur] \&  \& \arrow[ll,dashed] \modu{2\\3}\arrow{ur}\arrow{dr}\&  \& \arrow[ll,dashed] \modu{3\\2}\arrow{ur}\&  \\
                 \& \&   \& \modu{3\\2\\ 3}\arrow{ur} \&  \&  
            \end{tikzcd}
       \\
       \hline
        8&
        \raisebox{-3ex}{$\dfrac{\Bbbk[\xymatrix@1{1 & \ar^{a^\ast}[l]2\ar^b@<.5mm>[r] & 3\ar^{b^\ast}@<.5mm>[l]}]}{bb^\ast,\, b^\ast b}$} & 
               \begin{tikzcd}[
         column sep=0.6cm, 
         row sep=0.2cm,    
        ampersand replacement=\&,
        nodes={scale=0.5}, 
        every arrow/.append style={nodes={scale=0.5}}
    ]
                \& \& \& \modu{3\\2\\1} \arrow[dr] \& \&  \& \\
                \modu{3} \arrow[dr] \& \& \arrow[ll,dashed] \modu{2\\1} \arrow[ur]\arrow[dr] \& \& \arrow[ll,dashed] \modu{3\\2} \arrow[dr] \& \& \\
                \& \modu{2\\ 1\ 3} \arrow[ur] \arrow[dr] \& \& \arrow[ll,dashed] \modu{2} \arrow[ur] \& \& \arrow[ll,dashed] \modu{3} \& \\
                \modu{1}\arrow{ur}\& \& \arrow[ll,dashed]\modu{2\\3} \arrow[ur] \& \& \& \& 
            \end{tikzcd}
       \\
       \hline
        9&
        \raisebox{-3ex}{$\dfrac{\Bbbk[\xymatrix@1{1 & \ar^{a^\ast}[l]2\ar^b@<.5mm>[r] & 3\ar^{b^\ast}@<.5mm>[l]}]}{bb^\ast,\, b^\ast a^\ast,\, b^\ast b}$} & 
               \begin{tikzcd}[
         column sep=0.6cm, 
         row sep=0.2cm,    
        ampersand replacement=\&,
        nodes={scale=0.5}, 
        every arrow/.append style={nodes={scale=0.5}}
    ]
                \&\modu{3\\2} \arrow{dr}\&  \&  \& \& \\
                 \modu{2}\arrow{ur}\& \& \arrow[ll,dashed]\modu{3} \arrow{dr}  \&  \& \arrow[ll,dashed]\modu{2\\1}\arrow{dr}\&  \\
                 \& \& \& \modu{2\\1\ 3}\arrow{ur}\arrow{dr} \& \& \arrow[ll,dashed]\modu{2}  \\
                 \& \&  \modu{1}\arrow{ur} \& \&\arrow[ll,dashed] \modu{2\\3}\arrow{ur} \&  
            \end{tikzcd}
       \\
       \hline
        10&
        \raisebox{-3ex}{$\dfrac{\Bbbk[\xymatrix@1{1 & 2\ar^b@<.5mm>[r] & 3\ar^{b^\ast}@<.5mm>[l]}]}{bb^\ast}$} & 
               \begin{tikzcd}[
         column sep=0.6cm, 
         row sep=0.2cm,    
        ampersand replacement=\&,
        nodes={scale=0.5}, 
        every arrow/.append style={nodes={scale=0.5}}
    ]
                \modu{1}\& \& \modu{3\\2\\3}  \arrow[dr] \& \&  \\
                 \&\modu{2\\3} \arrow{ur}\arrow{dr}\&   \& \arrow[ll,dashed]\modu{3\\2} \arrow[dr] \&  \\
                \modu{3} \arrow[ur] \&  \& \arrow[ll,dashed]\modu{2}\arrow{ur}\&  \& \arrow[ll,dashed]\modu{3}  \\
            \end{tikzcd}
       \\
       \hline
        11&
        \raisebox{-3ex}{$\dfrac{\Bbbk[\xymatrix@1{1 & 2\ar^b@<.5mm>[r] & 3\ar^{b^\ast}@<.5mm>[l]}]}{bb^\ast,\ b^\ast b}$} & 
               \begin{tikzcd}[
         column sep=0.6cm, 
         row sep=0.2cm,    
        ampersand replacement=\&,
        nodes={scale=0.5}, 
        every arrow/.append style={nodes={scale=0.5}}
    ]
                \modu{1}\& \&  \& \&  \\
                 \&\modu{2\\3} \arrow{dr}\&   \& \modu{3\\2} \arrow[dr] \&  \\
                \modu{3} \arrow[ur] \&  \& \arrow[ll,dashed]\modu{2}\arrow{ur}\&  \& \arrow[ll,dashed]\modu{3}  \\
            \end{tikzcd}
       \\
       \hline
        12&
        $\Bbbk[\xymatrix@1{1\ar^a[r] & 2\ar^b[r] & 3}]$ & 
               \begin{tikzcd}[
         column sep=0.6cm, 
         row sep=0.2cm,    
        ampersand replacement=\&,
        nodes={scale=0.5}, 
        every arrow/.append style={nodes={scale=0.5}}
    ]
                 \& \& \modu{1\\2\\3}  \arrow[dr] \& \&  \\
                 \&\modu{2\\3} \arrow{ur}\arrow{dr}\&   \& \arrow[ll,dashed]\modu{1\\2} \arrow[dr] \&  \\
                \modu{3} \arrow[ur] \&  \& \arrow[ll,dashed]\modu{2}\arrow{ur}\&  \& \arrow[ll,dashed]\modu{1}  \\
            \end{tikzcd}
       \\
       \hline
        13&
        \raisebox{0ex}{$\dfrac{\Bbbk[\xymatrix@1{1\ar^a[r] & 2\ar^b[r] & 3}]}{ab}$} & 
               \begin{tikzcd}[
         column sep=0.6cm, 
         row sep=0.2cm,    
        ampersand replacement=\&,
        nodes={scale=0.5}, 
        every arrow/.append style={nodes={scale=0.5}}
    ]
                \&\modu{2\\3} \arrow{dr}\&   \& \modu{1\\2} \arrow[dr] \&  \\
                \modu{3} \arrow[ur] \&  \& \arrow[ll,dashed]\modu{2}\arrow{ur}\&  \& \arrow[ll,dashed]\modu{1}  \\
            \end{tikzcd}
       \\
       \hline
        14&
        $\Bbbk[\xymatrix@1{1 & 2\ar^b[r] & 3}]$ & 
               \begin{tikzcd}[
         column sep=0.6cm, 
         row sep=0.2cm,    
        ampersand replacement=\&,
        nodes={scale=0.5}, 
        every arrow/.append style={nodes={scale=0.5}}
    ]
                \&\modu{2\\3} \arrow{dr}\&   \& \&  \\
                \modu{3} \arrow[ur] \&  \& \arrow[ll,dashed]\modu{2}\&  \& \modu{1}  \\
            \end{tikzcd}
       \\
        \hline
        15&
        $\Bbbk[\xymatrix@1{1 & 2 & 3}]$ & 
               \begin{tikzcd}[
         column sep=0.6cm,
         row sep=0.2cm,   
        ampersand replacement=\&,
        nodes={scale=0.5},
        every arrow/.append style={nodes={scale=0.5}}
    ]
                \modu{3}  \&  \& \modu{2}\&  \& \modu{1}  \\
            \end{tikzcd}
       \\
    \end{longtable}
 Let $\mathcal{E}$ be the class of algebras isomorphic to one of the algebras listed in Table~\ref{tab:ar_quivers}.
 \subsection{Notations}
  Let $(X,Y,Z)\in \ind \Kb(\proj A)\times \ind \Kb(\proj A) \times \ind \Kb(\proj A)$
 be a triple such that $X\oplus Y\oplus Z\in \silt A$.
 Consider an exchange triangle
 \[
 X \to E \to X' \to X[1]. 
 \] 
 Then we define $\mu_1(X,Y,Z)=(X',Y,Z)$. Similarly, we define $\mu_{2}(X,Y,Z)$ and $\mu_3(X,Y,Z)$.
 Further, for a sequence $\i=i_1i_2\cdots i_\ell$, we set
 \[
 \mu_{\i}(X,Y,Z):=\mu_{i_\ell}\cdots\mu_{i_1}(X,Y,Z).
 \]
 In the rest of this paper, 
 we write $T(\i)=T(i_1i_2\cdots i_\ell)=X_1\oplus X_2 \oplus X_3$ if $\mu_{\i}(P_1,P_2,P_3)=(X_1,X_2,X_3)$. 
 Furthermore, we set 
 \[
 \E(\i):=\End_{\Kb(\proj A)}(T(\i)).
 \]

 For sequences $\i=i_1\cdots i_\ell$ and $\j=j_1\cdots j_k$, 
 we denote by $\i\ast \j$ the
 concatenation $i_1\cdots i_\ell j_1\cdots j_k$ of $\i$ and $\j$.  
 The concatenation of three or more sequences is defined similarly.
 Furthermore, $i^k$ denotes the sequence consisting of $k$ consecutive repetitions of $i$.
\subsection{Outline of the proof}
In this subsection, we give the outline of the proof.
% Since statements (2) and (3) follow from (1), it is sufficient to show (1). 
We observe that statements (2) and (3) follow from (1).
Indeed, assume (1). Since every algebra $E \in \mathcal{E}$ in Table~\ref{tab:ar_quivers} 
is representation-finite, the set $\silt^2 E$ is finite, and hence $A$ is silting-discrete by 
Theorem~\ref{theorem:criterion_silt_discrete}.
Moreover, for any $S \in \silt A$, there exists $m \in \Z$ such that $S[m] \le A$.
By the silting-discreteness of $A$, the interval $\{T \in \silt A \mid A \ge T \ge S[m]\}$ is finite. 
In particular, $S[m]$ is obtained from $A$ by iterated irreducible left mutations.
Therefore, $\End_{\Kb(\proj A)}(S) \cong \End_{\Kb(\proj A)}(S[m]) \in \mathcal{E}$, which proves (2).
By Theorem~\ref{theorem:silting_t-str}, Theorem~\ref{theorem:AMY}, and (2), 
the heart of every bounded $t$-structure on $\Db(\mod A)$ is equivalent to 
$\mod E$ for some $E \in \mathcal{E}$. 
This shows (3).

Therefore, it is sufficient to show (1).
First, we remark that each algebra in the class $\mathcal{E}$ is isomorphic to the 
endomorphism algebra of some silting object in $\Kb(\proj A)$.
Specifically, let $E_i$ denote the algebra corresponding to No. $i$ in Table~\ref{tab:ar_quivers}. 
Then, $E_1$ is $A$ itself, $E_2, E_3, E_4, E_5, E_6, E_8$, and $E_9$ are shown to be isomorphic 
to the algebras appearing in Table~\ref{table:silted_length3}. 
For the remaining cases, we have isomorphisms $E_7 \cong \E(3331)$ (Subsection~\ref{subsect:3331}), 
$E_{10} \cong \E(3333)$ (Subsection~\ref{subsect:3333}), $E_{11} \cong \E(3322)$ (Subsection~\ref{subsect:3322}), 
$E_{12} \cong \E(33312)$ (Subsection~\ref{subsect:3331}), $E_{13} \cong \E(32223)$ (Subsection~\ref{subsect:3222}),
$E_{14} \cong \E(333122)$ (Subsection~\ref{subsect:3331}), $E_{15}\cong \E(3331122)$ (Subsection~\ref{subsect:3331}). 
% follow from Subsections~\ref{subsect:3331}, \ref{subsect:3333}, \ref{subsect:3322}, 
% \ref{subsect:3331}, \ref{subsect:3222}, and \ref{subsect:3331}, respectively.

Next, let $\i$ be a sequence of length $\ell$.
We show that $\E(\i)=\End_{\Kb(\proj A)}(T(\i))\in \mathcal{E}$
by using induction on $\ell$.
Before proceeding with the proof, 
  it is important to note that the endomorphism algebra of any tilting object is
  isomorphic to $A$ itself. 
  This result is obtained in \cite{AM}, and by combining this result with Theorem~\ref{theorem:ri},
  the following claim holds.
  \begin{itemize}
    \item Assume that $T(\i)$ is a tilting object and $\j$ is a sequence of length $\ell$ of $\{1,2,3\}$.
     Then there is a sequence $\j'$ of length $\ell$ such that $\E(\i\ast \j)\cong \E(\j')$. 
    Furthermore, if $\i$ is either $2$ or $31$, 
    then $T(\i)$ is a tilting object, and $\j'$ can be taken as $\j$.
    In particular, $T(312)$ is also a tilting object.
  \end{itemize}
   This observation is crucial for our inductive argument. Specifically, it implies that any mutation 
   sequence passing through a tilting object can be effectively reset or shortened.

  If $\ell= 0$, then $\E(\i)\cong A\in \mathcal{E}$.
    Assume that $\ell \ge 1$. Since $T(2)$ is a tilting object and $\E(\i)\cong \E(\nu \i)$
  ($\nu \i$ is the sequence obtained by swapping  $1$ and $3$ in $\i$), 
  we may assume that $\i$ is a sequence starting with $3$. Furthermore, since $T(31)$ 
  is a tilting object, we may assume that
  $\i$ does not start with $31$. 
  For $\ell\le 3$, we have Table~\ref{table:silted_length3} and we can check that 
  $\E(\i)\cong \Bbbk Q(\i)/I(\i)\in \mathcal{E}$.
\begin{table}[h]
\centering
\caption{The endomorphism algebras $\E(\i)=\Bbbk Q(\i)/I(\i)$ of silting objects $T(\i)$.}
\label{table:silted_length3}
\small
\renewcommand{\arraystretch}{1.5} 
\setlength{\tabcolsep}{10pt}

\begin{tabular}{l l c l}
    \toprule
    $\i$ & $T(\i)$ & $Q(\i)$ & $I(\i)$ \\ 
    \midrule

    $(3)$ & \scalebox{0.7}{$P_1 \oplus P_2 \oplus P(b)$} & 
    \scalebox{0.7}{$\xymatrix{1\ar@<1mm>^a[r]&2\ar^{a^\ast}@<1mm>[l]\ar^b@<1mm>[r]&3\ar^{b^\ast}@<1mm>[l]}$} & 
    \scalebox{0.7}{$ab,aa^\ast,a^\ast a-bb^\ast,b^\ast b$} \\ 
    \addlinespace[20pt] 

    $(33)$ & \scalebox{0.7}{$P_1 \oplus P_2 \oplus P(a^\ast a,b)$} & 
    \scalebox{0.7}{$\xymatrix{1\ar@/_18pt/^{c^\ast}[rr]&2\ar^{a^\ast}@<1mm>[l]&3\ar^{b^\ast}@<1mm>[l]}$} & 
    \scalebox{0.7}{$b^\ast a^\ast c^\ast,c^\ast b^\ast a^\ast$} \\ 
    \addlinespace[20pt]

    $(32)$ & \scalebox{0.7}{$P_1 \oplus P(ab) \oplus P(b)$} & 
    \scalebox{0.7}{$\xymatrix{1&2\ar^{a^\ast}@<1mm>[l]\ar^b@<1mm>[r]&3\ar^{b^\ast}@<1mm>[l]}$} & 
    \scalebox{0.7}{$bb^\ast, b^\ast b$} \\ 
    % \midrule 

    $(333)$ & \scalebox{0.7}{$P_1 \oplus P_2 \oplus \complex{a,a^\ast a,b}$} & 
    \scalebox{0.7}{$\xymatrix{1\ar@<1mm>^a[r]&2\ar^{a^\ast}@<1mm>[l]&3 \ar@/_18pt/^{c}[ll]}$} & 
    \scalebox{0.7}{$aa^\ast, ca$} \\ 
    \addlinespace[20pt]

    $(332)$ & \scalebox{0.7}{$P_1 \oplus P(b)[1] \oplus P(a^\ast a, b)$} & 
    \scalebox{0.7}{$\xymatrix{1\ar@/_18pt/^{c^\ast}[rr]&2\ar^b@<1mm>[r]&3\ar@/_18pt/^{c}[ll]}$} & 
    \scalebox{0.7}{$bc, cc^\ast , c^\ast c$} \\ 
    \addlinespace[20pt]

    $(331)$ & \scalebox{0.7}{$T(313)$} & 
    \scalebox{0.7}{---} & 
    \scalebox{0.7}{---} \\ 
    \addlinespace[20pt]

    $(323)$ & \scalebox{0.7}{$T(232)$} & 
    \scalebox{0.7}{---} & 
    \scalebox{0.7}{---} \\ 
    \addlinespace[20pt]

    $(322)$ & \scalebox{0.7}{$P_1\oplus P\left(\left[\begin{smallmatrix}a^\ast & b \end{smallmatrix}\right], \left[\begin{smallmatrix}ab \\ 0\end{smallmatrix}\right]\right)\oplus P(b)$} & 
    \scalebox{0.7}{$\xymatrix{1&2\ar^b@<1mm>[r]&3\ar@<1mm>^{b^\ast} [l]\ar@/_18pt/^{c}[ll]}$} & 
    \scalebox{0.7}{$bb^\ast, bc, b^\ast b$} \\ 
    \addlinespace[20pt]

    $(321)$ & \scalebox{0.7}{$P_3[1] \oplus P(ab) \oplus P(b)$} & 
    \scalebox{0.7}{$\xymatrix{1\ar@<1mm>^a[r]&2\ar^b@<1mm>[r]&3\ar^{b^\ast}@<1mm>[l]}$} & 
    \scalebox{0.7}{$bb^\ast, b^\ast b$} \\ 
    \bottomrule
\end{tabular}
\end{table}
   % appears in table~\ref{table:silted}.
 Therefore, it is sufficient to check the following claim.
 \begin{claim}
  \label{claim:induction_step}
  Assume that $\i$ starts with one of the following: 
 \[
 (3333),\ (3332),\ (3331),\ (3323),\ (3322),\ (3321),\ (3223),\ (3222),\ (3221),\ (3213),\ (3212),\ (3211)   
 \]
  Then one of the following statements holds:
 \begin{enumerate}[{\upshape (a)}]
  \item $\E(\i)\in \mathcal{E}$.
  \item There exists a sequence $\i'$ shorter than $\i$ such that
   $e \E(\i')e\times (1-e)\E(\i')(1-e)\cong \E(\i)$ holds for some idempotent $e$ of $\E(\i')$
   satisfying $e \E(\i') (1-e) = 0$.   
 \end{enumerate}   
 \end{claim}
  The details of the proof will be presented in the next section.
 \begin{remark}
  If $E\in \mathcal{E}$ and $e$ is an idempotent of $E$
  satisfying $e E (1-e) =0$, then $e Ee\times (1-e)E(1-e)$ is also in $\mathcal{E}$.
 \end{remark}
 % The complex $W$ is defined as follows:
% \[
% W = \complex{\left[\begin{smallmatrix}a^\ast a & b \end{smallmatrix}\right],\left[\begin{smallmatrix}a^\ast & b \\ 0 & 0\end{smallmatrix}\right],\left[\begin{smallmatrix}ab\\ 0 \end{smallmatrix}\right]} 
% =\xymatrix@R=10pt@C=30pt{
%    P_3 \ar[r]^{ab} & P_{1} \ar[dr]^{a^\ast} & \\
%    & P_{3} \ar[r]^{b} & P_2 \ar[dr]^{a^\ast a} & \\
%    & & P_3 \ar[r]^{b} & P_2
% }
% \]
\subsection{Key lemmas}
In this subsection, we provide some lemmas that will be used in the proof of Claim~\ref{claim:induction_step}.
For an object $U \in \Kb(\proj A)$, we set
\[
 {}^{\perp}U := \{X \in \Kb(\proj A) \mid \Hom_{\Kb(\proj A)}(X, U) = 0\}
 \quad \text{and} \quad
 U^{\perp} := \{X \in \Kb(\proj A) \mid \Hom_{\Kb(\proj A)}(U, X) = 0\}.
\]
\begin{lemma}
  \label{lemma:mutation_phiu}
Let $T=U\oplus M\in \silt A$, let $X$ be an indecomposable direct summand of $M$, and let $\mu_X T=U\oplus M'$. 
If $M\in \bigcap_{t\in \Z} {}^{\perp}U[t]$, then $M'\in \bigcap_{t\in \Z} {}^{\perp}U[t]$. 
In addition, if $M$ also belongs to $U^\perp$, then so does $M'$.
\end{lemma}
\begin{proof}
Assume that $M\in \bigcap_{t\in \Z} {}^{\perp}U[t]$. Consider an exchange triangle
\[
X \xrightarrow{f} E \to X' \to X[1],
\]
where $f$ is a minimal left $\add(T/X)$-approximation. 
Since $\Hom_{\Kb(\proj A)}(X, U[t]) = 0$ for all $t \in \Z$, the minimality of $f$ 
implies that $E$ has no indecomposable direct summands from $\add U$. 
Thus, $E \in \add(M/X) \subseteq \add M$.
Applying $\Hom_{\Kb(\proj A)}(-,U[t])$, we have the following exact sequence:
\[
  0=\Hom_{\Kb(\proj A)}(X[1],U[t])\to \Hom_{\Kb(\proj A)}(X',U[t]) \to \Hom_{\Kb(\proj A)}(E,U[t])=0.
\]
Hence, we have $M' \in \bigcap_{t\in \Z} {}^{\perp}U[t]$. 

Assume that  $M\in U^\perp$. $\Hom_{\Kb(\proj A)}(U,-)$ induces the following exact sequence:  
\[
  0=\Hom_{\Kb(\proj A)}(U,E)\to \Hom_{\Kb(\proj A)}(U,X') \to \Hom_{\Kb(\proj A)}(U,X[1])=0
\]
This shows $M' \in U^{\perp}$.
\end{proof}  

For a basic algebra $A$ and an idempotent $e$ of $A$, we set
\[
A_e:=eAe \times (1-e)A(1-e).
\]
This construction is motivated by the following situation: 
given a silting object $T = U \oplus M$, we may want to focus 
on the endomorphisms of each summand separately. In the endomorphism algebra $\End(T)$, 
the idempotent $e$ corresponding to $U$ allows us to decompose $\End(T)$ into its diagonal parts, 
effectively removing the morphisms between $U$ and $M$. 
Note that this operation includes the trivial cases where $e=1$ or $e=0$, 
which correspond to taking the whole algebra.

For $T\in \silt A$ and $l\in \Z_{\ge 0}$, we define $\suc{T}{l}$ as follows:
\[
  \suc{T}{l}:=\{S\in \silt A\mid \text{$S$ is obtained from $T$ by applying a sequence of $l$ irreducible mutations}\}
\]
\begin{lemma}
\label{lemma:mutation_reduced}
Let $U$ be an indecomposable partial silting object
and $T=U\oplus M\in \silt A$.
\begin{enumerate}[{\upshape (1)}]
\item If $M\in \left(\bigcap_{t\in \Z} {}^{\perp}U[t]\right)$, then $U\oplus M[s]\in \silt A$ for all $s\in \mathbb{Z}_{\ge 0}$.
Furthermore, if $\mu_X (U\oplus M)=U\oplus M'$, then $\mu_{X[s]} (U\oplus M[s])=U\oplus M'[s]$ holds for each indecomposable direct summand $X$ of $M$.  
\item If $M\in \left(\bigcap_{t\in \Z} {}^{\perp}U[t]\right) \cap U^{\perp}$, then 
$\mu_U \mu_X T = \mu_X \mu_U T$ and $U[1]\in \add \mu_U \mu_X T$ 
hold for each indecomposable direct summand $X$ of $M$.
\item Assume that $M\in \bigcap_{t\in \Z} {}^{\perp}U[t]$ and $T':=U\oplus M[-1]\in \silt A$.
If $S\in \suc{T}{l}$, then there are $l'\le l$ and $S'\in \suc{T'}{l'}$
such that
\[
\End_{\Kb(\proj A)}(S)\cong \End_{\Kb(\proj A)}(S')_e
\]
holds for some idempotent $e$ of $\End_{\Kb(\proj A)}(S')$ satisfying 
$e\End_{\Kb(\proj A)}(S')(1-e)=0$.
\end{enumerate}
\end{lemma}
\begin{proof}
  (1).
  Since $M\in \bigcap_{t\in \Z} {}^{\perp}U[t]$, we have 
  \[
  \Hom_{\Kb(\proj A)} (M[s],U[t])=0\text{ for each $t\in \mathbb{Z}$}.
  \]
  Since $U\oplus M\in \silt A$, we have 
  \[
  \Hom_{\Kb(\proj A)} (U,M[s+t])=0\text{ for each $t\in \mathbb{Z}_{\ge 1}$}\text{ and }\thick (U\oplus M[s])=\thick (U\oplus M)=\Kb(\proj A).
  \]
  Therefore, we have 
  \[
  U\oplus M[s]\in \silt A \text{ for each $s\in \mathbb{Z}_{\ge 0}$}.
  \]

  Put $T=U\oplus X\oplus Y$ and $\mu_X T= U\oplus X'\oplus Y$.
  By Lemma~\ref{lemma:mutation_phiu}, we have $X,Y,X'\in \bigcap_{t\in \Z} {}^{\perp}U[t]$.
  Let $f$ be a minimal left $\add Y$-approximation of $X$.
  Since $\Hom_{\Kb(\proj A)}(X,U)=0$ (resp. $\Hom_{\Kb(\proj A)}(X[s],U)=0$), 
  $f$ is a minimal left $\add (U\oplus Y)$-approximation (resp. $f[s]$ is a minimal 
  left $\add (U\oplus Y[s])$-approximation) of $X$ (resp. $X[s]$).
  Then $X'$ is the cone of $f$ and $X'[s]$ is the cone of $f[s]$. In particular, we have 
  \[
  \mu_{X[s]} (U\oplus M[s]) \simeq U\oplus X'[s]\oplus Y[s]\simeq U\oplus M'[s].
  \]
  This shows the assertion (1).

  (2). Put $T=U\oplus X\oplus Y$ and $\mu_X T= U\oplus X'\oplus Y$.
  By Lemma~\ref{lemma:mutation_phiu}, we have $X,Y,X'\in \left(\bigcap_{t\in \Z} {}^{\perp}U[t]\right) \cap U^{\perp}$.
  Let $f$ be a minimal left $\add Y$-approximation of $X$.
  Since $\Hom_{\Kb(\proj A)}(X,U)=0$ (resp. $\Hom_{\Kb(\proj A)}(X,U[1])=0$), 
  $f$ is a minimal left $\add (U\oplus Y)$-approximation (resp. $\add (U[1]\oplus Y)$-approximation) of $X$.
  Then $X'$ is the cone of $f$, and we have 
  \[
  \mu_U T = U[1]\oplus X\oplus Y,\ \mu_X \mu_U T =  U[1]\oplus X'\oplus Y = \mu_U \mu_X T.
  \]
  This shows the assertion (2).

  (3). Take a path of silting mutations
  \[
    T=T_0 \to T_1 \to \cdots \to T_l =S,
  \]
  and define $j:=\mathrm{max}\{i\in \{0,\dots, l\}\mid \text{$U$ is a direct summand of $T_i$}\}$.
  For $0\le i \le j-1$, we denote by $X_i(\not\simeq U)$ the direct summand of $T_i$ such that $\mu_{X_i}T_i=T_{i+1}$.
  We write
  \[
  % T_i\simeq U\oplus M_i \simeq U \oplus X_i \oplus Y_i.
  T_i\simeq U\oplus M_i \quad (0\le i \le j), \quad M_i \simeq X_i \oplus Y_i \quad (0\le i \le j-1).
  \]
  Since $M\in \bigcap_{t\in \Z} {}^{\perp}U[t]$ and $U\oplus M[-1]\in \silt A$, we have
  $M \in  \left(\bigcap_{t\in \Z} {}^{\perp}U[t]\right) \cap U^{\perp}$. 
  Therefore, by Lemma~\ref{lemma:mutation_phiu}, 
  we have $M_i\in \left(\bigcap_{t\in \Z} {}^{\perp}U[t]\right) \cap U^{\perp}$ for each $i\in \{0,1,\dots,j\}$.
  
  For each $0 \le i \le j-1$, let $f_i$ be a minimal left $\add(U\oplus Y_i)$-approximation of $X_i$.
  Then $f_i[-1]$ is a minimal left $\add (U\oplus Y_i[-1])$-approximation of
  $X_i[-1]$. 
  Hence, we have a path
  \[
  T'\to U\oplus M_1[-1] \to \cdots \to U\oplus M_j[-1].
  \] 
  
  Assume that $U$ is a direct summand of $S$. In this case, we have $j=l$.
  Let $S'=U\oplus M_l[-1]$
  and $e=(S'\xrightarrow{p} U \xrightarrow{i} S')$, where $p$ is  
  the canonical projection and $i$ is the canonical injection.
  Then we have $S=U\oplus M_{l}$, $S'\in \suc{T'}{l}$, and
  \[
  \End_{\Kb(\proj A)}(S)\cong \End_{\Kb(\proj A)}(U)\times \End_{\Kb(\proj A)}(M_l) 
  \cong \End_{\Kb(\proj A)}(S')_{e}. 
  \]
  Furthermore, by $M_l\in \bigcap_{t\in \Z} {}^{\perp}U[t]$,
  we have 
  \[
  e\End_{\Kb(\proj A)}(S') (1-e)\simeq \Hom_{\Kb(\proj A)}(M_l[-1],U)=0.
  \]

  Assume that $U$ is not a direct summand of $S$.
  In this case, $j+1\le l$, $T_{j+1}\simeq U[1]\oplus M_j$, and
  we have a path
  \[
  \begin{aligned}
    T'\to U\oplus M_1[-1] \to \cdots & \to U\oplus M_j[-1] \\
     & \simeq (U[1]\oplus M_j)[-1]\\
     & \simeq T_{j+1}[-1] \to T_{j+2}[-1] \to \cdots \to T_l[-1].
  \end{aligned}  
  \]
  Therefore, we can take $S'=S[-1]=T_{l}[-1]\in \suc{T'}{l-1}$ and $e=1$.
\end{proof}
 \section{Proof of Claim~\ref{claim:induction_step}} 
 In this section, we prove Claim~\ref{claim:induction_step}.
Throughout this section, 
when we represent the endomorphism algebra $\E(\i)$ of the silting object $T(\i)=U_1\oplus U_2\oplus U_3$
by a quiver with relations, we fix the following correspondence: 
each vertex $i \in \{1, 2, 3\}$ of the quiver corresponds to the direct summand $U_i$. 
More precisely, the primitive idempotent $e_i$ at vertex $i$ is identified with 
the projection onto $U_i$ (i.e., the composition $T(\i) \to U_i \to T(\i)$). 
Consequently, the space $e_i \E(\i) e_j$ is identified with the morphism space $\Hom_{\Kb(\proj A)}(U_j, U_i)$.
\subsection{Several silting objects}
In Table~\ref{table:silting_list}, we list the silting objects $T(\i)$
that appear in the subsequent proof.
% The notation $\{d_1, d_2, \dots\}$ represents a complex where the differentials are given by the maps $d_j$.
\begin{table}[h]
\centering
\caption{List of silting objects $T(\i)$ for inductive steps.}
\label{table:silting_list}
\small
\renewcommand{\arraystretch}{1.8}
\setlength{\tabcolsep}{8pt}
\begin{tabular}{ll}
    \toprule
    Sequence $\i$ & Silting object $T(\i)$ \\ 
    \midrule
    \rowcolor[gray]{0.95} \multicolumn{2}{l}{\textit{Sequences starting with $(313\dots)$}} \\
    $(3133)$   & $\complex{a^\ast}\oplus P_2\oplus \complex{a^\ast a, a^\ast a, b}$ \\
    $(31333)$  & $\complex{a^\ast}\oplus P_2\oplus \complex{a, a^\ast a, b}[1]$ \\
    $(313331)$ & $\complex{a^\ast a, a^\ast a, a^\ast a,b}\oplus P_2\oplus \complex{a, a^\ast a, b}[1]$ \\
    $(31332)$  & $\complex{a^\ast}\oplus \complex{a^\ast a, b}[1]\oplus \complex{a^\ast a, a^\ast a, b}$ \\
    $(3132)$   & $\complex{a^\ast}\oplus \complex{ \left[\begin{smallmatrix}a^\ast & a^\ast a \end{smallmatrix}\right], \left[\begin{smallmatrix}0 \\ b \end{smallmatrix}\right]}\oplus \complex{a^\ast a,b}$ \\
    $(31321)$  & $\complex{b}[1]\oplus \complex{ \left[\begin{smallmatrix}a^\ast & a^\ast a \end{smallmatrix}\right], \left[\begin{smallmatrix}0 \\ b \end{smallmatrix}\right]}\oplus \complex{a^\ast a,b}$ \\
    \midrule
    \rowcolor[gray]{0.95} \multicolumn{2}{l}{\textit{Sequences starting with $(312\dots)$}} \\
    $(3123)$   & $\complex{a^\ast}\oplus \complex{\left[\begin{smallmatrix}a^\ast & b \end{smallmatrix}\right]}\oplus P_1[1]$ \\
    $(31231)$  & $P_3[1]\oplus \complex{\left[\begin{smallmatrix}a^\ast & b \end{smallmatrix}\right]}\oplus P_1[1]$ \\
    $(3121)$   & $P_3[1]\oplus \complex{\left[\begin{smallmatrix}a^\ast & b \end{smallmatrix}\right]}\oplus \complex{b}$ \\
    $(31211)$  & $\complex{\left[\begin{smallmatrix}a^\ast & b \end{smallmatrix}\right],\left[\begin{smallmatrix}ab \\ 0 \end{smallmatrix}\right]}\oplus \complex{\left[\begin{smallmatrix}a^\ast & b \end{smallmatrix}\right]}\oplus \complex{b}$ \\
    $(312111)$ & $ \complex{\left[\begin{smallmatrix}a^\ast a & b \end{smallmatrix}\right],\left[\begin{smallmatrix}a^\ast & b \\ 0 & 0\end{smallmatrix}\right],\left[\begin{smallmatrix}ab\\ 0 \end{smallmatrix}\right]} \oplus \complex{\left[\begin{smallmatrix}a^\ast & b \end{smallmatrix}\right]}\oplus \complex{b}$ \\
    $(3121111)$& $ \complex{\left[\begin{smallmatrix}a^\ast a & b \end{smallmatrix}\right],\left[\begin{smallmatrix}a^\ast & b \\ 0 & 0\end{smallmatrix}\right],\left[\begin{smallmatrix}ab\\ 0 \end{smallmatrix}\right]}[1] \oplus \complex{\left[\begin{smallmatrix}a^\ast & b \end{smallmatrix}\right]}\oplus \complex{b}$ \\
    \midrule
    \rowcolor[gray]{0.95} \multicolumn{2}{l}{\textit{Sequences starting with $(232\dots)$}} \\
    $(2322)$   & $P_1\oplus \complex{b}[1]\oplus \complex{a} $ \\
    $(23222)$  & $P_1\oplus \complex{a,a^\ast a,b}\oplus \complex{a} $ \\
    $(232223)$ & $P_1\oplus \complex{a,a^\ast a,b}\oplus \complex{b}[2] $ \\
    $(232222)$ & $P_1\oplus \complex{a,a^\ast a,b}[1]\oplus \complex{a} $ \\
    $(232221)$ & $P_2[1]\oplus \complex{a,a^\ast a,b}\oplus \complex{a} $ \\
    $(2322213)$& $P_2[1]\oplus \complex{a,a^\ast a,b}\oplus \complex{a^\ast a,b}[1] $ \\
    \bottomrule
\end{tabular}
\end{table}

\subsection{Case: Starting with $(3333)$}
\label{subsect:3333}
Observe that $T(333)=P_1\oplus P_2 \oplus \complex{a,a^\ast a, b}$.
It follows that $T(3333)=P_1\oplus P_2 \oplus \complex{a,a^\ast a, b}[1]$, 
and the following equalities hold for each $k\ge 1$:
\[
% \begin{array}{lll}
\begin{aligned}
  T(333\ast 3^k)&=P_1\oplus P_2 \oplus \complex{a,a^\ast a, b}[k]\\
  T(333\ast 3^k\ast 1)&=\complex{a^\ast}\oplus P_2 \oplus \complex{a,a^\ast a, b}[k]\\  
  T(333\ast 3^k\ast 13)&=\complex{a^\ast} \oplus P_2 \oplus \complex{a,a^\ast a, b}[k+1]=T(333\ast 3^{k+1} \ast 1)\\
  T(333\ast 3^k\ast 2)&=P_1\oplus \complex{a} \oplus \complex{a,a^\ast a, b}[k]\\  
  T(333\ast 3^k\ast 23)&=P_1 \oplus \complex{a} \oplus \complex{a,a^\ast a, b}[k+1]=T(333\ast 3^{k+1} \ast 2)\\
\end{aligned}
\]
Therefore, we have
\[
\begin{aligned}
T(333 \ast 3^k \ast 1) &=T(333 \ast 3^{k-1}\ast 1 \ast 3) = \cdots = T(33331 \ast 3^{k-1})\\
T(333\ast 3^k \ast 2) &= T(333 \ast 3^{k-1} \ast 2 \ast 3)= \cdots = T(33332 \ast 3^{k-1}) \\
\end{aligned} 
\]
Notice that we have the following (Table~\ref{table:silting_list}).
\begin{itemize}
\item $T(33331) = \complex{a^\ast}\oplus P_2 \oplus \complex{a,a^\ast a, b}[1] = T(31333)$
\item $T(33332) = P_1\oplus \complex{a} \oplus \complex{a,a^\ast a, b}[1] \simeq T(232222)$
\end{itemize}

Assume that $\i$ is a sequence of length $\ell$ starting with $(333\ast 3^k \ast 1)$ ($k\ge 1$).
Since $T(31)$ is a tilting object, there is a sequence $\i'$ of length $\ell-2$ such that $\E(\i')\cong \E(\i)$.
Thus, the condition (b) of Claim \ref{claim:induction_step} is satisfied for this case.

Assume that $\i$ is a sequence of length $\ell$ starting with $(333\ast 3^k \ast 2)$ ($k\ge 1$).
Since $T(2)$ is a tilting object, there is a sequence $\i'$ of length $\ell$ starting with $(32222)$ 
such that $\E(\i')\cong \E(\i)$.
Hence, 
% we can reduce this case to the case of $\i= 3222\ast \j$, 
we can reduce this case to sequences starting with $(3222)$,
which is discussed in Subsection~\ref{subsect:3222}.

Assume that $\i=(333 \ast 3^k)$ ($k\ge 1$).
Then $\E(\i)$ is isomorphic to the algebra defined by the following quiver and relation:
\[
  \dfrac{\xymatrix{1\ar@<1mm>^a[r]&2\ar^{a^\ast}@<1mm>[l]&3}}{\langle aa^\ast \rangle}
\]
Since this algebra is contained in Table~\ref{tab:ar_quivers},
we have $\E(\i)\in \mathcal{E}$.
Thus, the condition (a) of Claim \ref{claim:induction_step} is satisfied for this case.
% Therefore, we have $\E(\i)\in \mathcal{E}$.
\subsection{Case: Starting with $(3332)$}
We notice that $T(3332)=P_1\oplus \complex{a} \oplus \complex{a,a^\ast a,b}$. 
Furthermore, we have the following (Table~\ref{table:silting_list}).
\begin{itemize}
\item $T(3332)=P_1\oplus \complex{a} \oplus \complex{a,a^\ast a,b}\simeq T(23222)$
\end{itemize}

Assume that $\i$ is a sequence of length $\ell$ starting with $(3332)$.
Since $T(2)$ is a tilting object, there is a sequence $\i'$ of length $\ell$ 
starting with $(3222)$ such that $\E(\i')\cong \E(\i)$.
Hence, 
% we can reduce this case to the case of $\i=3222 \ast \j$. 
we can reduce this case to sequences starting with $(3222)$,
which is discussed in Subsection~\ref{subsect:3222}.
\subsection{Case: Starting with $(3331)$}
\label{subsect:3331}
To analyze the mutation sequences starting with $(3331)$, we introduce a family of complexes $\{X_k\}_{k \ge 2}$.
Let $X_k$ be the $(k+1)$-term object 
\[
[P_3 \xrightarrow{b} P_2 \xrightarrow{a^\ast a} \cdots \xrightarrow{a^\ast a} P_2 \xrightarrow{a^\ast a} P_2].
\]
Setting $U := \complex{a, a^\ast a, b}$, the silting object $T(3331)$ is expressed as $X_3 \oplus P_2 \oplus U$.
% Let $U=\complex{a,a^\ast a,b}$ 
% and 
% We have $T(3331)=X_3\oplus P_2\oplus U$ and 
Direct calculation shows that these objects satisfy the following relations:
\begin{itemize}
  \item $P_2 \in \left(\bigcap_{t\in \Z} {}^{\perp}U[t]\right) \cap U^{\perp}$
  \item $X_2,X_3 \in \bigcap_{t\in \Z} {}^{\perp}U[t]$.
  \item $X_k \in U^{\perp}$ ($k\ge 4$).
\end{itemize}
% \begin{itemize}
%   \item $P_2\in \left(\bigcap_{t\in \Z} {}^{\perp}U[t]\right)\cap U^{\perp}$
%   \item $X_3\in \bigcap_{t\in \Z} {}^{\perp}U[t]$
% \end{itemize}
The endomorphism algebra $\E(3331)$ is given by
\[
\E(3331) \cong \dfrac{\k \left[ \xymatrix{1\ar@<1mm>^a[r] \ar@/_18pt/^{c^\ast}[rr]&2\ar^{a^\ast}@<1mm>[l]&3 }  \right]}{\langle a a^\ast,a^\ast c^\ast \rangle }.
\]
In particular, we have $\E(3331)\in \mathcal{E}$ (see Table~\ref{tab:ar_quivers}).

We define $0\ne \psi=\psi^{(k)}\in \Hom_{\Kb(\proj A)}(X_{k+1},X_{k}[1])$ as follows:
  
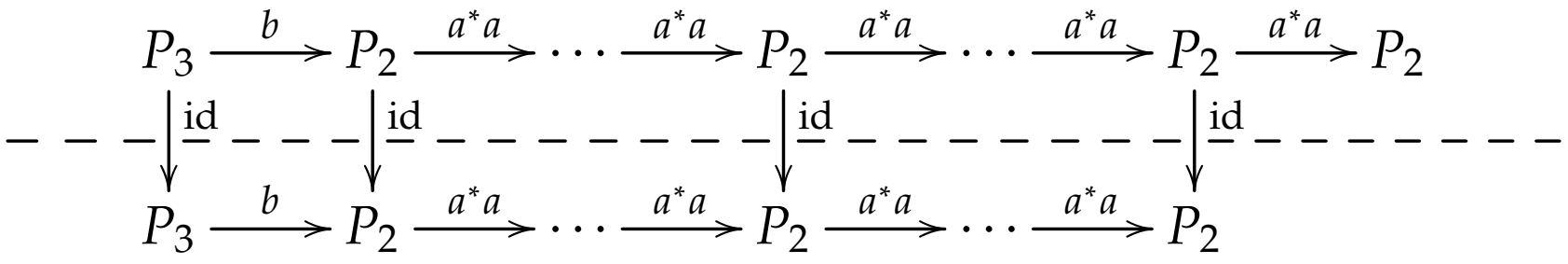
\[\xymatrix@R=7pt{
&P_3 \ar^{b}[r]\ar^(0.35){\mathrm{id}}[dd] & P_2 \ar^{a^\ast a}[r] \ar^(0.35){\mathrm{id}}[dd] & \cdots \ar^{a^\ast a}[r]  & P_{2} \ar^{a^\ast a}[r] \ar^(0.35){\mathrm{id}}[dd] & \cdots  \ar^{a^\ast a}[r]  & P_2 \ar^{a^\ast a}[r] \ar^(0.35){\mathrm{id}}[dd] & P_2 &\\
\ar@{--}[r]& \ar@{--}[r] & \ar@{--}[rr]&&\ar@{--}[rr]&& \ar@{--}[rr]& &\\
&P_3 \ar^{b}[r] & P_2 \ar^{a^\ast a}[r] & \cdots \ar^{a^\ast a}[r] & P_{2} \ar^{a^\ast a}[r] & \cdots  \ar^{a^\ast a}[r] & P_2 &\\
}\]
Note that the mapping cone of $\psi$ is isomorphic to $P_2[1]$ and we have the following triangle:
\[
X_k\to P_2 \to X_{k+1} \xrightarrow{\psi} X_k[1].
\]
% In particular, we have 
By induction on $k$, this triangle ensures the following:
\begin{itemize}
 \item $X_k\in \bigcap_{t\in \Z} {}^{\perp}U[t] \cap U^{\perp}$ $(k\ge 4)$.
\end{itemize}  
Furthermore, we have the following statement.
\begin{lemma}
  \label{lemma:X}
  Let $k\ge 2$.
  \begin{enumerate}[{\upshape (1)}]
  \item We have $\dim_\Bbbk \Hom_{\Kb(\proj A)}(X_{k},P_2)=\dim_\Bbbk \Hom_{\Kb(\proj A)}(P_2,X_k)=1$, $\dim_\Bbbk \Hom_{\Kb(\proj A)}(X_{k},P_2[t])=0$, and 
  $\dim_\Bbbk \Hom_{\Kb(\proj A)}(P_2[t],X_k)=0$
   for each $t\ge 1$.  
  \item $\End_{\Kb(\proj A)}(X_{k})=\Bbbk \mathrm{id}$.
  \item We have $\Hom_{\Kb(\proj A)}(X_{k+1},X_{k}[1])=\Bbbk \psi$ and $\Hom_{\Kb(\proj A)}(X_{k+1},X_{k}[t])=0$ for each $t\ge 2$.
  \item We have $\Hom_{\Kb(\proj A)}(X_{k}[t],X_{k+1})=0$ for each $t\ge 1$. 
  \end{enumerate}
\end{lemma}
\begin{proof} 
  (1). The assertion (1) follows from $e_2 A e_2=\Bbbk e_2+\Bbbk a^\ast a$ and $a^\ast a=b b^\ast$.
  
  (2). For each $i\in \{0,\dots,k-1\}$, we define $\varphi_i\in \End_{\Kb(\proj A)}(X_{k})$ as follows:
  \[\xymatrix@R=7pt{
&               &                       &                          & -i\text{th}                               &                           & &\\
&P_3 \ar^{b}[r] & P_2 \ar^{a^\ast a}[r] & \cdots \ar^{a^\ast a}[r] & P_{2} \ar^{a^\ast a}[r] \ar^(0.35){a^\ast a}[dd] & \cdots  \ar^{a^\ast a}[r] & P_2 &\\
\ar@{--}[rrrr]&  & & & \ar@{--}[rr]&& \ar@{--}[r]& \\
&P_3 \ar^{b}[r] & P_2 \ar^{a^\ast a}[r] & \cdots \ar^{a^\ast a}[r] & P_{2} \ar^{a^\ast a}[r] & \cdots  \ar^{a^\ast a}[r] & P_2 &\\
}\]
Note that $\{ \mathrm{id}, \varphi_0, \dots, \varphi_{k-1} \}$ spans $\End_{\Kb(\proj A)}(X_{k})$ as a $\Bbbk$-vector space.
Since $\varphi_{k-1} = 0$ and $\varphi_{i-1} + \varphi_i = 0$ hold in $\Kb(\proj A)$ for each $i \in \{1, \dots, k-1\}$, all $\varphi_i$ vanish, which yields the assertion.

(3). 
Assume that $t=1$. For each $i\in \{1,2,\dots, k\}$, we define $\psi_i\in \Hom_{\Kb(\proj A)}(X_{k+1},X_{k}[1])$
as follows:
\[\xymatrix@R=7pt{
&                                    &                                             &                           & -i\text{th}\\
&P_3 \ar^{b}[r] & P_2 \ar^{a^\ast a}[r]  & \cdots \ar^{a^\ast a}[r]  & P_{2} \ar^{a^\ast a}[r] \ar^(0.35){a^\ast a}[dd] & \cdots  \ar^{a^\ast a}[r]  & P_2 \ar^{a^\ast a}[r]  & P_2& \\
\ar@{--}[rrrr]&  & & & \ar@{--}[rr]&& \ar@{--}[rr]& & \\
&P_3 \ar^{b}[r] & P_2 \ar^{a^\ast a}[r] & \cdots \ar^{a^\ast a}[r] & P_{2} \ar^{a^\ast a}[r] & \cdots  \ar^{a^\ast a}[r] & P_2 &\\
}\]
We note that $\{\psi, \psi_1,\dots,\psi_{k}\}$ spans 
$\Hom_{\Kb(\proj A)}(X_{k+1},X_{k}[1])$ as a $\Bbbk$-vector space.
Since $\psi\ne 0$, $\psi_{k}=0$, and $\psi_{i}+\psi_{i+1}=0$ for each $i\in\{1,\dots,k-1\}$, we have 
\[
\Hom_{\Kb(\proj A)}(X_{k+1},X_{k}[1])=\Bbbk \psi \ne 0.
\]

Assume that $t\ge 2$.
Applying $\Hom_{\Kb(\proj A)}(-,X_k[t])$ to the triangle
\[
P_2 \to X_{k+1} \xrightarrow{\psi^{(k)}} X_k[1] \to P_2[1], 
\]
we have
\[
(\ast)\ \Hom_{\Kb(\proj A)}(X_{k+1},X_k[t]) \simeq \Hom_{\Kb(\proj A)}(X_{k}[1],X_k[t]) 
\simeq \Hom_{\Kb(\proj A)}(X_{k},X_k[t-1]) . 
\]

Assume that $k\ge 3$. Applying $\Hom_{\Kb(\proj A)}(X_k,-)$ to the triangle
\[
P_2[t-1] \to X_{k}[t-1] \xrightarrow{\psi^{(k-1)}[t-1]} X_{k-1}[t] \to P_2[t], 
\]
we have an exact sequence
\[
\begin{aligned}
\Hom_{\Kb(\proj A)}(X_{k},P_2[t-1])&\to \Hom_{\Kb(\proj A)}(X_{k},X_k[t-1])\\
& \to \Hom_{\Kb(\proj A)}(X_{k},X_{k-1}[t])\to \Hom_{\Kb(\proj A)}(X_{k},P_2[t]). 
\end{aligned}
\]
By (1) and $t\ge 2$, we have
\[
\Hom_{\Kb(\proj A)}(X_{k},X_{k-1}[t])\simeq \Hom_{\Kb(\proj A)}(X_{k},X_k[t-1]) 
\underset{(\ast)}{\simeq} \Hom_{\Kb(\proj A)}(X_{k+1},X_k[t]).
\]
Therefore, we have $\Hom_{\Kb(\proj A)}(X_{k+1},X_k[t])\simeq\Hom_{\Kb(\proj A)}(X_{3},X_2[t])$.
By direct calculation, we obtain 
\[
\Hom_{\Kb(\proj A)}(X_{3},X_2[t\ge 2])=0. 
\]

(4). Let $t\ge 1$.
Applying $\Hom_{\Kb(\proj A)}(X_{k}[t],-)$ to the triangle
  \[
  P_2[-1] \to X_{k+1}[-1] \xrightarrow{\psi^{(k)}[-1]} X_k\to P_2,
   \]
  we have
\[
(\ast\ast)\ \Hom_{\Kb(\proj A)}(X_{k}[t],X_{k})\simeq \Hom_{\Kb(\proj A)}(X_{k}[t],X_{k+1}[-1])
\simeq \Hom_{\Kb(\proj A)}(X_{k}[t+1],X_{k+1}).
\]
Assume that $k\ge 3$.
 Applying $\Hom_{\Kb(\proj A)}(-,X_k)$ to the triangle
  \[
  P_2[t] \to X_{k}[t] \xrightarrow{\psi^{(k-1)}[t]} X_{k-1}[t+1]\to P_2[t+1],
   \]
we have an exact sequence
\[
\begin{aligned}
\Hom_{\Kb(\proj A)}(P_2[t+1],X_k) & \to \Hom_{\Kb(\proj A)}(X_{k-1}[t+1],X_k)\\
& \to \Hom_{\Kb(\proj A)}(X_{k}[t],X_k)\to \Hom_{\Kb(\proj A)}(P_2[t],X_k).  
\end{aligned}
\]
By (1) and $t\ge 1$,
  we have
\[
\Hom_{\Kb(\proj A)}(X_{k-1}[t+1],X_{k}) \simeq \Hom_{\Kb(\proj A)}(X_{k}[t],X_{k})\underset{(\ast\ast)}{\simeq} \Hom_{\Kb(\proj A)}(X_{k}[t+1],X_{k+1}).
\]
In particular, for each $t\ge 1$, we have
\[
\Hom_{\Kb(\proj A)}(X_{k}[t+1],X_{k+1})\simeq \Hom_{\Kb(\proj A)}(X_{2}[t+1],X_{3}) = 0.
\]

% It remains to show $\Hom_{\Kb(\proj A)}(X_{k}[1],X_{k+1})=0$.
To complete the proof of (4), it suffices to show that $\Hom_{\Kb(\proj A)}(X_{k}[1],X_{k+1})=0$.
For each $i\in \{1,\dots,k\}$, we define $\phi_i\in \Hom_{\Kb(\proj A)}(X_{k}[1],X_{k+1})$ as follows:
  \[\xymatrix@R=7pt{
&               &                       &                          & -i\text{th}                               &                           &\\
&P_3 \ar^{b}[r] & P_2 \ar^{a^\ast a}[r] & \cdots \ar^{a^\ast a}[r] & P_{2} \ar^{a^\ast a}[r] \ar^(0.35){a^\ast a}[dd] & \cdots  \ar^{a^\ast a}[r] & P_2 & \\
\ar@{--}[rrrr]&  & & & \ar@{--}[rr]&& \ar@{--}[rr]& & \\
&P_3 \ar^{b}[r] & P_2 \ar^{a^\ast a}[r] & \cdots \ar^{a^\ast a}[r] & P_{2} \ar^{a^\ast a}[r] & \cdots  \ar^{a^\ast a}[r] & P_2 \ar^{a^\ast a}[r] & P_2 &\\
}\]
We note that $\{\phi_1,\dots,\phi_{k}\}$ 
spans $\Hom_{\Kb(\proj A)}(X_{k}[1],X_{k+1})$ as a $\Bbbk$-vector space.
Since $\phi_{k}=0$ and $\phi_{i}+\phi_{i+1}=0$ for each $i\in\{1,\dots,k-1\}$, we have 
\[
\phi_1=\phi_2=\cdots=\phi_{k}=0.
\] 
This shows the assertion.
\end{proof}
\subsubsection{Starting with $(33313)$}
Assume that $\i$ starts with $(33313)$.
We have the following (Table~\ref{table:silting_list}).
\begin{itemize}
  \item $T(33313)=X_3\oplus P_2\oplus \complex{a^\ast} \simeq T(3133)$
\end{itemize}
In particular, there is a sequence $\i'$ of length $\ell-1$ such that $\E(\i')\cong \E(\i)$.
Thus, the condition (b) of Claim \ref{claim:induction_step} is satisfied for this case.

\subsubsection{Starting with $(33312)$}
Assume that $\i$ is a sequence starting with $(33312)$.
We note that $T(33312)=X_3\oplus X_2[1]\oplus U$.
By Lemma~\ref{lemma:X} (3) and (4), the following statements hold for each $k\ge 1$:
\[
\begin{aligned}
  T(3331\ast 2^{k}) &= X_3\oplus X_2[k] \oplus U\\
  T(3331\ast 2^{k}\ast 3) &= X_3\oplus X_2[k] \oplus \complex{a^\ast}\\
  T(3331\ast 2^{k}\ast 3 \ast 2) &= X_3\oplus X_2[k+1] \oplus \complex{a^\ast}= T(3331\ast 2^{k+1}\ast 3)\\
  T(333121) &= P_2[1]\oplus X_2[1] \oplus U\\
  T(3331\ast 2^{k+1}\ast 1) &= X_3[1]\oplus X_2[k+1] \oplus U\simeq (X_3\oplus X_2[k])[1]\oplus U\\
\end{aligned}
\] 
\begin{enumerate}[{\upshape (i)}]
\item Assume that $\i=3331\ast 2^k$ ($k\ge 1$).
In this case, $\E(\i)$ is in $\mathcal{E}$. Indeed, we have 
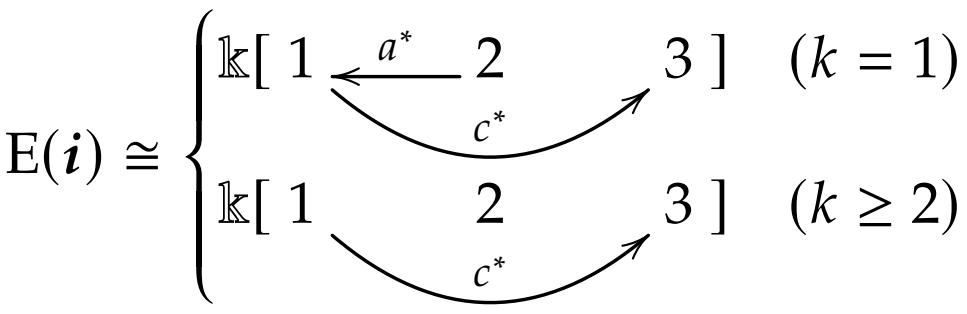
\[
\E(\i)\cong 
\begin{cases}
  \Bbbk[\xymatrix{1\ar@/_18pt/^{c^\ast}[rr]&2\ar_{a^\ast}@<1mm>[l]&3}] & (k=1)\\
  \Bbbk[\xymatrix{1\ar@/_18pt/^{c^\ast}[rr]&2&3}] & (k\ge 2)\\
\end{cases}
\]
Thus, the condition (a) of Claim \ref{claim:induction_step} is satisfied for this case.
\item 
Assume that $\i$ is a sequence starting with $(3331\ast 2^{k}\ast 3)$ $(k\ge 1)$.
We have 
\[
T(3331\ast 2^{k}\ast 3) = T(3331 \ast 2^{k-1} \ast 3 \ast 2) = 
\cdots = T(333123 \ast 2^{k-1}).
\]
Moreover, we have the following (Table~\ref{table:silting_list}).
\begin{itemize}
  \item $T(333123) = X_3 \oplus X_2[1] \oplus \complex{a^\ast}\simeq T(31332)$
\end{itemize}
In particular, there is a sequence $\i'$ of length $\ell-1$ such that $\E(\i')\cong \E(\i)$.
Thus, the condition (b) of Claim \ref{claim:induction_step} is satisfied for this case.
\item 
Assume that $\i$ is a sequence starting with $(3331\ast 2^{k+1}\ast 1)$ ($k\ge 1$).
Let $M=(X_3\oplus X_2[k])[1]$.
Then $T(3331\ast 2^{k})\simeq M[-1]\oplus U$, $T(3331\ast 2^{k+1}\ast 1)\simeq M\oplus U$, and $M\in \bigcap_{t\in \Z} {}^{\perp}U[t]$.
Therefore, by Lemma~\ref{lemma:mutation_reduced} (3), 
the condition (b) of Claim \ref{claim:induction_step} is satisfied for this case.
% this case is guaranteed by Lemma~\ref{lemma:mutation_reduced} (3).
\item 
Assume that $\i$ is a sequence starting with $(3331 2 1)$.
We have the following (Table~\ref{table:silting_list}).
\begin{itemize}
  \item $T(333121)=P_2[1] \oplus X_2[1]\oplus U \simeq T(2322213)$
\end{itemize}
Since $T(2)$ is a tilting object, there is a sequence $\i'$ of length $\ell$ starting with $(3222)$ such that $\E(\i')\cong \E(\i)$.
Hence, 
we can reduce this case to sequences starting with $(3222)$,
which is discussed in Subsection~\ref{subsect:3222}.
\end{enumerate}
\subsubsection{Starting with $(33311)$}
Assume that $\i$ starts with $(33311)$. 
We have 
\[
  T(3331)=X_3\oplus P_2\oplus U\ \text{ and } T(33311)=X_4\oplus P_2\oplus U
  % ,\dots,\ T(333\ast 1^k)=X_{k+2}\oplus P_2\oplus U,\dots.
\]
\begin{enumerate}[{\upshape (i)}]
  \item 
Assume that $\i=33311\ast \j \ast 3 \ast \j'$ such that $\j$ 
is a sequence of $\{1,2\}$ and  $\j'$ is a sequence of $\{1,2,3\}$.
Since $X_4\oplus P_2\in \left(\bigcap_{t\in \Z} {}^{\perp}U[t]\right) \cap U^{\perp}$, it follows from
Lemma~\ref{lemma:mutation_phiu} and 
Lemma~\ref{lemma:mutation_reduced} (2) that
 \[
  T(\i)=T(333113 \ast \j\ast \j'). 
 \]
Since $T(333113)=X_4\oplus P_2\oplus U[1] = T(313331)$ 
and $T(31)$ is a tilting object,
there is a sequence $\i'$ shorter than $\i$ such that 
\[
  \E(\i')\cong \E(\i).
\]
Therefore, the condition (b) of Claim \ref{claim:induction_step} is satisfied for this case.
 \item Assume that $\i=3331\ast \j$ such that $\j$ is a 
 sequence of $\{1,2\}$ starting with $1$.
If $\j=1^k$ or $\j=1^k \ast 2^j$ holds for some $j,k\ge 1$, then 
the condition (a) of Claim \ref{claim:induction_step} is satisfied.
% $\E(\i)$ is in $\mathcal{E}$.
Indeed, by Lemma~\ref{lemma:X}, we have
\[
T(\i)=\begin{cases}
X_{k+3}\oplus P_2\oplus U & (\j=1^k)\\
X_{k+3}\oplus X_{k+2}[j]\oplus U & (\j=1^k\ast 2^j)
\end{cases}
\] 
and 
\[
\E(\i)\cong 
  \begin{cases}
    \Bbbk[\xymatrix{1\ar@<1mm>^a[r]&2\ar^{a^\ast}@<1mm>[l]&3}]/\langle aa^\ast\rangle & (\j=1^k)\\
    \Bbbk[\xymatrix{1 &2\ar^{a^\ast}@<1mm>[l]&3}] & (\j=1^k\ast 2)\\
    \Bbbk[\xymatrix{1 &2 &3}] & (\j=1^k\ast 2^j\;(j\ge 2))\\    
  \end{cases}
\]
  Therefore, we assume $\j=1^k\ast 2^j \ast 1 \ast \j'$ ($k\ge 1$, $j\ge 1$).
 Define $T$, $T'$ as follows:
\[\begin{aligned}
 T&:=T(3331\ast 1^k\ast 2^j \ast 1)\\
 T'&:=\begin{cases} T(3331\ast 1^{k-1}) & (j=1)\\ T(3331\ast 1^k\ast 2^{j-1}) & (j\ge 2)\\\end{cases}\\ 
%  S&:=&T(\i)\\
\end{aligned} 
\]
 If $j=1$, then we have 
  \[
 T' = X_{k+2}\oplus P_2\oplus U \to X_{k+3}\oplus P_2\oplus U \to X_{k+3}\oplus X_{k+2}[1] \oplus U \to P_2[1]\oplus X_{k+2}[1]\oplus U=T. 
 \]
If $j\ge 2$, then we have
 \[
  T' = X_{k+3}\oplus X_{k+2}[j-1]\oplus U \to X_{k+3}\oplus X_{k+2}[j] \oplus U \to X_{k+3}[1] \oplus X_{k+2}[j] \oplus U=T. 
 \]
 In particular, $T\simeq U\oplus M$ and $T'\simeq U\oplus M[-1]$ hold for some $M\in \bigcap_{t\in \Z}{}^{\perp} U[t]$.
 Therefore, by Lemma~\ref{lemma:mutation_reduced} (3),
 the condition (b) of Claim \ref{claim:induction_step} is satisfied.
%  the assertion follows from Lemma~\ref{lemma:mutation_reduced} (3).
 \end{enumerate}

\subsection{Case: Starting with $(3323)$}
Let $\i$ be a sequence of length $\ell$ starting with $(3323)$.
We note that $T(332)=P_1\oplus \complex{b}[1]\oplus \complex{a^\ast a,b}$ and $T(3323)=P_1\oplus \complex{b}[1]\oplus \complex{a}$.
We have the following (Table~\ref{table:silting_list}):
\[
  T(3323)= P_{1} \oplus \complex{b}[1]\oplus \complex{a} = T(2322)
\]
Since $T(2)$ is a tilting object, there is a sequence $\i'$ of length $\ell-1$ such that $\E(\i')\cong \E(\i)$.
Thus, the condition (b) of Claim \ref{claim:induction_step} is satisfied for this case.
\subsection{Case: Starting with $(3322)$}
\label{subsect:3322}
Let $\i$ be a sequence of length $\ell$ starting with $(3322)$.
We note that $T(3322)=P_1 \oplus \complex{b}[2] \oplus \complex{a^\ast a,b}$.
% For each $k\ge 1$, we have the following statements:
For each $k \ge 1$, we have the following equalities:
\[
\begin{aligned}
  T(332\ast 2^k) &= P_1\oplus \complex{b}[k+1] \oplus \complex{a^\ast a,b}\\
  T(332\ast 2^k \ast 3) &= P_1\oplus \complex{b}[k+1] \oplus \complex{a, a^\ast a,b}\\
  T(332\ast 2^{k} \ast 3 \ast 2) &= P_1\oplus \complex{b}[k+2] \oplus \complex{a,a^\ast a,b}=T(332\ast 2^{k+1}\ast 3)\\
  T(332\ast 2^k \ast 1) &= \complex{\left[\begin{smallmatrix}a^\ast & a^\ast a \end{smallmatrix}\right],\left[\begin{smallmatrix}0 \\ b  \end{smallmatrix}\right]}\oplus \complex{b}[k+1] \oplus \complex{a^\ast a,b}\\
  T(332\ast 2^{k} \ast 1 \ast 2) &= \complex{\left[\begin{smallmatrix}a^\ast & a^\ast a \end{smallmatrix}\right],\left[\begin{smallmatrix}0 \\ b  \end{smallmatrix}\right]}\oplus \complex{b}[k+2] \oplus \complex{a^\ast a,b}=T(332\ast 2^{k+1}\ast 1)\\
\end{aligned}
\]
% In particular, we have 
In particular, we have the following:
\[
\begin{aligned}
T(332\ast 2^k \ast 3) = T(332 \ast 2^{k-1} \ast 3 \ast 2) = \cdots =  T(33223\ast 2^{k-1})\\
T(332\ast 2^k \ast 1) = T(332 \ast 2^{k-1} \ast 1 \ast 2) = \cdots =  T(33221\ast 2^{k-1})\\
\end{aligned}
\]

Assume that $\i=332\ast 2^k\ (k\ge 1)$. In this case, 
the condition (a) of Claim \ref{claim:induction_step} is satisfied.
% we have $\E(\i)\in \mathcal{E}$. 
Indeed, we have
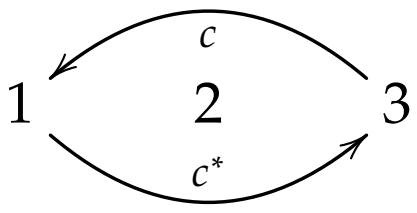
\[
\E(\i)\cong \k[\xymatrix{1\ar@/_18pt/^{c^\ast}[rr]&2&3\ar@/_18pt/^{c}[ll]}]/\langle cc^\ast,c^\ast c \rangle
\]

Assume that $\i$ is a sequence starting with $(332\ast 2^k \ast 3)$.
We have the following (Table~\ref{table:silting_list}).
\begin{itemize}
  \item $T(33223)=P_1\oplus \complex{b}[2]\oplus \complex{a,a^\ast a,b}\simeq T(232223)$
\end{itemize}
Since $T(332\ast 2^k\ast 3)=T(33223\ast 2^{k-1})$ and $T(2)$ is a tilting object, 
% we can reduce this case to the case of $\i=3222 \ast \j$.
we can reduce this case to sequences starting with $(3222)$, which is discussed in Subsection~\ref{subsect:3222}.

Assume that $\i$ is a sequence starting with $(332\ast 2^k \ast 1)$. 
By direct calculation, we have $T(33221)= T(33212)$.
Since $T(332\ast 2^k\ast 1)=T(33221\ast 2^{k-1})$,
% we can reduce this case to the case of $\i=3321 \ast \j$.
this case reduces to sequences starting with $(3321)$, which is discussed in Subsection~\ref{subsect:3321}.
\subsection{Case: Starting with $(3321)$}
\label{subsect:3321}
Let $\i$ be a sequence of length $\ell$ starting with $(3321)$.
Since $T(3321)=\complex{\left[\begin{smallmatrix}a^\ast & a^\ast a \end{smallmatrix}\right],\left[\begin{smallmatrix}0 \\ b  \end{smallmatrix}\right]}\oplus \complex{b}[1] \oplus \complex{a^\ast a,b}\simeq T(31321)
$ (Table~\ref{table:silting_list}) and $T(31)$ is a tilting object, there is a sequence $\i'$ of length $\ell-1$ such that $\E(\i')\cong \E(\i)$.
Therefore, the condition (b) of Claim \ref{claim:induction_step} is satisfied for this case.
\subsection{Case: Starting with $(3223)$}
\label{subsect:3223}

In this subsection, we consider a sequence $\i$ starting with $(3223)$
and prove the following lemma.
\begin{lemma}
  \label{lemma:start3223}
  Let $\i$ be a sequence starting with $(3223)$.
  \begin{enumerate}[\upshape (1)]
    \item $\E(3223)\cong
    \Bbbk[\xymatrix{1 & 2 \ar@<1mm>^b[r]&3\ar^{b^\ast}@<1mm>[l]}]/\langle bb^\ast, b^\ast b\rangle\in \mathcal{E}$.
    \item If $\i$ contains $1$, then there is a sequence $\i'$ shorter than $\i$ such that
    \[
      \E(\i')\cong \E(\i).
    \]
    \item If $\i$ is a sequence starting with $(32232)$, then there is a sequence $\i'$ shorter than $\i$ such that
    \[
      \E(\i')\cong \E(\i).
    \]
    \item If $\i$ is a sequence starting with $(32233)$ and does not contain $1$, then one of the following statements holds:
    \begin{itemize} 
      \item $\E(\i)$ is in $\mathcal{E}$.
      \item There is a sequence $\i'$ shorter than $\i$ such that
    \[
      \E(\i')_e\cong \E(\i)
    \]
    for some idempotent $e$ of $\E(\i')$ satisfying $e \E(\i') (1-e)=0$.
    \end{itemize}
  \end{enumerate}
\end{lemma}
We note that Lemma~\ref{lemma:start3223} implies that
either the condition (a) or (b) of Claim \ref{claim:induction_step} is satisfied for this case.

For $k\in \Z_{\ge 2}$, we define a $(k+1)$-term object $Y_k$ as follows:
\[
Y_k=\begin{cases} \xymatrix@R=6pt{
P_3 \ar^{ab}[r] & P_1 \ar^{b^\ast a^\ast}[r] & P_3 \ar[r] & \cdots \ar[r] & P_{1} \ar^{a^\ast}[rd] & \\
                & P_3 \ar^{ab}[r] & P_1 \ar^{b^\ast a^\ast}[r] & \cdots \ar[r] & P_{3} \ar^{b}[r] & P_2
}& (k:\text{even})\\
\xymatrix@R=6pt{
  P_3 \ar^{ab}[r] & P_1 \ar^{b^\ast a^\ast}[r] & P_3 \ar[r] & \cdots \ar[r] & P_{3} \ar^{b}[rd] & \\
                  & P_3 \ar^{ab}[r] & P_1 \ar^{b^\ast a^\ast}[r] & \cdots \ar[r] & P_{1} \ar^{a^\ast}[r] & P_2
  }& (k:\text{odd})\\
\end{cases}
\]
\begin{lemma}
  \label{lemma:dimY}
  In the diagrams below, $\{P_{!}, P_{?}\} = \{P_{!!}, P_{??}\} = \{P_1, P_3\}$ depending on $k$ and $l$.
  \begin{enumerate}[{\upshape (1)}]
    \item Define $f_k\in \Hom_{\Kb(\proj A)} (\complex{ab}[k-1],Y_k)$ as follows:
    \[\xymatrix@R=6pt{
&P_3 \ar^{ab}[r] & P_1 \ar@/^18pt/[ddd]^(.45){b^\ast a^\ast}                \ar[r] & 0   \ar[r] & \cdots \ar[r] & 0 \ar[r] & 0\\   
 \ar@{--}[rrrrrrr]&  & & & && &  \\
&P_3 \ar^{ab}[r] & P_1 \ar[r]|(.4)\hole & P_3 \ar[r] & \cdots \ar[r] & P_{!} \ar[rd] & \\
 &               & P_3 \ar^{ab}[r] & P_1 \ar^{b^\ast a^\ast}[r] & \cdots \ar[r] & P_{?} \ar[r] & P_2
}\]
We have $\Hom_{\Kb(\proj A)}(\complex{ab}[k-1],Y_k)=\k f_k\ne 0$.
\item $\End_{\Kb(\proj A)}(Y_k)=\k\mathrm{id}\ne 0$.
\item Define $g_k\in \Hom_{\Kb(\proj A)}(Y_{k+1},Y_k)$ as follows:
\[\xymatrix@R=6pt{
 & & P_3 \ar[r] & P_1 \ar[r] & \cdots \ar[r]  & P_{!} \ar[rd] &  \\
 &P_3\ar[r]& P_1\ar[r] & P_3 \ar[r] & \cdots \ar[r]  &  P_{?} \ar[r] & P_2 \ar[ddd]^-{a^\ast a}    \\
  \ar@{--}[rrrrrr]&  & & & &&\ar@{--}[r] &  \\
 && P_3 \ar[r] & P_1 \ar[r] & \cdots \ar[r]& P_{!} \ar[rd] & \\
 && & P_3 \ar[r] & \cdots \ar[r] &  P_{?} \ar[r] & P_2    \\}
  \]
  We have
$\Hom_{\Kb(\proj A)}(Y_{k+1}, Y_k)=\k g_k\ne 0$.
\item If $2\le l \le k$ and $1\le t$, then we have
\[
  \Hom_{\Kb(\proj A)}(Y_{k}[t],Y_{l})=0
\]
  \end{enumerate}
\end{lemma} 
\begin{proof}
We note the following: 
\begin{itemize}
  \item $\End_{\Kb(\proj A)}(P_1)=\k\mathrm{id}$, $\End_{\Kb(\proj A)}(P_2)=\k\mathrm{id}+\k a^\ast a$, and 
  $\End_{\Kb(\proj A)}(P_3)=\k\mathrm{id}$.
  \item $\Hom_{\Kb(\proj A)}(P_1,P_3)=\k b^\ast a^\ast$, $\Hom_{\Kb(\proj A)}(P_3,P_1)=\k ab$.
\end{itemize}

(1). This assertion is clear.

(2).  
For each $m\in \{-(k-1),-(k-2),\dots, 0,\dots,k-2, k-1\}$, we define $\varphi_m\in \Hom_{\Kb(\proj A)} (Y_k,Y_k)$
as follows:
\begin{itemize}
  \item If $m\le -1$, then $\varphi_m$ is given by the following diagram. 
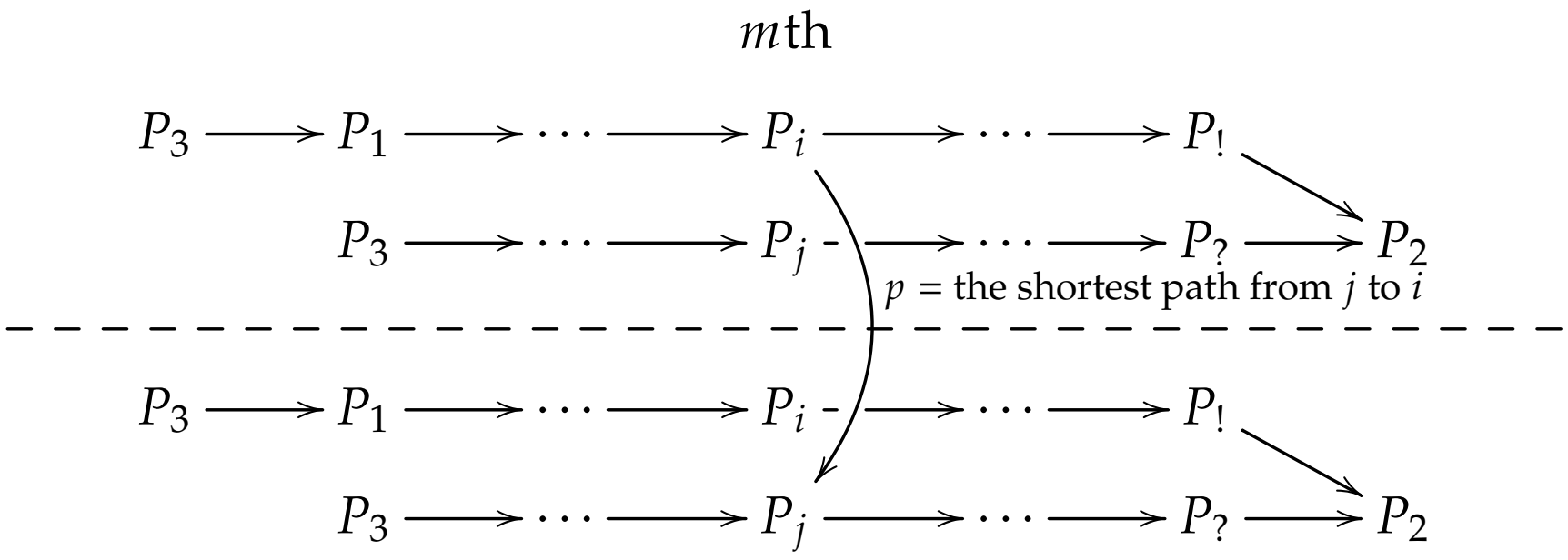
\[\xymatrix@R=6pt{
  &           &            &               & m\mathrm{th}                   &               &               & \\
  &P_3 \ar[r] & P_1 \ar[r] & \cdots \ar[r] & P_i \ar[r] \ar@/^18pt/[dddd]^(0.42){\text{$p=$ the shortest path from $j$ to $i$}}& \cdots \ar[r] & P_{!} \ar[rd] & \\
  && P_3 \ar[r] & \cdots \ar[r] & P_j \ar[r]|(.3)\hole& \cdots \ar[r] &  P_{?} \ar[r] & P_2    \\
 \ar@{--}[rrrrrrrr]&  & & & && & &  \\
  &P_3 \ar[r] & P_1 \ar[r] & \cdots \ar[r] & P_i \ar[r]|(.3)\hole& \cdots \ar[r] & P_{!} \ar[rd] & \\
  && P_3 \ar[r] & \cdots \ar[r] & P_j \ar[r]& \cdots \ar[r] &  P_{?} \ar[r] & P_2    \\}
  \]
  \item $\varphi_0$ is given by the following diagram. 
  
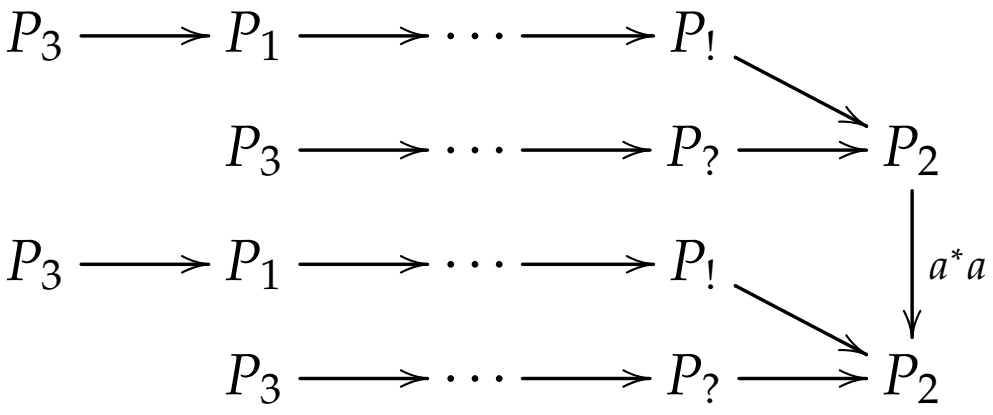
\[\xymatrix@R=6pt{
  P_3 \ar[r] & P_1 \ar[r] & \cdots \ar[r]  & P_{!} \ar[rd] & \\
  & P_3 \ar[r] & \cdots \ar[r]  &  P_{?} \ar[r] & P_2 \ar[dd]^-{a^\ast a}    \\
  P_3 \ar[r] & P_1 \ar[r] & \cdots \ar[r]& P_{!} \ar[rd] & \\
  & P_3 \ar[r] & \cdots \ar[r] &  P_{?} \ar[r] & P_2    \\}
  \]
  \item If $m\ge 1$, then $\varphi_m$ is given by the following diagram. 
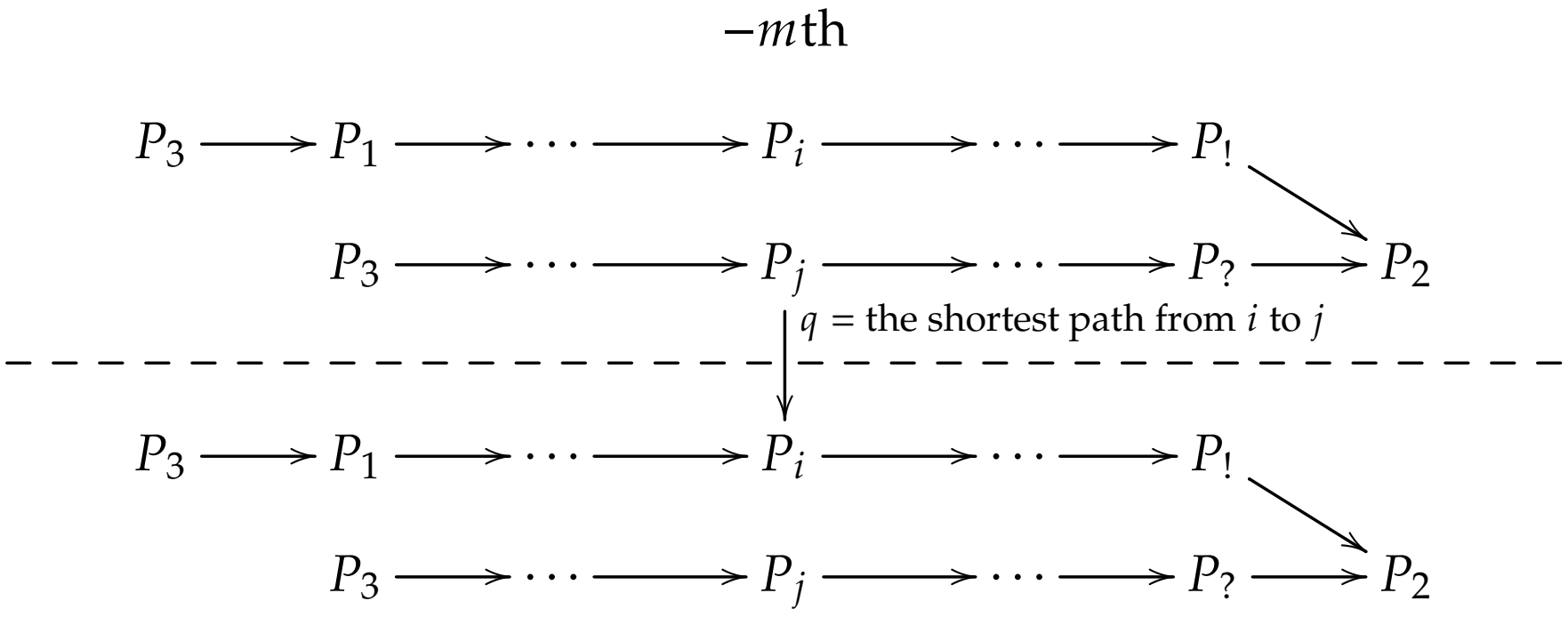
\[\xymatrix@R=9pt{
 & &            &               & -m\mathrm{th}                   &               &               & \\
 & P_3 \ar[r] & P_1 \ar[r] & \cdots \ar[r] & P_i \ar[r]& \cdots \ar[r] & P_{!} \ar[rd] & \\
 & & P_3 \ar[r] & \cdots \ar[r] & P_j \ar[r] \ar[dd]^(0.3){\text{$q=$ the shortest path from $i$ to $j$}}& \cdots \ar[r] &  P_{?} \ar[r] & P_2    \\
  \ar@{--}[rrrr]&  & & &\ar@{--}[rrrr] && & &  \\
&  P_3 \ar[r] & P_1 \ar[r] & \cdots \ar[r] & P_i \ar[r]& \cdots \ar[r] & P_{!} \ar[rd] & \\
 & & P_3 \ar[r] & \cdots \ar[r] & P_j \ar[r]& \cdots \ar[r] &  P_{?} \ar[r] & P_2    \\}
\]
\end{itemize}
One can check that $\{\mathrm{id}, \varphi_{-(k-1)},\dots,\varphi_{k-1}\}$ generates $\Hom_{\Kb(\proj A)}(Y_k, Y_k)$
as a $\k$-vector space.
Since $\varphi_m+\varphi_{m+1}=0$ and $\varphi_{k-1}=0$, we have $\varphi_m=0$ for each $m$.
Therefore, we have 
\[\End_{\Kb(\proj A)}(Y_k)=\k\mathrm{id}.\]
Clearly, we have $\mathrm{id}\ne 0$. Hence, we have the assertion (2).

(3). For each $m\in \{-(k-1),-(k-2),\dots, 0,\dots,k-1, k\}$, we define $\psi_m\in \Hom_{\Kb(\proj A)} (Y_{k+1},Y_k)$
as follows:
\begin{itemize}
  \item If $m\le -1$, then $\psi_m$ is given by the following diagram. 
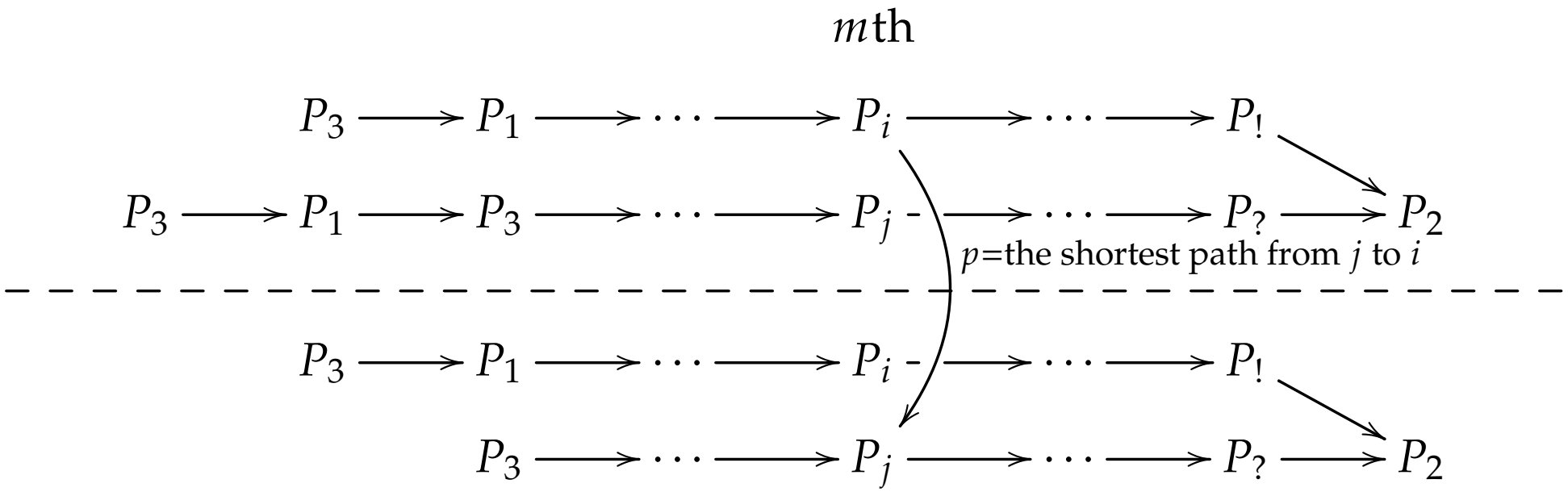
\[\xymatrix@R=6pt{
 & &           &            &               & m\mathrm{th}                   &               &               & \\
 & &  P_3 \ar[r] & P_1 \ar[r] & \cdots \ar[r] & P_i \ar[r] \ar@/^18pt/[dddd]^(0.42){p=\text{the shortest path from $j$ to $i$}}& \cdots \ar[r] & P_{!} \ar[rd] & \\
 & P_3\ar[r]& P_1\ar[r]       & P_3 \ar[r] & \cdots \ar[r] & P_j \ar[r]|(.3)\hole& \cdots \ar[r] &  P_{?} \ar[r] & P_2    \\
   \ar@{--}[rrrrr]&  & & & & \ar@{--}[rrrr] && & &  \\
&  &P_3 \ar[r] & P_1 \ar[r] & \cdots \ar[r] & P_i \ar[r]|(.3)\hole& \cdots \ar[r] & P_{!} \ar[rd] & \\
 & && P_3 \ar[r] & \cdots \ar[r] & P_j \ar[r]& \cdots \ar[r] &  P_{?} \ar[r] & P_2    \\}
  \]
   \item $\psi_0=g_k$. 
  \item If $m\ge 1$, then $\psi_m$ is given by the following diagram. 
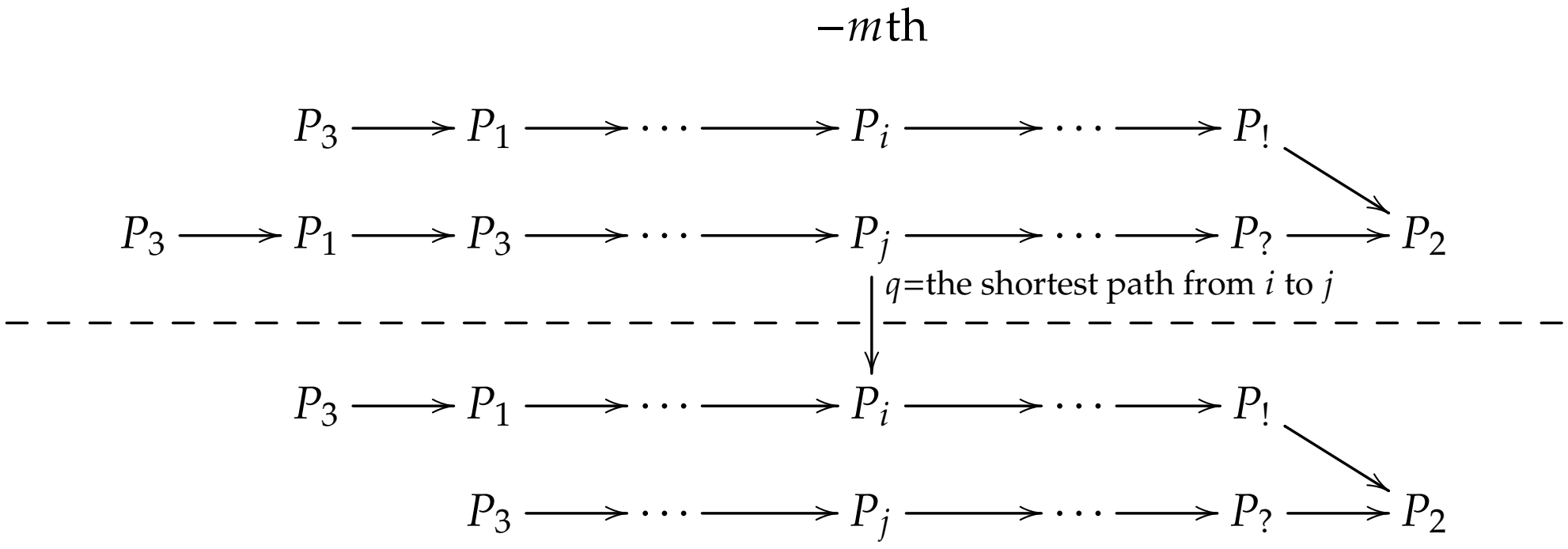
\[\xymatrix@R=9pt{
  &&           &            &               & -m\mathrm{th}                   &               &               & \\
  &&  P_3 \ar[r] & P_1 \ar[r] & \cdots \ar[r] & P_i \ar[r] & \cdots \ar[r] & P_{!} \ar[rd] & \\
  &P_3\ar[r]& P_1\ar[r]       & P_3 \ar[r] & \cdots \ar[r] & P_j \ar[r] \ar[dd]^(0.3){q=\text{the shortest path from $i$ to $j$}}& \cdots \ar[r] &  P_{?} \ar[r] & P_2    \\
   \ar@{--}[rrrrr]&  & & & & \ar@{--}[rrrr] && & &  \\
  &&P_3 \ar[r] & P_1 \ar[r] & \cdots \ar[r] & P_i \ar[r]& \cdots \ar[r] & P_{!} \ar[rd] & \\
  &&& P_3 \ar[r] & \cdots \ar[r] & P_j \ar[r]& \cdots \ar[r] &  P_{?} \ar[r] & P_2    \\}
  \]
\end{itemize}
One can check that $\{\psi_{-(k-1)},\dots,\psi_k\}$ generates $\Hom_{\Kb(\proj A)}(Y_{k+1}, Y_k)$ as a $\k$-vector space.
Since $\psi_m+\psi_{m+1}=0$, we have 
\[
\Hom_{\Kb(\proj A)}(Y_{k+1}, Y_k)=\k g_k.
\]

We show that $g_k\ne 0$.
First, suppose that $k=2$ and $g_2=0$. Then we can take 
$h_0=\left[\begin{smallmatrix}\alpha_0 a \\ \beta_0 b^\ast \end{smallmatrix}\right]:P_2\to P_1\oplus P_3$ 
and $h_{1}:=\left[\begin{smallmatrix}\alpha_{1} b^\ast a^\ast & \beta'_{1} e_3 \end{smallmatrix}\right]:P_1\oplus P_3\to P_3$ 
such that
\begin{enumerate}[\upshape (i)]
  \item $\left[\begin{smallmatrix}\alpha_{1} b^\ast a^\ast & \beta'_{1} e_3 \end{smallmatrix}\right]\left[\begin{smallmatrix}0 &  ab \\  b^\ast a^\ast & 0\end{smallmatrix}\right]=0$,
  \item $\left[\begin{smallmatrix}  ab \\  0\end{smallmatrix}\right]\left[\begin{smallmatrix}\alpha_{1} b^\ast a^\ast & \beta'_{1} e_3 \end{smallmatrix}\right]
  +\left[\begin{smallmatrix}\alpha_0 a \\ \beta_0 b^\ast \end{smallmatrix}\right]\left[\begin{smallmatrix} a^\ast &  b\end{smallmatrix}\right]=0$,
  \item $\left[\begin{smallmatrix} a^\ast &  b \end{smallmatrix}\right]\left[\begin{smallmatrix}\alpha_0 a \\ \beta_0 b^\ast \end{smallmatrix}\right]=a^\ast a$.
\end{enumerate}
By (i) and (ii), we obtain $\beta'_{1} = \alpha_0 = \beta_0 = 0$, which contradicts (iii). Therefore, $g_2 \ne 0$.

Next, suppose that $k\ge 3$ and $g_k=0$.
Then we can take $h_0=\left[\begin{smallmatrix}\alpha_0 a \\ \beta_0 b^\ast \end{smallmatrix}\right]:P_2\to P_1\oplus P_3$, 
$h_m:=\left[\begin{smallmatrix}\alpha'_m e_1 & \alpha_m ab \\ \beta_m b^\ast a^\ast & \beta'_m e_3\end{smallmatrix}\right]:P_1\oplus P_3\to P_1\oplus P_3$ ($m=1,2,\dots, k-2$), 
and $h_{k-1}:=\left[\begin{smallmatrix}\alpha_{k-1} b^\ast a^\ast & \beta'_{k-1} e_3 \end{smallmatrix}\right]:P_1\oplus P_3\to P_3$ such that
\begin{enumerate}[\upshape (i)]
  \item $\left[\begin{smallmatrix}\alpha_{k-1} b^\ast a^\ast & \beta'_{k-1} e_3 \end{smallmatrix}\right]\left[\begin{smallmatrix}0 &  ab \\  b^\ast a^\ast & 0\end{smallmatrix}\right]=0$,
  \item $\left[\begin{smallmatrix}  ab \\  0\end{smallmatrix}\right]\left[\begin{smallmatrix}\alpha_{k-1} b^\ast a^\ast & \beta'_{k-1} e_3 \end{smallmatrix}\right]
  +\left[\begin{smallmatrix}\alpha'_{k-2} e_1 & \alpha_{k-2} ab \\ \beta_{k-2} b^\ast a^\ast & \beta'_{k-2} e_3\end{smallmatrix}\right]\left[\begin{smallmatrix}0 &  ab \\  b^\ast a^\ast & 0\end{smallmatrix}\right]=0$,
  \item  $\left[\begin{smallmatrix}0 &  ab \\  b^\ast a^\ast & 0\end{smallmatrix}\right]
  \left[\begin{smallmatrix}\alpha'_{m} e_1 & \alpha_{m} ab \\ \beta_{m} b^\ast a^\ast & \beta'_{m} e_3\end{smallmatrix}\right]
  +\left[\begin{smallmatrix}\alpha'_{m-1} e_1 & \alpha_{m-1} ab \\ \beta_{m-1} b^\ast a^\ast & \beta'_{m-1} e_3\end{smallmatrix}\right]\left[\begin{smallmatrix}0 &  ab \\  b^\ast a^\ast & 0\end{smallmatrix}\right]=0$ ($m=k-2,\dots,2$),
  \item $\left[\begin{smallmatrix}0 &  ab \\  b^\ast a^\ast & 0\end{smallmatrix}\right]
  \left[\begin{smallmatrix}\alpha'_{1} e_1 & \alpha_{1} ab \\ \beta_{1} b^\ast a^\ast & \beta'_{1} e_3\end{smallmatrix}\right]
  +\left[\begin{smallmatrix}\alpha_0 a \\ \beta_0 b^\ast \end{smallmatrix}\right]\left[\begin{smallmatrix} a^\ast &  b\end{smallmatrix}\right]=0$,
  \item $
  \left[\begin{smallmatrix} a^\ast &  b \end{smallmatrix}\right]\left[\begin{smallmatrix}\alpha_0 a \\ \beta_0 b^\ast \end{smallmatrix}\right]=a^\ast a$.
\end{enumerate}
By (i), (ii), (iii), and (iv), we have $\beta'_{k-1}=\alpha'_{k-2}=\beta'_{k-2}=\alpha'_{k-3}=\cdots=\beta'_2=\alpha'_1=\beta'_1=\alpha_0=\beta_0=0$.
This contradicts (v). Therefore, we have $g_k\ne 0$.

(4). If $t\ge l+1$, then we have $\Hom_{\Kb(\proj A)}(Y_k[t],Y_l)=0$. Furthermore, we can check that 
$\Hom_{\Kb(\proj A)}(Y_k[l],Y_l)=0$. Therefore, we may assume $l-t\ge 1$.

For $1\le m\le l -t $, 
% we define $\phi_{m,1,3}\in \Hom_{\Kb(\proj A)}(Y_k[t],Y_l)$ as follows:
the morphism $\phi_{m,1,3} \in \Hom_{\Kb(\proj A)}(Y_k[t],Y_l)$ 
is defined as the following map of complexes, 
whose only non-trivial component is $b^\ast a^\ast$ at degree $-(m+t)$:
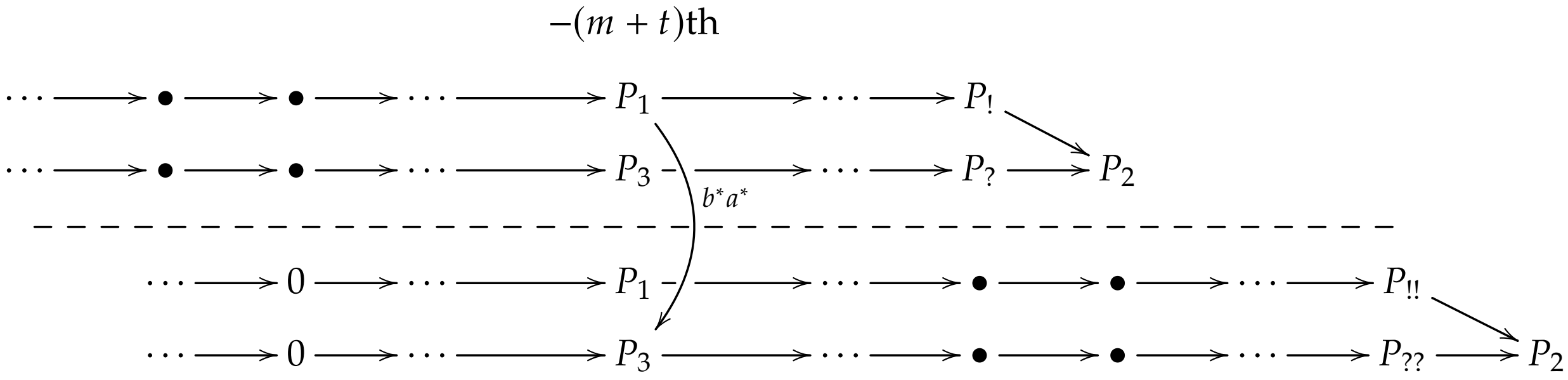
\[ \xymatrix@R=6pt{
   & & & & -(m+t)\mathrm{th} & & & & & \\
 \cdots \ar[r] & \bullet \ar[r] & \bullet \ar[r] & \cdots \ar[r] & P_1 \ar[r] \ar@/^18pt/[dddd]^(0.4){b^\ast a^\ast} & \cdots \ar[r] & P_{!} \ar[rd] & & & \\
 \cdots \ar[r] & \bullet \ar[r] & \bullet \ar[r] & \cdots \ar[r] & P_3 \ar[r]|(.25)\hole & \cdots \ar[r] & P_{?} \ar[r] & P_2 & & \\
 \ar@{--}[rrrrrrrrr] & & & & & & & & & \\
 & \cdots \ar[r] & 0 \ar[r] & \cdots \ar[r] & P_1 \ar[r]|(.25)\hole & \cdots \ar[r] & \bullet \ar[r] & \bullet \ar[r] & \cdots \ar[r] & P_{!!} \ar[rd] & \\
 & \cdots \ar[r] & 0 \ar[r] & \cdots \ar[r] & P_3 \ar[r] & \cdots \ar[r] & \bullet \ar[r] & \bullet \ar[r] & \cdots \ar[r] & P_{??} \ar[r] & P_2 \\
} \]
  For $1\le m\le l -t-1 $, 
  we also define $\phi_{m,3,1}\in \Hom_{\Kb(\proj A)}(Y_k[t],Y_l)$  as the following map of complexes, 
whose only non-trivial component is $ab$ at degree $-(m+t)$:

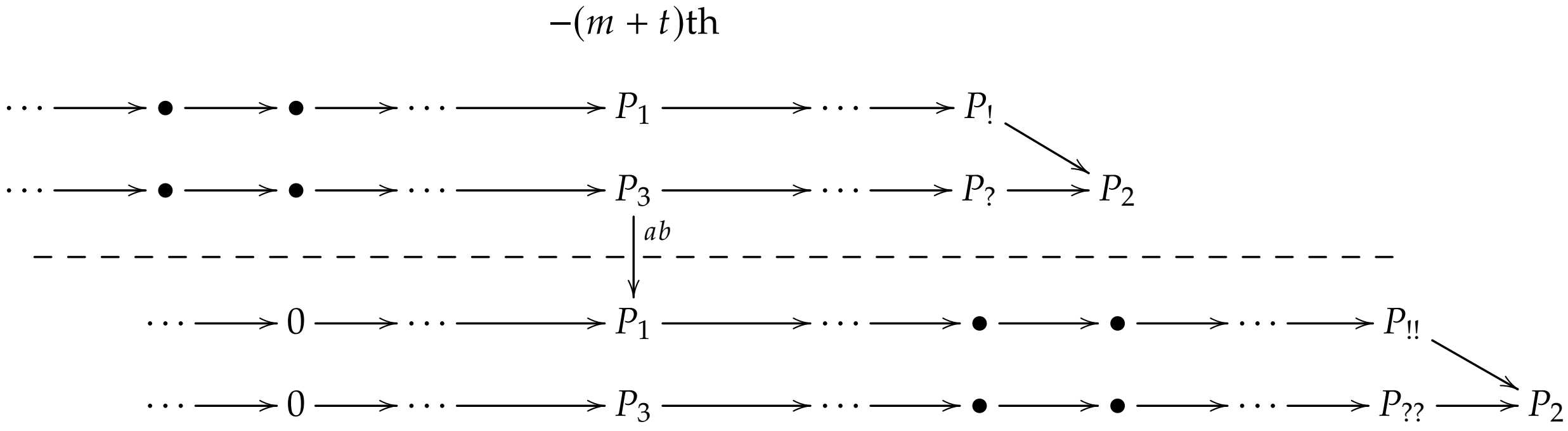
\[\xymatrix@R=9pt{
           &           &            &               &     -(m+t)\mathrm{th}              &              &                    &               &               & \\
 \cdots \ar[r] &  \bullet \ar[r] & \bullet \ar[r] & \cdots \ar[r] & P_1 \ar[r] & \cdots \ar[r] & P_{!} \ar[rd] & &&&\\
 \cdots \ar[r] & \bullet \ar[r] & \bullet \ar[r] &\cdots  \ar[r] & P_3 \ar[dd]^(0.3){ab} \ar[r]& \cdots \ar[r] &  P_{?} \ar[r] & P_2 &&&   \\
  \ar@{--}[rrrr] & & & & \ar@{--}[rrrrr]& & & & & \\
               & \cdots \ar[r] & 0 \ar[r] & \cdots \ar[r] & P_1 \ar[r]&                \cdots \ar[r] & \bullet \ar[r] & \bullet \ar[r] & \cdots \ar[r] & P_{!!} \ar[rd] &  \\
               & \cdots \ar[r] & 0 \ar[r] & \cdots \ar[r] & P_3 \ar[r]& \cdots \ar[r]  & \bullet \ar[r] & \bullet \ar[r] & \cdots \ar[r] & P_{??}  \ar[r] & P_2    \\}
  \]
 One can check that $\{\phi_{1,1,3},\dots,\phi_{l-t,1,3},\phi_{1,3,1},\dots,\phi_{l-t-1,3,1}\}$ 
 generates $\Hom_{\Kb(\proj A)}(Y_k[t],Y_l)$ as a $\k$-vector space. 
 Since $\phi_{m,1,3}+\phi_{m+1,3,1}=0=\phi_{m,3,1}+\phi_{m+1,1,3}$, and $\phi_{1,1,3}=0=\phi_{1,3,1}$, 
 we have the assertion. 
\end{proof}

\begin{lemma}
  \label{lemma:p1y_kyk+1}
  \begin{enumerate}[{\upshape (1)}]
  \item $T(3223)=P_1\oplus Y_{2}\oplus \complex{ab}[1]$ and $Y_2\oplus \complex{ab}[1]\in \left(\bigcap_{t\in \Z} {}^{\perp}P_1[t]\right) \cap P_1^{\perp}$.
  \item $P_1\oplus Y_k\oplus Y_{k+1}$ and $P_1\oplus \complex{ab}[k] \oplus Y_{k+1}$ are basic silting objects with $Y_k\in \left(\bigcap_{t\in \Z} {}^{\perp}P_1[t]\right) \cap P_1^{\perp}$
  for each $k\in \Z_{\ge 2}$.
  \item  We have a path of silting mutations:
  \[
    P_1\oplus  Y_{k} \oplus \complex{ab}[k-1]  \to P_1\oplus Y_{k}\oplus Y_{k+1} \to P_1\oplus \complex{ab}[k] \oplus  Y_{k+1}\to P_1\oplus \complex{ab}[k] \oplus  Y_{k}[1].
  \]
  \end{enumerate}
\end{lemma}
\begin{proof}
  (1). The assertion (1) follows from direct calculation.

  (2) and (3). We assume $k\ge 2$ and $P_1\oplus  Y_{k} \oplus \complex{ab}[k-1]$ is a basic silting object with 
    $Y_k\oplus \complex{ab}[k-1]\in \left(\bigcap_{t\in \Z} {}^{\perp}P_1[t]\right)\cap P_1^{\perp}$.
     By Lemma~\ref{lemma:mutation_phiu}, it is sufficient to show the existence of the following path:
    \[
     P_1\oplus  Y_{k} \oplus \complex{ab}[k-1] \to P_1\oplus Y_{k}\oplus Y_{k+1} 
      \to P_1\oplus \complex{ab}[k] \oplus  Y_{k+1}\to P_1\oplus \complex{ab}[k] \oplus  Y_{k}[1]
    \]
  Since $\Hom_{\Kb(\proj A)}(\complex{ab}[k-1],P_1)=0$, it follows from Lemma~\ref{lemma:dimY} (1) that
  $f_{k}$ is a minimal left $\add (P_1\oplus Y_k)$-approximation of $\complex{ab}[k-1]$.
  Since $Y_{k+1}$ is isomorphic to the mapping cone of $f_k$, we have $P_1\oplus Y_{k}\oplus Y_{k+1}\in \silt A$ and
  the following triangle:
\[
\complex{ab}[k-1]\xrightarrow{f_k} Y_k \xrightarrow{f'_k} Y_{k+1} \xrightarrow{f''_k} \complex{ab}[k].
\] 
Applying $\Hom_{\Kb(\proj A)}(Y_k,-)$ to the above triangle, we obtain the following exact sequence:
\[
\Hom_{\Kb(\proj A)}(Y_k,Y_k)\to \Hom_{\Kb(\proj A)}(Y_k,Y_{k+1}) \to \Hom_{\Kb(\proj A)}(Y_k,\complex{ab}[k])=0
\]
By Lemma~\ref{lemma:dimY} (2), we have $\Hom_{\Kb(\proj A)}(Y_k,Y_k)=\k \mathrm{id}\ne 0$. 
Therefore, we have 
\[
\Hom_{\Kb(\proj A)}(Y_k,Y_{k+1})=\k f'_k.
\]
If $f'_k=0$, then $f_k$ is a split epimorphism. Since $\complex{ab}$ and $Y_k$ are indecomposable, the morphism $f_k$ is an isomorphism
and $Y_{k+1}=0$. This is a contradiction. Therefore, we have $f'_k\ne 0$.
Since $\Hom_{\Kb(\proj A)}(Y_k,P_1)=0$, the morphism $f'_k$ is a minimal left $\add (P_1\oplus Y_{k+1})$-approximation of $Y_k$.
In particular, $\mu_{Y_k} (P_1\oplus Y_k\oplus Y_{k+1}) = P_1\oplus \complex{ab}[k] \oplus Y_{k+1}\in \silt A$
and $Y_{k+1}\in \left(\bigcap_{t\in \Z} {}^{\perp}P_1[t]\right)\cap P_1^{\perp}$.

Applying $\Hom_{\Kb(\proj A)}(Y_{k+1},-)$ to the above triangle, we obtain the following exact sequence:
\[
\Hom_{\Kb(\proj A)}(Y_{k+1},Y_{k+1})\to \Hom_{\Kb(\proj A)}(Y_{k+1},\complex{ab}[k]) \to \Hom_{\Kb(\proj A)}(Y_{k+1},Y_k[1])=0
\]
By Lemma~\ref{lemma:dimY} (2), we have $\Hom_{\Kb(\proj A)}(Y_{k+1},Y_{k+1})=\k \mathrm{id}\ne 0$. 
Therefore, we have 
\[
\Hom_{\Kb(\proj A)}(Y_{k+1},\complex{ab}[k])=\k f''_k.
\]
If $f''_k=0$, then $f'_k$ is a split epimorphism. Since $Y_k$ and $Y_{k+1}$ are indecomposable, the morphism $f'_k$ is an isomorphism
and $\complex{ab}[k]=0$. This is a contradiction. Therefore, we have $f''_k\ne 0$.
Since $\Hom_{\Kb(\proj A)}(Y_{k+1},P_1)=0$, the morphism $f''_k$ is a minimal left $\add (P_1\oplus \complex{ab}[k])$-approximation of $Y_{k+1}$.
In particular, $\mu_{Y_{k+1}}(P_1\oplus \complex{ab}[k] \oplus Y_{k+1})=P_1\oplus \complex{ab}[k] \oplus Y_{k}[1]
\in \silt A$.
\end{proof}

Let $Z_{k+1}$ be a mapping cone of $0\ne g_{k}:Y_{k+1}\to Y_k$ in Lemma~\ref{lemma:dimY} (3).
By Lemma~\ref{lemma:p1y_kyk+1} (2), we have that $g_k$ is not an isomorphism and $Z_{k+1}\ne 0$.
Furthermore, we have the following lemma.
\begin{lemma}
  \label{lemma:3223_hom}
Let $k\ge 2$ and $t\ge 0$. Consider the following triangle:
\[
  Y_{k+1} \xrightarrow{g_k} Y_k \xrightarrow{g'_k} Z_{k+1} \xrightarrow{g''_k} Y_{k+1}[1]
\] 
\begin{enumerate}[{\upshape (1)}]
\item We have the following equations:
\[
\begin{aligned}
  \Hom_{\Kb(\proj A)}(Y_{k+1}[t+1],Z_{k+1})&=0\\
  \Hom_{\Kb(\proj A)}(Z_{k+1}[t],Y_k)&=0\\
\end{aligned}
\]
\item $g_k$ is a minimal left $\add (P_1\oplus Y_{k})$-approximation of $Y_{k+1}$.
In particular, $P_1\oplus Y_k\oplus Z_{k+1}\in \silt A$ and $Z_{k+1}\in \left(\bigcap_{t\in \Z}{}^{\perp}P_1[t]\right)\cap P_1^{\perp}$.
\item $\Hom_{\Kb(\proj A)}(Y_{k},Z_{k+1})=\k g'_k\ne 0$. 
In particular, $g'_k$ is a minimal left $\add (P_1\oplus Z_{k+1})$-approximation of $Y_k$ and 
$P_1\oplus Y_{k+1}[1]\oplus Z_{k+1}\in \silt A$.
\item $\Hom_{\Kb(\proj A)}(Z_{k+1},Y_{k+1}[1])=\k g''_k\ne 0$. 
In particular, $g''_k$ is a minimal left $\add (P_1\oplus Y_{k+1}[1])$-approximation of $Z_{k+1}$
 and $P_1\oplus Y_{k+1}[1]\oplus Y_{k}[1]\in \silt A$.
\item $\Hom_{\Kb(\proj A)}(Z_{k+1},Z_{k+1})=\k \mathrm{id}\ne 0$.
\end{enumerate}
\end{lemma}
\begin{proof}
  By Lemma~\ref{lemma:p1y_kyk+1}, we have
  \[
  \Hom_{\Kb(\proj A)}(Y_{k},P_1)=0.
  \]

(1). By applying $\Hom_{\Kb(\proj A)}(Y_{k+1}[t+1],-)$ to the triangle
\[
  Y_{k+1} \xrightarrow{g_k} Y_k \xrightarrow{g'_k} Z_{k+1} \xrightarrow{g''_k} Y_{k+1}[1],
\]
we obtain the following exact sequence:
\[
  \Hom_{\Kb(\proj A)}(Y_{k+1}[t+1],Y_k)\to \Hom_{\Kb(\proj A)}(Y_{k+1}[t+1],Z_{k+1}) \to \Hom_{\Kb(\proj A)}(Y_{k+1}[t+1],Y_{k+1}[1])
\]
By Lemma~\ref{lemma:dimY} (2) and (4), we have the following equations:
\[\Hom_{\Kb(\proj A)}(Y_{k+1}[t+1],Y_k)=0,\ \Hom_{\Kb(\proj A)}(Y_{k+1}[t+1],Y_{k+1}[1])=
\begin{cases}\k \mathrm{id}& (t=0)\\ 0 & (t\ge 1)\end{cases}\]

To check $\Hom_{\Kb(\proj A)}(Y_{k+1}[t+1],Z_{k+1})=0$, we may assume $t=0$.
If $\Hom_{\Kb(\proj A)}(Y_{k+1}[t+1],Z_{k+1})\ne 0$, then
$g''_{k}$ is a split epimorphism. This implies $g_k=0$, which is a contradiction.

By applying $\Hom_{\Kb(\proj A)}(-,Y_k)$ to the triangle
\[
  Y_{k+1}[t] \xrightarrow{g_k[t]} Y_k[t] \xrightarrow{g'_k[t]} Z_{k+1}[t] \xrightarrow{g''_k[t]} Y_{k+1}[t+1],
\]
we obtain the following exact sequence:
\[
  \Hom_{\Kb(\proj A)}(Y_{k+1}[t+1],Y_k)\to \Hom_{\Kb(\proj A)}(Z_{k+1}[t],Y_k) 
  \to \Hom_{\Kb(\proj A)}(Y_{k}[t],Y_{k})
\]
By Lemma~\ref{lemma:dimY} (2) and (4), we have the following equations:
\[
  \Hom_{\Kb(\proj A)}(Y_{k+1}[t+1],Y_k)=0,\ \Hom_{\Kb(\proj A)}(Y_{k}[t],Y_{k})=
  \begin{cases}\k \mathrm{id}& (t=0)\\ 0 & (t\ge 1)\end{cases}
\] 
To check $\Hom_{\Kb(\proj A)}(Z_{k+1}[t],Y_{k})=0$, we may assume that $t=0$. 
If $\Hom_{\Kb(\proj A)}(Z_{k+1}[t],Y_{k})\ne 0$, then
$g'_{k}$ is a split monomorphism. This implies $g_k=0$ which is a contradiction.

(2). The assertion follows from Lemma~\ref{lemma:mutation_phiu}, Lemma~\ref{lemma:dimY} (3) and Lemma~\ref{lemma:p1y_kyk+1} (2).
% and $\Hom_{\Kb(\proj A)}(Y_{k+1},P_1)=0$.

(3). 
By applying $\Hom_{\Kb(\proj A)}(Y_{k},-)$ to the triangle
\[
  Y_{k+1} \xrightarrow{g_k} Y_k \xrightarrow{g'_k} Z_{k+1} \xrightarrow{g''_k} Y_{k+1}[1],
\]
we obtain the following exact sequence:
\[
  \Hom_{\Kb(\proj A)}(Y_{k},Y_k)\to \Hom_{\Kb(\proj A)}(Y_{k},Z_{k+1}) \to \Hom_{\Kb(\proj A)}(Y_{k},Y_{k+1}[1])
\]
By Lemma~\ref{lemma:dimY} (2) and Lemma~\ref{lemma:p1y_kyk+1} (2), we have the following equations:
\[\Hom_{\Kb(\proj A)}(Y_{k},Y_{k})
=\k \mathrm{id}\ne 0,\ \Hom_{\Kb(\proj A)}(Y_{k},Y_{k+1}[1])=0
\]
This shows $\Hom_{\Kb(\proj A)}(Y_k, Z_{k+1})=\k g'_k$.
If $g'_k=0$, then $g_k$ is a split epimorphism. Since $Y_k$ and $Y_{k+1}$ are indecomposable, we have $Y_k\simeq Y_{k+1}$.
This is a contradiction. Therefore, we have $g'_k\ne 0$.
Then the assertion (3) follows from Lemma~\ref{lemma:p1y_kyk+1} (2).
% $\Hom_{\Kb(\proj A)}(Y_k,P_1)=0$ and the assertion (2).

(4). By applying $\Hom_{\Kb(\proj A)}(-,Y_{k+1}[1])$ to the triangle
\[
  Y_{k+1} \xrightarrow{g_k} Y_k \xrightarrow{g'_k} Z_{k+1} \xrightarrow{g''_k} Y_{k+1}[1],
\]
we obtain the following exact sequence:
\[
  \Hom_{\Kb(\proj A)}(Y_{k+1}[1],Y_{k+1}[1])\to \Hom_{\Kb(\proj A)}(Z_{k+1},Y_{k+1}[1]) 
  \to \Hom_{\Kb(\proj A)}(Y_{k},Y_{k+1}[1])
\]
By Lemma~\ref{lemma:dimY} (2) and Lemma~\ref{lemma:p1y_kyk+1} (2), we have the following equations:
\[\Hom_{\Kb(\proj A)}(Y_{k+1}[1],Y_{k+1}[1])
=\k \mathrm{id}\ne 0,\ 
\Hom_{\Kb(\proj A)}(Y_{k},Y_{k+1}[1])=0
\]
This shows $\Hom_{\Kb(\proj A)}(Z_{k+1}, Y_{k+1}[1])=\k g''_k$. 
If $g''_k=0$, then $g'_k$ is a split epimorphism. Since $Y_k$ is indecomposable and $Z_{k+1}\ne 0$, the morphism
$g'_k$ is an isomorphism and $Y_{k+1}=0$. This is a contradiction.
Therefore, we have $g''_k\ne 0$.
Since $\Hom_{\Kb(\proj A)}(Z_{k+1},P_1)=0$ by (2), the assertion (4) follows from (3).

(5). 
By applying $\Hom_{\Kb(\proj A)}(Z_{k+1},-)$ to the triangle
\[
  Y_{k+1} \xrightarrow{g_k} Y_k \xrightarrow{g'_k} Z_{k+1} \xrightarrow{g''_k} Y_{k+1}[1],
\]
we obtain the following exact sequence:
\[
  \Hom_{\Kb(\proj A)}(Z_{k+1},Y_k)\to \Hom_{\Kb(\proj A)}(Z_{k+1},Z_{k+1}) \to \Hom_{\Kb(\proj A)}(Z_{k+1},Y_{k+1}[1])
\]
By (1) and (4), we have the following equations:
\[\Hom_{\Kb(\proj A)}(Z_{k+1},Y_{k})=0,\ \Hom_{\Kb(\proj A)}(Z_{k+1},Y_{k+1}[1])=\k g''_{k}
\]
This shows the assertion (5).
\end{proof}
\subsubsection{Proof of Lemma~\ref{lemma:start3223} (1)}
Since $T(3223)=P_1\oplus Y_2\oplus \complex{ab}[1]$ (Lemma~\ref{lemma:p1y_kyk+1} (1)), 
we can check this assertion by direct calculation.
\subsubsection{Proof of Lemma~\ref{lemma:start3223} (2)}
Assume that $\j$ is a sequence of $\{2,3\}$ and 
$\i$ is a sequence of length $\ell$ starting with $(3223\ast \j \ast 1)$.
By Lemma~\ref{lemma:mutation_phiu}, Lemma~\ref{lemma:mutation_reduced} (2), and Lemma~\ref{lemma:p1y_kyk+1} (1), we have
\[
T(3223 \ast \j \ast 1) = T(32231 \ast \j).
\]
% holds for any sequence $\j$ consisting of $\{2,3\}$. 
Note that $T(32231)=P_1[1]\oplus Y_2\oplus \complex{ab}[1]$.
Then we have the following mutation sequence:
\[
T(31231)\underset{\text{Table~\ref{table:silting_list}}}{=} P_3[1] \oplus \complex{\left[\begin{smallmatrix}a^\ast & b\end{smallmatrix}\right]}\oplus P_1[1]
\to Y_2 \oplus \complex{\left[\begin{smallmatrix}a^\ast & b\end{smallmatrix}\right]}\oplus P_1[1]
\to Y_2 \oplus \complex{ab}[1] \oplus P_1[1] \simeq T(32231)
\]
Since $T(312)$ is a tilting object, there is a sequence $\i'$ of length $\ell-1$ such that $\E(\i')\cong \E(\i)$. 
\subsubsection{Proof of Lemma~\ref{lemma:start3223} (3)}
Assume that $\i$ is a sequence of length $\ell$ starting with $(32232)$. 
We note that $T(32232)=P_1\oplus \complex{b}[1]\oplus \complex{ab}[1]$.
Furthermore, we have the following path:
\[
  T(2322)\underset{\text{Table~\ref{table:silting_list}}}{=} P_{1} \oplus \complex{b}[1]\oplus \complex{a}
  \to P_{1} \oplus \complex{b}[1] \oplus \complex{ab}[1] = T(32232)
\]
Since $T(2)$ is a tilting object, there is a sequence $\i'$ of length $\ell-1$ such that $\E(\i')\cong \E(\i)$.
\subsubsection{Proof of Lemma~\ref{lemma:start3223} (4)}
We note that $T(3223)=P_1\oplus Y_2\oplus \complex{ab}[1]$ (Lemma~\ref{lemma:p1y_kyk+1} (1))
and $T(32233)=P_1\oplus Y_2\oplus Y_3$ (Lemma~\ref{lemma:p1y_kyk+1} (2), (3)).
By Lemma~\ref{lemma:mutation_phiu}, Lemma~\ref{lemma:p1y_kyk+1}, and Lemma~\ref{lemma:3223_hom}, 
the objects $Y_k[t]$ and $Z_{k+1}[t]$ lie in 
$\left(\bigcap_{s\in \Z} {}^{\perp}P_1[s]\right) \cap P_1^{\perp}$ for all $(k,t)\in \Z_{\ge 2}\times \Z_{\ge 0}$.
Then (4) follows from the following lemma.
\begin{lemma}
  \label{lemma:silting32233}
  Let $\i$ be as in Lemma~\ref{lemma:start3223} (4).
  One of the following statements holds:
  \begin{enumerate}[{\upshape (a)}]
  \item $T(\i)$ is isomorphic to one of the following objects.
      \begin{enumerate}[{\upshape (i)}]
      \item $P_1\oplus (Y_k\oplus Y_{k+1})[t]$ $(k\ge 2, t\ge 0)$
      \item $P_1\oplus (\complex{ab}[k-1]\oplus Y_k)[t]$ $(k\ge 3, t\ge 0)$
      \item $P_1\oplus (Y_{k}\oplus Z_{k+1}[t])[s]$ $(k\ge 2,\ t,s\ge 0)$
      \item $P_1\oplus (Y_{k+1}[t+1]\oplus Z_{k+1})[s]$ $(k\ge 2,\ t,s\ge 0)$
     \end{enumerate}
    In particular, $\E(\i)$ is isomorphic to one of the following algebras, 
    all of which belong to $\mathcal{E}$ (corresponding to (i)--(ii) with $t\ge 0$, (iii)--(iv) with $t=0$, and (iii)--(iv) 
    with $t \ge 1$, respectively):
  \[
  \k\times \left(\Bbbk[\xymatrix{\bullet\ar@<1mm>^x[r]&\bullet \ar^{y}@<1mm>[l]}]/\langle x y,yx \rangle\right),\ 
  \k\times \Bbbk[\xymatrix{\bullet\ar^x[r]&\bullet} ],\
  \k\times \k\times \k 
  \]
  \item There are $X\in \bigcap_{s\in \Z}{}^{\perp}P_1[s]$, $t\ge 1$, and a sequence $\i'$ shorter than $\i$
  such that $T(\i')\simeq P_1\oplus X$ and $T(\i)\simeq P_1\oplus X[t]$. 
  In particular, $\E(\i)\cong \End_{\Kb(\proj A)}(P_1)\times \End_{\Kb(\proj A)}(X[t])\cong
  \End_{\Kb(\proj A)}(P_1)\times \End_{\Kb(\proj A)}(X) \cong \End_{\Kb(\proj A)}(P_1\oplus X)_e$ holds for 
  $e=(P_1\oplus X \xrightarrow{p} P_1 \xrightarrow{i} P_1\oplus X)\in \End_{\Kb(\proj A)}(P_1\oplus X)$, where $p$ is the canonical projection
  and $i$ is the canonical injection.
  (Note that we have $e \End_{\Kb(\proj A)}(P_1\oplus X)(1-e)\simeq \Hom_{\Kb(\proj A)}(X,P_1)=0$.)
  \end{enumerate}
\end{lemma}
\begin{proof}
  By Lemma~\ref{lemma:p1y_kyk+1} (1)--(2) and Lemma~\ref{lemma:3223_hom} (2), the following objects are in $\left(\bigcap_{s\in \mathbb{Z}} {^{\perp}}P_1[s]\right)\cap P_1^{\perp}$:
  \[
  \complex{ab}[t+1],\ Y_k[t],\ Z_{k+1}[t]\ (t\ge 0,\ k\ge 2)
  \]

  First, we show that objects (i)--(iv) are silting.
  By Lemma~\ref{lemma:mutation_reduced} (1) and Lemma~\ref{lemma:p1y_kyk+1} (2), 
  objects (i) and (ii) are silting.
  By Lemma~\ref{lemma:3223_hom} (2)--(3), 
  $P_1\oplus Y_k\oplus Z_{k+1}$ and $P_1\oplus Y_{k+1}[1]\oplus Z_{k+1}$ are in $\silt A$
  for each $k\ge 2$. 
  By Lemma~\ref{lemma:3223_hom} (1)--(3), we have paths 
  \begin{enumerate}[{\upshape (I)}]
    \item $P_1\oplus Y_k\oplus Z_{k+1} \to P_1\oplus Y_k\oplus Z_{k+1}[1] \to \cdots \to P_1\oplus Y_k\oplus Z_{k+1}[t] \to \cdots$
    \item $P_1\oplus Y_{k+1}[1]\oplus Z_{k+1} \to P_1\oplus Y_{k+1}[2]\oplus Z_{k+1}\to \cdots \to P_1\oplus Y_{k+1}[t+1]\oplus Z_{k+1}\to \cdots$
  \end{enumerate}
  In particular, $P_1\oplus Y_k\oplus Z_{k+1}[t]$ and $P_1\oplus Y_{k+1}[t+1]\oplus Z_{k+1}$ are in $\silt A$ for each $t\ge 0$.
  By Lemma~\ref{lemma:mutation_reduced} (1), 
  objects (iii) and (iv) are in $\silt A$.

  We prove the assertion by induction on the length of $\i$.
  If $\i=(32233)$, then $T(\i)=P_1\oplus Y_2\oplus Y_3$. In particular, statement (a) holds.
  Assume that the length of $\i$ is greater than $5$ and write $\i=\j\ast i$, where $\j$ is a sequence of $\{2,3\}$ starting with $(32233)$ 
  and $i\in \{2,3\}$.
  If $\j$ satisfies (b), then $\i$ also satisfies (b) by Lemma~\ref{lemma:mutation_phiu} and Lemma~\ref{lemma:mutation_reduced} (1).
  Therefore, we may assume $\j$ satisfies (a).
  % $T:=T(\j)$ is isomorphic to one of the objects (i)--(iv).
    
  Assume $T(\j)\simeq P_1\oplus (Y_k\oplus Y_{k+1})[t]$ $(k \ge 2, t\ge 0)$.
  Note that $T(\i)$ is obtained by mutating $T(\j)$ at either $Y_k[t]$ or $Y_{k+1}[t]$. 
  By Lemma~\ref{lemma:mutation_reduced} (1), 
  Lemma~\ref{lemma:p1y_kyk+1} (3), and Lemma~\ref{lemma:3223_hom} (2), we have the following:
  \begin{itemize}
  \item $\mu_{Y_k[t]} T(\j) \simeq  P_1\oplus (\complex{ab}[k]\oplus Y_{k+1})[t]$
  \item $\mu_{Y_{k+1}[t]} T(\j) \simeq P_1\oplus (Y_k\oplus Z_{k+1})[t]$
  \end{itemize}
  Therefore, $T(\i)$ is isomorphic to either $P_1\oplus (\complex{ab}[k]\oplus Y_{k+1})[t]$
  or $P_1\oplus (Y_k\oplus Z_{k+1})[t]$. In particular, $\i$ satisfies (a).

  Assume $T(\j)\simeq P_1\oplus (\complex{ab}[k-1]\oplus Y_{k})[t]$ $(k\ge 3, t\ge 0)$.
  Note that $T(\i)$ is obtained by mutating $T(\j)$ at either 
  $\complex{ab}[k-1+t]$ or $Y_{k}[t]$. 
  By Lemma~\ref{lemma:mutation_reduced} (1) and Lemma~\ref{lemma:p1y_kyk+1} (3), we have the following:
  \begin{itemize}
  \item $\mu_{\complex{ab}[k-1+t]} T(\j) \simeq P_1\oplus (Y_{k+1}\oplus Y_{k})[t]$ 
  \item $\mu_{Y_{k}[t]} T(\j) \simeq  P_1\oplus \complex{ab}[k-1+t]\oplus Y_{k-1}[t+1]\simeq 
  P_1\oplus (\complex{ab}[k-2]\oplus Y_{k-1})[t+1]$
  \end{itemize}
  Therefore, $T(\i)$ is isomorphic to either $P_1\oplus (Y_{k+1}\oplus Y_{k})[t]$ or $P_1\oplus (\complex{ab}[k-2]\oplus Y_{k-1})[t+1]$.
  If $T(\i)\simeq P_1\oplus (Y_{k+1}\oplus Y_{k})[t]$, then $\i$ satisfies (a).
  If $T(\i)\simeq P_1\oplus (\complex{ab}[k-2]\oplus Y_{k-1})[t+1]$ and $k\ge 4$, then $\i$ satisfies (a).
  If $T(\i)\simeq P_1\oplus (\complex{ab}[1]\oplus Y_{2})[t+1]$, then $\i$ satisfies (b). Indeed, 
  we have
  $P_1\oplus \complex{ab}[1]\oplus Y_{2}\simeq T(3223)$ with $\complex{ab}[1]\oplus Y_{2}\in \bigcap_{s\in \Z}{}^{\perp}P_1[s]$. 
  
  Assume $T(\j)\simeq P_1\oplus (Y_{k}\oplus Z_{k+1}[t])[s]$ $(k\ge 2,\ t,s\ge 0)$.
  Note that $T(\i)$ is obtained by mutating $T(\j)$ at either $Y_k[s]$ or $Z_{k+1}[t+s]$.
  By Lemma~\ref{lemma:mutation_reduced} (1), Lemma~\ref{lemma:3223_hom} (3), and the path (I), we have 
  $\Hom_{\Kb(\proj A)}(Y_{k}[s],P_1\oplus Z_{k+1}[s+t])=0$ (for each $s\ge 0$ and $t\ge 1$) and the following:
  \begin{itemize}
    \item $\mu_{Y_k[s]} T(\j) \simeq  
    \begin{cases}
      P_1\oplus (Y_{k+1}[1]\oplus Z_{k+1})[s] & (t= 0) \\
      P_1\oplus (Y_{k}\oplus Z_{k+1}[t-1])[s+1] & (t\ge 1)  \\   
    \end{cases}
    $
    \item $\mu_{Z_{k+1}[t+s]} T(\j) \simeq  P_1\oplus (Y_{k}\oplus Z_{k+1}[t+1])[s]
    $
 \end{itemize}
 Therefore, $T(\i)$ is isomorphic to either
 $P_1\oplus (Y_{k+1}[1]\oplus Z_{k+1})[s]$, 
 $P_1\oplus (Y_{k}\oplus Z_{k+1}[t-1])[s+1]$ $(t\ge 1)$, or 
 $P_1\oplus (Y_{k}\oplus Z_{k+1}[t+1])[s]$.
 In particular, $\i$ satisfies (a).

 Assume $T(\j)\simeq P_1\oplus (Y_{k+1}[t+1]\oplus Z_{k+1})[s]$ $(k\ge 2,\ t,s\ge 0)$.
 Note that $T(\i)$ is obtained by mutating $T(\j)$ at either $Y_{k+1}[t+1+s]$ or 
 $Z_{k+1}[s]$.
 By Lemma~\ref{lemma:mutation_reduced} (1), Lemma~\ref{lemma:3223_hom} (4), and the path (II),
 we have $\Hom_{\Kb(\proj A)}(Z_{k+1}[s],P_1\oplus Y_{k+1}[s+t+1])=0$ (for each $s\ge 0$ and $t\ge 1$)
 and the following:
 \begin{itemize}
    \item $\mu_{Y_{k+1}[t+1+s]} T(\j) \simeq  P_1\oplus (Y_{k+1}[t+2]\oplus Z_{k+1})[s]$.
    \item $\mu_{Z_{k+1}[s]} T(\j) \simeq  
    \begin{cases}
      P_1\oplus (Y_{k+1}\oplus Y_{k})[s+1] & (t= 0) \\
      P_1\oplus (Y_{k+1}[t]\oplus Z_{k+1})[s+1] & (t\ge 1)  \\   
    \end{cases}
    $
 \end{itemize}
 Therefore, $T(\i)$ is isomorphic to either
 $P_1\oplus (Y_{k+1}[t+2]\oplus Z_{k+1})[s]$, 
 $P_1\oplus (Y_{k+1}\oplus Y_{k})[s+1]$, or 
 $P_1\oplus (Y_{k+1}[t]\oplus Z_{k+1})[s+1]$ $(t\ge 1)$.
 In particular, $\i$ satisfies (a).
\end{proof}
\subsection{Case: Starting with $(3222)$}
\label{subsect:3222}
Let $Y_2$ be as in Subsection~\ref{subsect:3223}.
Define $0\ne f\in \Hom_{\Kb(\proj A)}(Y_2,\complex{b})$ as follows:
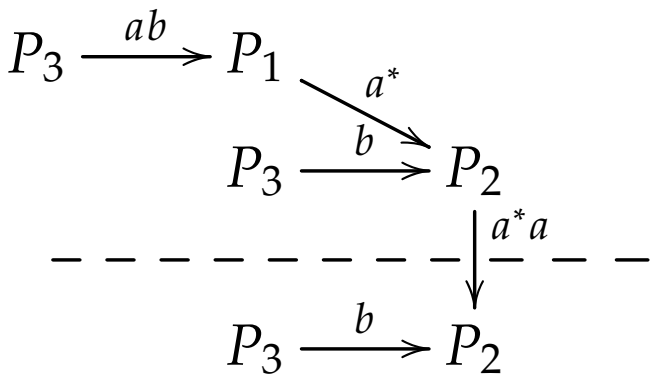
\[
\xymatrix@R=6pt{
  P_3 \ar[r]^-{ab}  & P_{1} \ar[rd]^-{a^\ast} & & \\
  &  P_{3} \ar[r]^-{b} & P_2 \ar[dd]^(0.3){a^\ast a} &   \\
  \ar@{--}[rr] & & \ar@{--}[r] & \\
  &  P_{3} \ar[r]^-{b} & P_2 &} 
\]
Then the mapping cone of $f$ is isomorphic to the complex $W:=\complex{\left[\begin{smallmatrix}a^\ast a & b \end{smallmatrix}\right],\left[\begin{smallmatrix}a^\ast & b \\ 0 & 0\end{smallmatrix}\right],\left[\begin{smallmatrix}ab\\ 0 \end{smallmatrix}\right]}$
and we have the following triangle:
\[
Y_2\xrightarrow{f} \complex{b}\xrightarrow{g} W \xrightarrow{h} Y_2[1]
\]
Since $f\ne 0$ is not an isomorphism, we have $g\ne 0$ and $h\ne 0$. 
Then we have the following statement.
\begin{lemma}
  \label{lemma:YPbW}
  Let $f$, $g$, $h$ be as above.
  \begin{enumerate}[{\upshape (1)}]
    \item $\Hom_{\Kb(\proj A)}(Y_2,\complex{b})=\Bbbk f\ne 0$ and $\Hom_{\Kb(\proj A)}(Y_2[1],\complex{b})= 0.$
    \item $\Hom_{\Kb(\proj A)}(\complex{b},W)=\Bbbk g\ne 0$ and $\Hom_{\Kb(\proj A)}(W,\complex{b})=0$.
    \item $\Hom_{\Kb(\proj A)}(W,Y_2[1])=\Bbbk h\ne 0$, 
    $\Hom_{\Kb(\proj A)}(Y_2[1],W)= 0$, and $\Hom_{\Kb(\proj A)}(Y_2,W)= 0$.
    \item $\End_{\Kb(\proj A)}(W)=\Bbbk\mathrm{id}$.
    \item $W\in \bigcap_{t\in \mathbb{Z}} {}^{\perp} P_1[t]$.
  \end{enumerate}
\end{lemma}
\begin{proof}
We note that $T(322)=P_1\oplus Y_2\oplus \complex{b}$ (Table~\ref{table:silted_length3}). 
In particular, we have 
\[
\Hom_{\Kb(\proj A)}(Y_2,\complex{b}[1])=0\text{ and }\Hom_{\Kb(\proj A)}(\complex{b},Y_2[1])=0.
\]

(1). By direct calculation, we have  (1).

(2). Applying $\Hom_{\Kb(\proj A)}(\complex{b},-)$ to the triangle 
\[
Y_2\xrightarrow{f} \complex{b}\xrightarrow{g} W \xrightarrow{h} Y_2[1],
\]
we have the following exact sequence:
\[
\Hom_{\Kb(\proj A)}(\complex{b},\complex{b})\xrightarrow{g\circ-} \Hom_{\Kb(\proj A)}(\complex{b},W)\to 0
\]
Since $\Hom_{\Kb(\proj A)}(\complex{b},\complex{b})=\Bbbk \mathrm{id}$, we have
\[
\Hom_{\Kb(\proj A)}(\complex{b},W)=\Bbbk g\ne 0
\]
Applying $\Hom_{\Kb(\proj A)}(-,\complex{b})$ to the triangle 
\[
Y_2\xrightarrow{f} \complex{b}\xrightarrow{g} W \xrightarrow{h} Y_2[1],
\]
we have the following exact sequence by (1):
\[
0\to \Hom_{\Kb(\proj A)}(W,\complex{b})\xrightarrow{-\circ g} \Hom_{\Kb(\proj A)}(\complex{b},\complex{b})\xrightarrow{-\circ f}
\Bbbk f.
\]
By 
$\Hom_{\Kb(\proj A)}(\complex{b},\complex{b})=\Bbbk \mathrm{id}$, we have
that $(-\circ f)$ is an isomorphism. Therefore, the injective map 
$(-\circ g)$ is zero. This shows 
\[
\Hom_{\Kb(\proj A)}(W,\complex{b})= 0.
\]

(3). Applying $\Hom_{\Kb(\proj A)}(-,Y_2[1])$ to the triangle 
\[
Y_2\xrightarrow{f} \complex{b}\xrightarrow{g} W \xrightarrow{h} Y_2[1],
\]
we have the following exact sequence:
\[
\Hom_{\Kb(\proj A)}(Y_2[1],Y_2[1])\xrightarrow{-\circ h} \Hom_{\Kb(\proj A)}(W,Y_2[1])\to 0
\]
By Lemma~\ref{lemma:dimY} (2), we have 
$\Hom_{\Kb(\proj A)}(Y_2[1],Y_2[1])=\Bbbk\mathrm{id}$. In particular, we have 
\[
\Hom_{\Kb(\proj A)}(W,Y_2[1])=\Bbbk h\ne 0.
\]
Applying $\Hom_{\Kb(\proj A)}(Y_2[1],-)$ to the triangle 
\[
Y_2\xrightarrow{f} \complex{b}\xrightarrow{g} W \xrightarrow{h} Y_2[1],
\]
we have the following exact sequence by (1):
\[
0 \to \Hom_{\Kb(\proj A)}(Y_2[1],W) \xrightarrow{h\circ -} \Hom_{\Kb(\proj A)}(Y_2[1],Y_2[1])
\xrightarrow{f[1]\circ-}\Bbbk f[1]
\]
By Lemma~\ref{lemma:dimY} (2), we have 
$\Hom_{\Kb(\proj A)}(Y_2[1],Y_2[1])=\Bbbk\mathrm{id}$ and 
$(f[1]\circ -)$ is an isomorphism. 
Therefore, the injective map 
$(h\circ -)$ is zero. This shows 
\[
\Hom_{\Kb(\proj A)}(Y_2[1],W)= 0.
\]
Applying $\Hom_{\Kb(\proj A)}(Y_2,-)$ to the triangle 
\[
Y_2\xrightarrow{f} \complex{b}\xrightarrow{g} W \xrightarrow{h} Y_2[1],
\]
we have the following exact sequence by (1):
\[
\Hom_{\Kb(\proj A)}(Y_2,Y_2)\xrightarrow{f\circ -} \Bbbk f
\xrightarrow{g\circ -} \Hom_{\Kb(\proj A)}(Y_2,W)
\to 0
\]
Therefore, $(f\circ -)$ is surjective and the surjective map
$(g\circ -)$ is zero. This shows 
\[
\Hom_{\Kb(\proj A)}(Y_2,W)=0.
\]

(4). Applying $\Hom_{\Kb(\proj A)}(W,-)$ to the triangle 
\[
Y_2\xrightarrow{f} \complex{b}\xrightarrow{g} W \xrightarrow{h} Y_2[1],
\]
we have the following exact sequence by (2) and (3):
\[
0\to \Hom_{\Kb(\proj A)}(W,W)\xrightarrow{h\circ-} 
\Bbbk h
\]
In particular, we have 
\[
\End_{\Kb(\proj A)}(W)=\Bbbk \mathrm{id}.
\]

(5). The assertion (5) follows from $\complex{b}\in \bigcap_{t\in \mathbb{Z}}{}^{\perp}P_1[t]$
and $Y_2\in  \bigcap_{t\in \mathbb{Z}}{}^{\perp}P_1[t]$ (Lemma~\ref{lemma:p1y_kyk+1} (1)).
\end{proof}
Since $Y_2,\complex{b}\in \bigcap_{t\in \mathbb{Z}}{}^{\perp}P_1[t]$,
it follows from Lemma~\ref{lemma:YPbW} (1), (2) that 
$f$ is a minimal left $\add (P_1\oplus \complex{b})$-approximation of $Y_2$
and $g$ is a minimal left $\add (P_1\oplus W)$-approximation of $\complex{b}$.
In particular, we have 
\begin{itemize}
  \item $T(3222)=P_1\oplus W\oplus \complex{b}$ and $W\in \bigcap_{t\in \Z} {}^\perp P_1[t]$.
  \item $\E(3222) \cong \k[\xymatrix{1&2\ar[r] &3\ar@/_12pt/[ll]}]\in \mathcal{E}.$
  \item $T(32222)=P_1\oplus W[1]\oplus \complex{b}$.
  \item $T(32223)=P_1\oplus W\oplus Y_2[1]$.
\end{itemize}
Furthermore, we have the following statement.
\begin{lemma}
  \label{start(3222)}
  Let $\i$ be a sequence of length $\ell\ge 5$ starting with $(3222)$.
  \begin{enumerate}[{\upshape (1)}]
    \item Assume that $\i$ is a sequence starting with $(32222)$.
    \begin{enumerate}[{\upshape (i)}]
      \item If $\i=(3222 \ast 2^k)$ holds for some $k\ge 1$, then $T(\i)=P_1\oplus W[k]\oplus \complex{b}$. 
      In particular, $\E(\i)$ is in $\mathcal{E}$. 
      \item If $\i$ is a sequence of length $\ell$ starting with $(3222 \ast 2^k\ast 3)$ $(k\ge 1)$, then there is a sequence $\i'$ of length $\ell'$ such that $\ell'<\ell$ 
      and $\E(\i')_e\cong \E(\i)$ holds for some idempotent $e$ satisfying $e \E(\i') (1-e)=0$.
      \item If $\i$ is a sequence of length $\ell$ starting with $(3222 \ast 2^k\ast 1)$ $(k\ge 1)$, then there is a sequence $\i'$ of length $\ell-2$ such that $\E(\i')\cong \E(\i)$.
    \end{enumerate}
    \item Assume that $\i$ is a sequence starting with $(32223)$.
    \begin{enumerate}[{\upshape (i)}]
      \item If $\i=(3222 \ast 3^k)$ holds for $k\ge 1$, then 
      $T(\i)=P_1\oplus W\oplus Y_2[k]$.
      % \complex{\left[\begin{smallmatrix} a^\ast & b \end{smallmatrix}\right],\left[\begin{smallmatrix} ab \\ 0 \end{smallmatrix}\right]}[k]$.
       In particular, $\E(\i)$ is in $\mathcal{E}$.
      \item If $\i$ is a sequence starting with $(3222 \ast 3^k\ast 2)$ $(k\ge 1)$, 
       then there is a sequence $\i'$ of length $\ell'$ such that $\ell'<\ell$
        and $\E(\i')_e\cong \E(\i)$ holds for some idempotent $e$ satisfying $e \E(\i') (1-e)=0$.
      \item If $\i$ is a sequence starting with $(3222\ast 3^{k} \ast 1)$ $(k\ge 1)$, then
       there is a sequence $\i'$ of length $\ell-1$ such that $\E(\i')\cong \E(\i)$.
    \end{enumerate}
    \item Assume that $\i$ is a sequence starting with $(32221)$.
    There is a sequence $\i'$ of length $\ell-2$ such that $\E(\i')\cong \E(\i)$.
  \end{enumerate}
\end{lemma}
We note that Lemma~\ref{start(3222)} implies that 
 the condition (a) or (b) of Claim \ref{claim:induction_step} is satisfied for this case.
\subsubsection{Proof of Lemma~\ref{start(3222)} (1)}
Note that $W[k]\in {}^{\perp} (P_1\oplus \complex{b})$ holds for each $k\ge 0$. 
Indeed, we have $W\in \bigcap_{t\in \mathbb{Z}} {}^{\perp}P_1[t]$ and $W\in {}^{\perp}\complex{b}$ (Lemma~\ref{lemma:YPbW} (2)).
Since $\complex{b}$ is two-term, we have $W[k\ge 2]\in {}^{\perp}\complex{b}$. 
Furthermore, by direct calculation, we have $W[1]\in {}^{\perp}\complex{b}$.
In particular, for each $k\ge 1$, we have 
\[
T(3222\ast 2^k)=P_1\oplus W[k]\oplus \complex{b} \text{ and }\E(3222\ast 2^k) \cong \k[\xymatrix{1&2 &3\ar@/_12pt/[ll]}]\in \mathcal{E}. 
\]
Therefore, we have the assertion (i).

We have the following statements ($k\ge 1$):
\[
\begin{aligned}
T(3222\ast 2^k \ast 3) &= P_1\oplus W[k]\oplus \complex{b}[1]\\
T(3222\ast 2^k \ast 1) &= \complex{\left[\begin{smallmatrix} a^\ast & b\end{smallmatrix}\right]}\oplus W[k]\oplus \complex{b}\\
T(3222\ast 2^k \ast 1 \ast 2) &= \complex{\left[\begin{smallmatrix} a^\ast & b\end{smallmatrix}\right]}\oplus
 W[k+1]\oplus \complex{b}=T(3222\ast 2^{k+1}\ast 1)\\
\end{aligned}
\]
In particular, for each $k\ge 1$, we have the following path:
\[
T(3222\ast 2^{k-1})=P_1\oplus W[k-1]\oplus \complex{b} \to T(3222\ast 2^k) \to T(3222\ast 2^k \ast 3)
\simeq P_1\oplus (W[k-1]\oplus \complex{b})[1]
\]
Since $W[k-1]\oplus \complex{b}\in \bigcap_{t\in \Z} {}^\perp P_1[t]$,
assertion (ii) follows from Lemma~\ref{lemma:mutation_reduced} (3).

We have the following (Table~\ref{table:silting_list}):
\[
T(322221)
=\complex{\left[\begin{smallmatrix} a^\ast & b\end{smallmatrix}\right]}\oplus W[1] \oplus \complex{b}\simeq  
T(3121111)
\]
Since $T(312)$ is a tilting object and 
\[
T(3222\ast 2^k \ast 1)= T(3222 \ast 2^{k-1} \ast 1 \ast 2)=\cdots = T(322221 \ast 2^{k-1})
\ (k\ge 1),
\] 
we have the assertion (iii). 

\subsubsection{Proof of Lemma~\ref{start(3222)} (2)}
Recall that 
\[
T(32223)=P_1\oplus W \oplus Y_2[1].
\]
By Lemma~\ref{lemma:YPbW} (3), we have 
$\Hom_{\Kb(\proj A)}(Y_2[1],W)=0$.
Furthermore, applying $\Hom_{\Kb(\proj A)}(Y_2[k\ge 2],-)$
to the triangle
\[
Y_2\xrightarrow{f} \complex{b}\xrightarrow{g} W \xrightarrow{h} Y_2[1],
\]
we have the following exact sequence:
\[
0=\Hom_{\Kb(\proj A)}(Y_2[k], \complex{b})
\to
\Hom_{\Kb(\proj A)}(Y_2[k], W)
\to 
\Hom_{\Kb(\proj A)}(Y_2[k],Y_2[1]).
\]
By Lemma~\ref{lemma:dimY} (4), we have $\Hom_{\Kb(\proj A)}(Y_2[k\ge 2],Y_2[1])=0$ and 
$\Hom_{\Kb(\proj A)}(Y_2[k\ge 2],W)=0$.
In particular, we have the following.
\begin{enumerate}
\item[($\dagger$)] $\Hom_{\Kb(\proj A)}(Y_2[k\ge 1], W)=0$
\end{enumerate}
Therefore, we obtain
\[
T(3222 \ast 3^k)=
P_1\oplus W \oplus Y_2[k]\ (k\ge 1)
\]
and 
\[
\E(3222\ast 3^k)\cong 
  \begin{cases}
    \k[\xymatrix{1&\ar[l]^x 2 &3 \ar[l]^y}]/\langle yx \rangle  & (k=1)\\
    \k[\xymatrix{1&\ar[l]^x 2 &3 }] & (k\ge 2)\\
  \end{cases}
\]
In particular, we have the assertion (i).

We show the assertion (ii).
Note that $T(3222 \ast 3^k)=
P_1\oplus W \oplus Y_2[k]\ (k\ge 1)$. In particular, $\Hom_{\Kb(\proj A)}(W,Y_2[k\ge 2])=0$.
Since $W\in {}^{\perp} P_1$ and $\Hom_{\Kb(\proj A)}(W, Y_2[1])=\Bbbk h$ (Lemma~\ref{lemma:YPbW} (3)), 
$h$ is a minimal left $\add (P_1\oplus Y_2[1])$-approximation
of $W$. Therefore, we have the following statements:
\[
T(3222\ast 3^k \ast 2)=
\begin{cases}
  P_1\oplus \complex{b}[1]\oplus Y_2[1]  & (k=1)\\
  P_1\oplus W[1]\oplus Y_2[k]  & (k\ge 2)\\
\end{cases}
\] 
In particular, we have the following paths:  
\[
\begin{aligned}
   P_1\oplus Y_2 \oplus \complex{b}&=T(322) \to T(3222) \to T(32223) \to T(322232)\simeq P_1\oplus \left(Y_2 \oplus \complex{b}\right)[1]\\
   P_1\oplus W\oplus Y_2[k-1]&=
   T(3222\ast 3^{k-1}) \to T(3222\ast 3^{k}) \\
   &\to T(3222\ast 3^{k} \ast 2)\simeq P_1\oplus \left(W\oplus Y_2[k-1]\right)[1]\ (k\ge 2)
\end{aligned}
\]
Since $\left(Y_2 \oplus \complex{b}\right)$
and $\left(W\oplus Y_2[k-1]\right)$
are in $\bigcap_{t\in \Z}{}^{\perp}P_1[t]$,
the assertion (ii) follows from Lemma~\ref{lemma:mutation_reduced} (3).

We show the assertion (iii). Recall that $T(3222 \ast 3^k)=
P_1\oplus W \oplus Y_2[k]\ (k\ge 1)$.
Define $0\ne f'\in \Hom_{\Kb(\proj A)}(P_1,W)$ as follows:
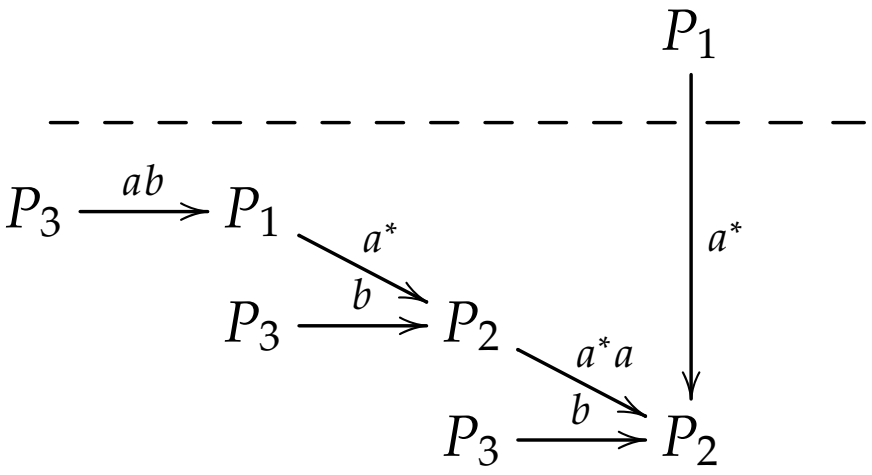
\[
\xymatrix@R=6pt{
  &                       &                        & P_1 \ar^{a^\ast}[dddd] &\\
  \ar@{--}[rrr] & & & \ar@{--}[r] & \\
     P_3 \ar[r]^{ab} & P_{1} \ar^{a^\ast}[rd] & &\\
    & P_{3} \ar^{b}[r] & P_2\ar^{a^\ast a}[rd] &\\
    &                       &P_3 \ar^{b}[r]          & P_2 &      
    }
\]
Let $W'$ be the mapping cone of $f'$ and consider the following triangle:
\[
P_1 \xrightarrow{f'} W \xrightarrow{g'} W'\xrightarrow{h'} P_1[1]
\]
Since $\Hom_{\Kb(\proj A)}(P_1,W)=\Bbbk f'$ and $P_1\in \bigcap_{k\ge 1} {}^{\perp} Y_2[k]$,
$f'$ is a minimal left $\add(W\oplus Y_2[k])$-approximation of $P_1$ ($k\ge 1$).
Furthermore, applying $\Hom_{\Kb(\proj A)}(Y_2[k],-)$ to the above triangle, we get the following exact sequence ($k\ge 1$):
\[
0\underset{(\dagger)}{=}\Hom_{\Kb(\proj A)}(Y_2[k],W) \to \Hom_{\Kb(\proj A)}(Y_2[k],W') \to 
\Hom_{\Kb(\proj A)}(Y_2[k],P_1[1])\underset{\mathrm{Lem}.~\ref{lemma:p1y_kyk+1} (1)}{=}0
\]
In particular, we have $\Hom_{\Kb(\proj A)}(Y_2[k],W')=0$ ($k\ge 1$).
% Recall that $T(3222 \ast 3^k)=P_1\oplus W\oplus Y_2[k]$.
Therefore, for each $k\ge 1$, we have the following statements:
\[
\begin{aligned}
T(3222\ast 3^k \ast 1) &= W' \oplus W \oplus  Y_2[k]\\
T(3222\ast 3^{k} \ast 1 \ast 3) &= W' \oplus W \oplus  Y_2[k+1]=T(3222\ast 3^{k+1} \ast 1)\\
\end{aligned}
\]
 In particular, we have 
 \[
 T(3222 \ast 3^k \ast 1)=
 T(3222 \ast 3^{k-1} \ast 1 \ast 3)=\cdots =
 T(322231 \ast 3^{k-1})
 \]
Furthermore, we have 
\[
\begin{aligned}
T(31211)&=Y_2\oplus  \complex{\left[\begin{smallmatrix} a^\ast & b\end{smallmatrix}\right]}\oplus \complex{b}\\
T(312111)&= W \oplus  \complex{\left[\begin{smallmatrix} a^\ast & b\end{smallmatrix}\right]}\oplus \complex{b}
\end{aligned}
\]
by Table~\ref{table:silting_list}.
Since $T(312)$ is a tilting object, the assertion (iii) follows from the following statement. 
\begin{lemma}
  \label{lemma:312111}
  \begin{enumerate}[{\upshape (1)}]
    \item $T(3121113)=W \oplus  \complex{\left[\begin{smallmatrix} a^\ast & b\end{smallmatrix}\right]}\oplus W'$.
    \item $T(31211132)\simeq T(322231)$.
  \end{enumerate}
\end{lemma}
\begin{proof}
We first show that  $T:=W \oplus  \complex{\left[\begin{smallmatrix} a^\ast & b\end{smallmatrix}\right]}\oplus W'\in \silt A$.
By applying $\Hom_{\Kb(\proj A)}(-,\complex{\left[\begin{smallmatrix} a^\ast & b\end{smallmatrix}\right]}[k])$ to the triangle
\[
P_1 \xrightarrow{f'} W \xrightarrow{g'} W'\xrightarrow{h'} P_1[1],
\]
we obtain $\Hom_{\Kb(\proj A)}(W',\complex{\left[\begin{smallmatrix} a^\ast & b\end{smallmatrix}\right]}[k\ge 1])=0$.
By applying $\Hom_{\Kb(\proj A)}(\complex{\left[\begin{smallmatrix} a^\ast & b\end{smallmatrix}\right]},-)$
 to the triangle
\[
P_1[k] \xrightarrow{f'[k]} W[k] \xrightarrow{g'[k]} W'[k]\xrightarrow{h'[k]} P_1[k+1]\ (k\ge 1),
\]
we obtain $\Hom_{\Kb(\proj A)}(\complex{\left[\begin{smallmatrix} a^\ast & b\end{smallmatrix}\right]},W'[k\ge 1])=0$.
Therefore, we obtain 
\[
\Hom_{\Kb(\proj A)}(T,T[k\ge 1])=0.
\] 
Furthermore, $P_1\in \thick T$ and $\complex{b}\in \thick P_1\oplus \complex{\left[\begin{smallmatrix} a^\ast & b\end{smallmatrix}\right]}\subset \thick T$.
This shows 
\[
T(312111)=
W \oplus  \complex{\left[\begin{smallmatrix} a^\ast & b\end{smallmatrix}\right]}\oplus \complex{b}
\in \thick T.
\]
In particular, we have 
$
\thick T=\Kb(\proj A)
$ and $T\in \silt A$.

(1). 
Let $f'':\complex{b}\to W^n\oplus  \complex{\left[\begin{smallmatrix} a^\ast & b\end{smallmatrix}\right]}^m$ 
be a minimal left $\add(W\oplus \complex{\left[\begin{smallmatrix} a^\ast & b\end{smallmatrix}\right]})$-approximation of $\complex{b}$ and $W''$ be the mapping cone of $f''$. 
By the definition of silting mutation, we have
\[
T(3121113)=W \oplus  \complex{\left[\begin{smallmatrix} a^\ast & b\end{smallmatrix}\right]}\oplus W''.
\]
Since $\dim_\Bbbk\Hom_{\Kb(\proj A)}(\complex{b},W)=1$ by Lemma~\ref{lemma:YPbW} (2), we have $n\le 1$.
Consider the following triangle:
\[
\complex{b}\xrightarrow{f''} W^n\oplus  \complex{\left[\begin{smallmatrix} a^\ast & b\end{smallmatrix}\right]}^m
\xrightarrow{g''} W'' \xrightarrow{h''} \complex{b}[1]
\]
Applying $\Hom_{\Kb(\proj A)}(-,P_1[k\ge 2])$ to the above triangle, we obtain
the following exact sequence:
\[
\begin{aligned}
0=\Hom_{\Kb(\proj A)}(\complex{b}[1],P_1[k\ge 2]) &\to \Hom_{\Kb(\proj A)}(W'',P_1[k\ge 2])\\ 
&\to \Hom_{\Kb(\proj A)}(W^n\oplus  \complex{\left[\begin{smallmatrix} a^\ast & b\end{smallmatrix}\right]}^m,P_1[k\ge 2])\underset{\mathrm{Lem.~\ref{lemma:YPbW} (5)}}{=}0.  
\end{aligned}
\]
In particular, we have the following equality:
\[
(\ast)\ \Hom_{\Kb(\proj A)}(W'',P_1[k\ge 2])=0
\]
Applying $\Hom_{\Kb(\proj A)}(P_1,-)$ to the above triangle, we obtain the following exact sequence:
\[
\begin{aligned}
% 0=\Hom_{\Kb(\proj A)}(P_1,W''[-1]) &\to
\Hom_{\Kb(\proj A)}(P_1,\complex{b}) &\xrightarrow{f''\circ-}
\Hom_{\Kb(\proj A)}(P_1,W^n\oplus  \complex{\left[\begin{smallmatrix} a^\ast & b\end{smallmatrix}\right]}^m)\\
 &\to\Hom_{\Kb(\proj A)}(P_1,W'')\to
\Hom_{\Kb(\proj A)}(P_1,\complex{b}[1])=0
\end{aligned}
\]
Note that $\Image (f''\circ-)\ne 0$.
Indeed, define $u:P_1\to \complex{b}$ and $v:\complex{b}\to W$ as follows:
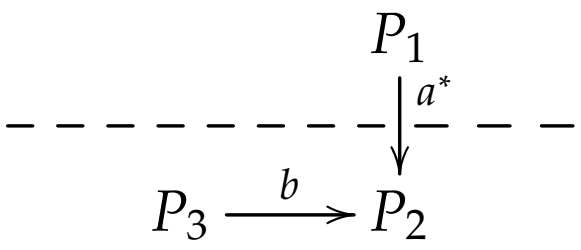
\[
\xymatrix@R=6pt{
  &  & P_1 \ar^(0.3){a^\ast}[dd]&\\
  \ar@{--}[rr]  & & \ar@{--}[r] & \\
      &  P_3\ar^{b}[r]& P_2  &
    }\ \ 
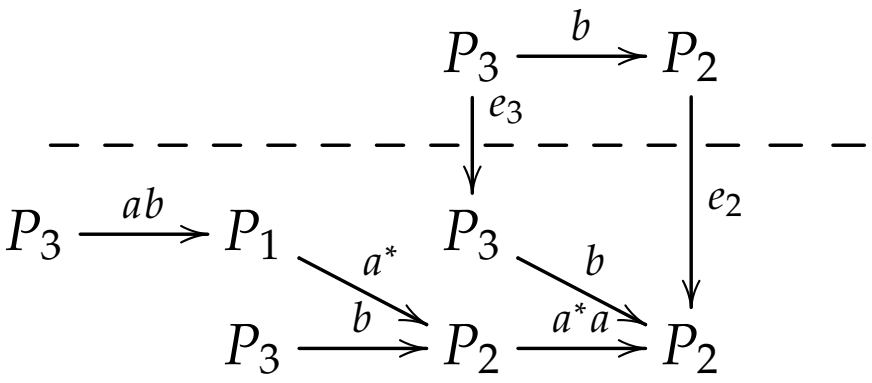
\xymatrix@R=6pt{
  &                       &                  P_3 \ar^{b}[r] \ar^(0.3){e_3}[dd]  & P_2 \ar^{e_2}[ddd] &\\
  \ar@{--}[rrr] & & & \ar@{--}[r] & \\
     P_3 \ar[r]^{ab} & P_{1} \ar^{a^\ast}[rd] & P_3 \ar^{b}[rd] &\\
    & P_{3} \ar^{b}[r] & P_2\ar^{a^\ast a}[r] & P_2\\
    }
\]    
Then $vu=f'\ne 0$.
Since $f''$ is a left $\add(W\oplus \complex{\left[\begin{smallmatrix} a^\ast & b\end{smallmatrix}\right]})$-approximation of $\complex{b}$,
there exists $v'$ such that $v=v'f''$. In particular, we have 
$0\ne f'=vu=v'f''u$.
Since 
% $\dim_\Bbbk\Hom_{\Kb(\proj A)}(P_1,\complex{b})=1$ and 
$\dim_\Bbbk \Hom_{\Kb(\proj A)}(P_1,W^n\oplus  \complex{\left[\begin{smallmatrix} a^\ast & b\end{smallmatrix}\right]}^m)=n\le 1$,
we have $n=1$ and $f''\circ-$ is surjective.
This shows
$
\Hom_{\Kb(\proj A)}(P_1,W'')=0.
$
In particular, we have the following equality.
\[
(\ast\ast)\ \Hom_{\Kb(\proj A)}(P_1[1],W''[k\ge 1])=0
\]

By applying $\Hom_{\Kb(\proj A)}(-,W''[k\ge 1])$ to the triangle
\[
P_1 \xrightarrow{f'} W \xrightarrow{g'} W'\xrightarrow{h'} P_1[1],
\] 
we obtain 
\[\Hom_{\Kb(\proj A)}(W',W''[k\ge 1])=0\] 
by $(\ast \ast)$.
By applying $\Hom_{\Kb(\proj A)}(W'',-)$ to the triangle
\[
P_1[k] \xrightarrow{f'[k]} W[k] \xrightarrow{g'[k]} W'[k]\xrightarrow{h'[k]} P_1[k+1]\ (k\ge 1),
\] 
we obtain 
\[\Hom_{\Kb(\proj A)}(W'',W'[k\ge 1])=0\] 
by $(\ast)$.
In particular, we obtain 
\[
\Hom_{\Kb(\proj A)}(T,T(3121113)[k\ge 1])=0\text{ and }
\Hom_{\Kb(\proj A)}(T(3121113),T[k\ge 1])=0.
\]
Therefore, we have 
\[
T(3121113)=T.
\]

(2).
Define $0\ne f'''\in \Hom_{\Kb(\proj A)}(Y_2,\complex{\smat{a^\ast & b}})$ as follows:
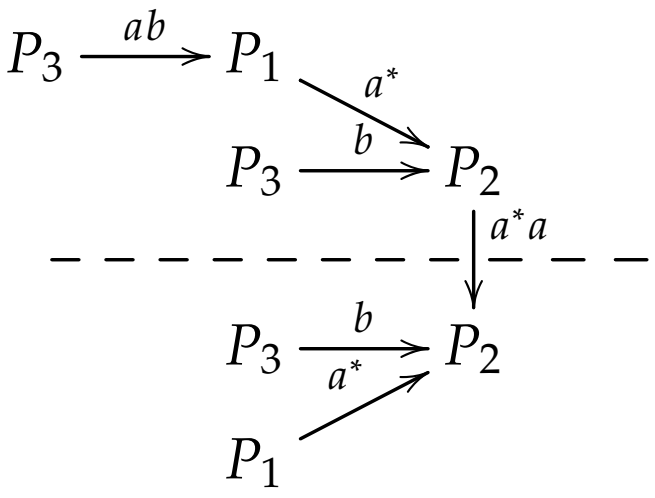
\[
\xymatrix@R=6pt{
  P_3 \ar[r]^-{ab}  & P_{1} \ar[rd]^-{a^\ast} & & \\
  &  P_{3} \ar[r]^-{b} & P_2 \ar[dd]^(0.3){a^\ast a} &   \\
  \ar@{--}[rr] & & \ar@{--}[r] & \\
  &  P_{3} \ar[r]^-{b} & P_2 &\\
  & P_1\ar[ru]^-{a^\ast}
  } 
\]
Then the mapping cone of $f'''$ is isomorphic to $W'$.
We consider the following triangle.
\[
Y_2\xrightarrow{f'''} \complex{\smat{a^\ast & b}}
\xrightarrow{g'''} W'
\xrightarrow{h'''} Y_2[1]
\]
Applying $\Hom_{\Kb(\proj A)}(-,W)$ and $\Hom_{\Kb(\proj A)}(\complex{\smat{a^\ast & b}},-)$ to the above triangle, 
we have the following exact sequences:
\[
\begin{aligned}
&\Hom_{\Kb(\proj A)}(W',W) \xrightarrow{-\circ g'''}
\Hom_{\Kb(\proj A)}(\complex{\smat{a^\ast & b}},W) \xrightarrow{-\circ f'''}
\Hom_{\Kb(\proj A)}(Y_2,W)\\
&\Hom_{\Kb(\proj A)}(\complex{\smat{a^\ast & b}},Y_2) \xrightarrow{f'''\circ-}
\Hom_{\Kb(\proj A)}(\complex{\smat{a^\ast & b}},\complex{\smat{a^\ast & b}})\\
\xrightarrow{g'''\circ-}&
\Hom_{\Kb(\proj A)}(\complex{\smat{a^\ast & b}},W')
\xrightarrow{h'''\circ-}
\Hom_{\Kb(\proj A)}(\complex{\smat{a^\ast & b}},Y_2[1])
\end{aligned}
\]
Note that $(f'''\circ-)\ne 0$. Indeed, define $u\in \Hom_{\Kb(\proj A)}(\complex{\smat{a^\ast & b}},Y_2)$ 
as follows:
\[
\xymatrix@R=6pt{
  & P_1\oplus P_3\ar[r]^-{\smat{a^\ast& b}} \ar[dd]^-{\smat{e_1 & 0\\0 & e_3}} & P_2 \ar[dd]^-{e_2}& \\
  & &&\\
  P_3 \ar[r]_-{\smat{ab\\ 0}}  & P_{1}\oplus P_3 \ar[r]_-{\smat{a^\ast& b}} & P_2 & \\
  } 
\]
Then we have $0\ne f'''\circ u\not\in \Bbbk\mathrm{id}$.
By Lemma~\ref{lemma:YPbW} (3) and $T(31211)=Y_2\oplus  \complex{\left[\begin{smallmatrix} a^\ast & b\end{smallmatrix}\right]}\oplus \complex{b}$, 
we have 
$\Hom_{\Kb(\proj A)}(Y_2,W)=0$ and $\Hom_{\Kb(\proj A)}(\complex{\smat{a^\ast & b}},Y_2[1])=0$. 
Furthermore, we have $\dim_\Bbbk\End_{\Kb(\proj A)}(\complex{\smat{a^\ast& b}})=2$.
In particular, we have 
$\Hom_{\Kb(\proj A)}(\complex{\smat{a^\ast & b}},W')=\Bbbk g'''$
and $g'''$ is a minimal left 
$\add (W\oplus W')$-approximation 
of $\complex{\smat{a^\ast & b}}$.
This shows 
\[
T(31211132)=\mu_{\complex{\smat{a^\ast& b}}}(W\oplus \complex{\smat{a^\ast& b}}\oplus W')
=W\oplus Y_2[1] \oplus W'\simeq T(322231).
\]
This completes the proof.
\end{proof}
\subsubsection{Proof of Lemma~\ref{start(3222)} (3)}
We have $T(312111)=W \oplus  \complex{\left[\begin{smallmatrix} a^\ast & b\end{smallmatrix}\right]}\oplus \complex{b}$.
Furthermore, we have $T(3222)=P_1\oplus W\oplus \complex{b}$. Then we have
\[
T(32221) =  \complex{\left[\begin{smallmatrix} a^\ast & b\end{smallmatrix}\right]}\oplus W \oplus \complex{b}\simeq T(312111).
\]
Since $T(312)$ is a tilting object, we have the assertion.
\subsection{Case: Starting with $(3221)$}
\label{subsection:3221}
Assume that $\i$ is a sequence of length $\ell$ starting with $(3221)$.
We have
\[
T(3221)=\complex{\left[\begin{smallmatrix} a^\ast & b\end{smallmatrix}\right]} \oplus 
\complex{\left[\begin{smallmatrix} a^\ast & b \end{smallmatrix}\right],\left[\begin{smallmatrix} ab \\ 0 \end{smallmatrix}\right]}
\oplus \complex{b}\simeq T(31211).
\]
Since $T(312)$ is a tilting object, there is a sequence $\i'$ of length $\ell-2$ such that $\E(\i')\cong \E(\i)$.
Therefore, the condition (b) of Claim \ref{claim:induction_step} is satisfied for this case.
\subsection{Case: Starting with $(321)$}
Assume that $\i$ is a sequence of length $\ell\ge 4$ starting with $(321)$.

Assume that $\i$ is a sequence starting with $(3213)$. 
Since $T(3213)=T(3231)=T(2321)$ and $T(2)$ is a tilting object, there is a sequence $\i'$ 
of length $\ell-1$ such that $\E(\i')\cong \E(\i)$.
Thus, the condition (b) of Claim \ref{claim:induction_step} is satisfied for this case.
Similarly, if $\i$ starts with $(3212)$, the equality $T(3212) = T(3121)$ 
shows that there is a sequence $\i'$ of length $\ell-3$ such that $\E(\i') \cong \E(\i)$, 
as $T(312)$ is a tilting object.
Thus, the condition (b) of Claim \ref{claim:induction_step} is satisfied for this case.
% Assume that $\i$ is a sequence starting with $(3211)$.
Finally, consider the case where $\i$ starts with $(3211)$.
We note that $T(321)=P_3[1]\oplus \complex{ab}\oplus \complex{b}$ and $T(321\ast 1^k)=
P_3[k+1]\oplus \complex{ab}\oplus \complex{b}$ ($k\ge 1$).
Therefore, we have 
\[
\E(321\ast 1^k)\cong \Bbbk\times \left(\Bbbk[\xymatrix{\bullet\ar@<1mm>^x[r]&\bullet \ar^{y}@<1mm>[l]}]/\langle x y,yx \rangle\right)
\]
In particular, $\E(321\ast 1^k)$ is in $\mathcal{E}$.
Therefore, the condition (a) of Claim \ref{claim:induction_step} is satisfied for $\i=321\ast 1^k$.
Hence, we may assume that
$\i$ starts with $(321\ast 1^{k} \ast 2)$ or $(321\ast 1^{k} \ast 3)$ ($k\ge 1$). 

For each $k\ge 1$, we have the following:
\begin{itemize}
  \item $T(321\ast 1^{k} \ast 2)=P_3[k+1]\oplus 
  \complex{\left[\begin{smallmatrix} a^\ast & b \end{smallmatrix}\right],\left[\begin{smallmatrix} ab \\ 0 \end{smallmatrix}\right]}\oplus \complex{b}$
  \item $T(321\ast 1^{k} \ast 2 \ast 1)=P_3[k+2]\oplus 
  \complex{\left[\begin{smallmatrix} a^\ast & b \end{smallmatrix}\right],\left[\begin{smallmatrix} ab \\ 0 \end{smallmatrix}\right]}\oplus \complex{b}
  =T(321\ast 1^{k+1}\ast 2)$
  \item $T(321\ast 1^{k-1} \ast 3)=P_3[k]\oplus \complex{ab}\oplus \complex{a}$
  \item $T(321\ast 1^{k-1} \ast 3 \ast 1)=P_3[k+1]\oplus \complex{ab}\oplus \complex{a}=T(321\ast 1^{k}\ast 3)$
\end{itemize}
Therefore, we have 
\[
\begin{aligned}
T(321\ast 1^{k} \ast 2)=T(321\ast 1^{k-1} \ast 2 \ast 1)=\cdots =T(32112 \ast 1^{k-1})\\
T(321\ast 1^{k} \ast 3)=T(321\ast 1^{k-1} \ast 3 \ast 1)=\cdots =T(3213 \ast 1^{k})\\
\end{aligned}
\]

Assume that $\i$ starts with $(321\ast 1^{k} \ast 2)$.
Since $T(32112)=P_3[2]\oplus 
  \complex{\left[\begin{smallmatrix} a^\ast & b \end{smallmatrix}\right],\left[\begin{smallmatrix} ab \\ 0 \end{smallmatrix}\right]}\oplus \complex{b}
  =T(32211)$, 
the assertion follows from Subsection~\ref{subsection:3221}.

Assume that $\i$ starts with $(321\ast 1^{k} \ast 3)$.
Since $T(3213)=T(3231)=T(2321)$ and $T(2)$ is a tilting object, 
there is a sequence $\i'$ of length $\ell-1$ such that $\E(\i)\cong \E(\i')$.
Thus, the condition (b) of Claim \ref{claim:induction_step} is satisfied for this case.

\appendix
\section{Remarks on other Dynkin types: $\mathsf{A}_n$ ($n \ge 4$), $\mathsf{D}_{2m+1}$ ($m\ge 2$), and $\mathsf{E}_6$}

In this appendix, we consider the preprojective algebras of the remaining Dynkin types that are not weakly symmetric, namely types $\mathsf{A}_n$ ($n \ge 4$), $\mathsf{D}_{2m+1}$ ($m \ge 2$), and $\mathsf{E}_6$. 
In contrast to the case of type $\mathsf{A}_3$, we observe that in each of these cases, 
the algebra is not silting-discrete.
\begin{theorem}
  \label{thm:not_silting_discrete}
  Let $A$ be the preprojective algebra of type $\mathsf{A}_n$ ($n \ge 4$), $\mathsf{D}_{2m+1}$ ($m\ge 2$), or $\mathsf{E}_6$.
  Then $A$ is not silting-discrete.
\end{theorem}
\begin{proof}[Outline of the proof]
In the following subsections, for each type, we explicitly give a basic silting object 
$T \in \Kb(\proj A)$ reachable from $A$ via iterated 
irreducible left mutations, and a direct summand 
$U$ of $T$ whose endomorphism algebra 
$\End_{\Kb(\proj A)}(U)$ has the Kronecker 
algebra as a factor algebra. 

Let $e \in \End_{\Kb(\proj A)}(T)$ be the idempotent corresponding 
to the direct summand $U$. Then $e \End_{\Kb(\proj A)}(T) e \cong \End_{\Kb(\proj A)}(U)$. 
Since $e \End_{\Kb(\proj A)}(T) e \cong \End_{\Kb(\proj A)}(U)$ admits the Kronecker algebra 
as a factor algebra, $\silt^2 \End_{\Kb(\proj A)}(U)$ is an infinite set by \cite[Theorem~5.12]{DIRRT}. 
By \cite[Theorem~3.4]{PPS}, $\silt^2 \End_{\Kb(\proj A)}(T)$ is also infinite. 
Then the assertion follows from Theorem~\ref{theorem:criterion_silt_discrete}.
\end{proof}
\begin{remark}
The author was informed by Issei Enomoto that he had 
independently obtained Theorem~\ref{thm:not_silting_discrete} \cite{E}. 
While following a similar strategy, 
Enomoto's proof gives a more unified argument that avoids the case-by-case analysis presented below.
\end{remark}
\begin{remark}
  \label{remark:appendix}
  To check $\End_{\Kb(\proj A)}(U)$ has the Kronecker algebra 
  as a factor algebra, we use the following discussion. 

  Let $A$ be a finite-dimensional $\Bbbk$-algebra of rank $2$
  and $e, f$ be primitive idempotents of $A$ such that $1=e+f$.
  Assume that $\dim_\Bbbk e (A/\rad^2 A) f=1$ and $a\in e A f \setminus e (\rad^2 A) f$.
  Then we have $e A f=e \langle a \rangle f$. 
  Indeed, let $m\in \Z_{\ge 2}$ and 
  $x_i\in e_i \rad A e_{i+1}$ ($1\le i \le m$), 
  where $e_1=e$, $e_{m+1}=f$, and $e_i\in \{e,f\}$ for each $i\in \{2,\dots,m\}$.
  We can take $i$ such that $e_i=e$ and $e_{i+1}=f$.
  Then $x_i\in \Bbbk a + e(\rad^2 A) f$ and 
  $x_1\cdots x_{m}\in e\langle a\rangle f+e(\rad^{m+1} A)f$.
  This shows
  \[
  e(\rad A)f = e\langle a\rangle f + e(\rad^2 A) f
  =\cdots = e\langle a\rangle f + e(\rad^m A) f
  = e\langle a\rangle f + e(\rad^{m+1} A) f=\cdots.
  \] 
  Since $\rad^l A=0$ holds for some $l$, we have the assertion.
\end{remark}
\subsection{The dimension of $e_i A e_j$}
In this subsection, we recall the dimension of $e_i A e_j$ for a preprojective algebra $A$ of Dynkin type $\mathsf{X}_n$.
Let $Q$ be the Gabriel quiver of $A$. We assume that the set of vertices of $Q$ is $\{1,2,\dots,n\}$.
\begin{proposition}[{\cite[Proposition~4.2]{BBK}}]
  \label{prop:BBK}
For a vertex $i$ of $Q$, we have the following exact sequence $\epsilon_i$:
\[
0\to S_{\nu(i)} \to P_{i} \to \oplus_{k} P_k \to P_i \to S_i \to 0, 
\]
where $\nu$ is the Nakayama automorphism and $k$ runs through all neighbors of $i$ in $Q$.

In particular, $\bm{v}_i:=\smat{\dim_\Bbbk \Hom_A(P_1,P_i)&\dim_\Bbbk \Hom_A(P_2,P_i)& \cdots & \dim_\Bbbk \Hom_A(P_n,P_i)}$
satisfies the following equation:
\[
\bm{v}_i C = \bm{e}_i + \bm{e}_{\nu(i)},
\]
where $C$ is the symmetric Cartan matrix corresponding to $\mathsf{X}_n$.
\end{proposition}
\begin{proof}
  The exact sequence $\epsilon_i$ is given in \cite[Proposition~4.2]{BBK}.
  For the convenience of the reader, we derive the equation $\bm{v}_i C = \bm{e}_i + \bm{e}_{\nu(i)}$ from $\epsilon_j$.

  Note that $P_i \simeq I_{\nu(i)}$.
  In particular, $\Hom_A(-, P_i)$ is an exact functor and $\dim_\Bbbk \Hom_A(S_j, P_i) = \delta_{j,\nu(i)}$ 
  for every vertex $j$ of $Q$.
  Applying $\Hom_A(-, P_i)$ to $\epsilon_j$ for each vertex $j$, we obtain
  \begin{align*}
    2\dim_\Bbbk \Hom_A(P_j, P_i) - \sum_{k} \dim_\Bbbk \Hom_A(P_k, P_i)
    &= \dim_\Bbbk \Hom_A(S_j, P_i) + \dim_\Bbbk \Hom_A(S_{\nu(j)}, P_i) \\
    &= \delta_{j,\nu(i)} + \delta_{\nu(j),\nu(i)} = \delta_{j,i} + \delta_{j,\nu(i)},
  \end{align*}
  where $k$ runs through all neighbors of $j$ in $Q$.
  This shows the assertion.
\end{proof}
\subsection{Type $\mathsf{A}_n$ ($n \ge 4$)}
Let $n \ge 4$, and let $Q = (Q_0, Q_1)$ be the quiver defined by the vertex set $Q_0 = \{1, 2, \dots, n\}$ and the arrow set
\[
Q_1 = \{ a_i \colon i \to i+1,\ a_i^\ast \colon i+1 \to i \mid 1 \le i \le n-1 \}:
\]
\[
\xymatrix{
1 \ar@<1mm>[r]^-{a_1} & 2 \ar@<1mm>[l]^-{a_1^\ast} \ar@<1mm>[r]^-{a_2} & 3 \ar@<1mm>[l]^-{a_2^\ast} \ar@<1mm>[r]^-{a_3} & \cdots \ar@<1mm>[l]^-{a_3^\ast} \ar@<1mm>[r]^-{a_{n-1}} & n. \ar@<1mm>[l]^-{a_{n-1}^\ast}
}
\]
The preprojective algebra of type $\mathsf{A}_n$ is given by $A = \Bbbk Q / I$, where $I$ is the two-sided ideal generated by
\[
a_1 a_1^\ast, \quad a_{n-1}^\ast a_{n-1}, \quad \text{and} \quad a_i^\ast a_i - a_{i+1} a_{i+1}^\ast \quad (1 \le i \le n-2).
\]

Set $M := P_2 \oplus P_3 \oplus P_4 \oplus \cdots \oplus P_n$. Starting from $T_0 := A = P_1 \oplus M$, we consider the sequence of irreducible left mutations
\[
A = T_0 \to T_1 \to T_2 \to T_3 \to \cdots
\]
obtained by successively mutating at the unique indecomposable direct summand not belonging to $\add M$. Namely, we inductively set $T_k = X_k \oplus M$ ($k \ge 0$) with $X_0 = P_1$ and $T_{k} = \mu_{X_{k-1}}(T_{k-1})$ for $k \ge 1$.

\begin{proposition}
Let $T_k = X_k \oplus M$ be as above. Then the following assertions hold.
\begin{enumerate}[{\upshape (1)}]
  \item $T_3 = X_3 \oplus M$, where $X_3$ is the $4$-term complex
  \[
  X_3 = \complex{\smat{a_1^\ast a_1 \\ a_{n-1}^\ast \cdots a_2^\ast},\, a_1^\ast a_1,\, a_1^\ast}
  = \left[ P_1 \xrightarrow{a_1^\ast} P_2 \xrightarrow{a_1^\ast a_1} P_2 \xrightarrow{\smat{a_1^\ast a_1 \\ a_{n-1}^\ast \cdots a_2^\ast}} P_2 \oplus P_n \right].
  \]
  \item The endomorphism algebra $\End_{\Kb(\proj A)}(X_3 \oplus P_3)$ contains the Kronecker algebra as a factor algebra.
\end{enumerate}
\end{proposition}
\begin{proof}
(1) Let $x = a_1^\ast a_1$. By the defining relations of $A$, we have $x^2 = 0$ and
\[
e_i A e_2 = \Bbbk p_i + \Bbbk p_i x,
\]
where $p_i$ is the shortest path from $i$ to $2$ 
(namely, $p_2 = e_2$ and $p_i = a_{i-1}^\ast \cdots a_2^\ast$ for $3 \le i \le n$).

For $2 \le i \le n$, the path $p_i a_1^\ast = a_{i-1}^\ast \cdots a_2^\ast a_1^\ast$ has length $i-1$,
 which is the minimal length of a path from $i$ to $1$ in $Q$. 
 On the other hand, since $I$ is generated by linear combinations of cycles of length $2$, 
 every path appearing in a non-zero element of $e_i I e_1$ has length at 
 least $(i-1) + 2 = i+1$. Hence $p_i a_1^\ast \notin I$, that is, $p_i a_1^\ast \neq 0$ in $A$.

We also have $p_i x \neq 0$ for each $i \in \{2,\dots,n-1\}$ and $p_n x = 0$.
Indeed, using the relations $a_j^\ast a_j = a_{j+1} a_{j+1}^\ast$ ($1 \le j \le n-2$), we obtain
\[
p_n x = a_{n-1}^\ast a_{n-1} p_n = 0.
\]
If $p_i x = p_i a_1^\ast a_1 = 0$ for some $i \in \{2,\dots,n-1\}$, then $p_i a_1^\ast$ is a
non-zero element in $\soc e_i A$, which contradicts $\soc e_i A \cong S_{n+1-i} \not\simeq S_1$.
Thus we obtain
\[
\begin{aligned}
\{p \in e_i A e_2 \mid p a_1^\ast = 0\} &=
\begin{cases}
  \Bbbk p_i x & (i \in \{2,\dots, n-1\}),\\
  0 & (i = n),
\end{cases} \\[4pt]
\{p \in e_i A e_2 \mid p a_1^\ast a_1 = 0\} &=
\begin{cases}
  \Bbbk p_i x & (i \in \{2,\dots,n-1\}),\\
  \Bbbk p_n = \Bbbk a_{n-1}^\ast \cdots a_2^\ast & (i = n).
\end{cases}
\end{aligned}
\]
Since $n\ge 4$, we have $x=a_1^\ast a_1\not\in e_2 A (a_{n-1}^\ast \cdots a_3^\ast a_2^\ast)$
and $a_{n-1}^\ast \cdots a_3^\ast a_2^\ast\not\in e_n A (a_1^\ast a_1)$.
In particular, we have
\[
X_1 = [P_1 \xrightarrow{a_1^\ast} P_2],\quad
X_2 = [P_1 \xrightarrow{a_1^\ast} P_2 \xrightarrow{a_1^\ast a_1} P_2],\quad \text{and}\quad
X_3 = \left[ P_1 \xrightarrow{a_1^\ast} P_2 \xrightarrow{a_1^\ast a_1} P_2 \xrightarrow{\smat{a_1^\ast a_1 \\ a_{n-1}^\ast \cdots a_2^\ast}} P_2 \oplus P_n \right].
\]
(2) Let $E=\End_{\Kb(\proj A)}(X_3 \oplus P_3)$, $e_{1} := [X_3\oplus P_3 \xrightarrow{p_{1}} X_3 \xrightarrow{i_1} X_3\oplus P_3]$
and $e_{2} := [X_3\oplus P_3 \xrightarrow{p_{2}} P_3 \xrightarrow{i_2} X_3\oplus P_3]$,
where $p_{\bullet}$ is the canonical projection and $i_{\bullet}$ is the canonical injection.
We identify $e_1 E e_2$ with 
$\Hom_{\Kb(\proj A)}(P_3,X_3)$.

For a morphism $P_j \to X_3$ in $\Kb(\proj A)$ whose $0$-th term is given by $\smat{u \\ v} \colon P_j \to P_2 \oplus P_n$, 
we also denote it simply by $\smat{u \\ v}$.
Then we have 
\[ 
e_1 E e_2 = \Hom_{\Kb(\proj A)}(P_3,X_3)
= \Bbbk \underset{=: f}{\underline{\smat{a_2\\ 0}}} \oplus 
\Bbbk \underset{=: g}{\underline{\smat{0 \\ a_{n-1}^\ast \cdots a_{3}^\ast}}}.
\]
In particular, either $f$ or $g$ is an irreducible morphism.
Note that $f$ (resp.\ $g$) is not contained in the two-sided ideal of $E$
generated by $g$ (resp.\ $f$).
Indeed, let $u \in e_3 A e_3=\End_{\Kb(\proj A)}(P_3)$
and $\varphi\in \End_{\Kb(\proj A)}(X_3)$.
We set $\smat{e_2 A e_2 & e_2 A e_n\\e_n A e_2 & e_n A e_n}\ni \smat{x & y \\ z & w}=:\varphi_0:P_2\oplus P_n\to P_2\oplus P_n$ 
the $0$-th term  of $\varphi$.
Then the $0$-th terms of $\varphi f u$ and $\varphi g u$ are given by 
\[
\smat{x a_2 u\\ z a_2 u}\quad\text{and}\quad \smat{y a_{n-1}^\ast\cdots a_3^\ast u\\ w a_{n-1}^\ast\cdots a_3^\ast u},
\]
respectively. 
Since any null-homotopic morphism $P_3 \to X_3$ is of the form 
$\smat{a_1^\ast a_1 v \\ a_{n-1}^\ast\cdots a_2^\ast v}$ for some $v \in e_2 A e_3$,
if $g\in \langle f \rangle$ (resp. $f\in \langle g \rangle$), 
then $a_{n-1}^\ast\cdots a_3^\ast\in (e_n A e_2) a_2 (e_3 A e_3)+a_{n-1}^\ast\cdots a_2^\ast(e_2 A e_3)=0$ 
(resp. $a_2\in (e_2 A e_n) a_{n-1}^\ast\cdots a_3^\ast (e_3 A e_3)+a_1^\ast a_1 (e_2 A e_3)=a_1^\ast a_1 (e_2 A e_3)$).
This is a contradiction.

Since $E$ is a $\Bbbk$-algebra of rank $2$, 
we have $\dim_\Bbbk e_1 E e_2/e_1(\rad^2 E) e_2 \ge 2$ (Remark~\ref{remark:appendix}).
This shows assertion (2).
\end{proof}

\subsection{Type $\mathsf{D}_{2m+1}$ ($m \ge 2$)}
Let $m \ge 2$, and let $Q = (Q_0, Q_1)$ be the quiver defined by the vertex set $Q_0 = \{1, 2, \dots, 2m+1\}$ and the arrow set
\[
Q_1 = \{ a_1 \colon 1 \to 3,\ a_1^\ast \colon 3 \to 1 \} \cup \{ a_i \colon i \to i+1,\ a_i^\ast \colon i+1 \to i \mid 2 \le i \le 2m \}:
\]
\[
\xymatrix@R=12pt{
1 \ar@<0.5mm>[rd]^-{a_1} & & & & \\
 & 3 \ar@<0.5mm>[lu]^-{a_1^\ast} \ar@<0.5mm>[ld]^-{a_2^\ast} \ar@<1mm>[r]^-{a_3} & 4 \ar@<1mm>[l]^-{a_3^\ast} \ar@<1mm>[r]^-{a_4} & \cdots \ar@<1mm>[l]^-{a_4^\ast} \ar@<1mm>[r]^-{a_{2m}} & 2m+1. \ar@<1mm>[l]^-{a_{2m}^\ast} \\
2 \ar@<0.5mm>[ru]^-{a_2} & & & & 
}
\]
The preprojective algebra of type $\mathsf{D}_{2m+1}$ is given by $A = \Bbbk Q / I$, where $I$ is the two-sided ideal generated by
\[
\begin{gathered}
a_1 a_1^\ast, \quad a_2 a_2^\ast, \quad a_{2m}^\ast a_{2m}, \quad a_1^\ast a_1 + a_2^\ast a_2 + a_3 a_3^\ast, \\
\text{and} \quad a_i^\ast a_i - a_{i+1} a_{i+1}^\ast \quad (3 \le i \le 2m-1).
\end{gathered}
\]

The symmetric Cartan matrix $C = (c_{ij})_{1 \le i, j \le 2m+1}$ is given by
  \[
    C =
    \smat{
      2 & 0 & -1 & 0 & \cdots & 0 & 0 \\
      0 & 2 & -1 & 0 & \cdots & 0 & 0 \\
      -1 & -1 & 2 & -1 & \cdots & 0 & 0 \\
      0 & 0 & -1 & 2 & \ddots & 0 & 0 \\
      \vdots & \vdots & \vdots & \ddots & \ddots & -1 & 0 \\
      0 & 0 & 0 & 0 & -1 & 2 & -1 \\
      0 & 0 & 0 & 0 & 0 & -1 & 2
    }.
  \]
  Then $C^{-1}=(b_{ij})_{1 \le i, j \le 2m+1}$ is given by
  \[
    b_{ij} :=
    \begin{cases}
      \dfrac{2m+1}{4} & (i = j \in \{1, 2\}), \\[6pt]
      \dfrac{2m-1}{4} & (\{i, j\} = \{1, 2\}), \\[6pt]
      \dfrac{2m+2-j}{2} & (i \in \{1, 2\}\text{ and } 3 \le j \le 2m+1), \\[6pt]
      \dfrac{2m+2-i}{2} & (3 \le i \le 2m+1 \text{ and } j \in \{1, 2\}), \\[4pt]
      2m+2-\max(i,j) & (3 \le i, j \le 2m+1).
    \end{cases}
  \]
  For type $\mathsf{D}_{2m+1}$, the Nakayama automorphism $\nu$ acts on $Q_0$ by
  \[
    \nu(1) = 2, \qquad \nu(2) = 1, \qquad \text{and} \qquad \nu(i) = i \quad (3 \le i \le 2m+1).
  \]
  By Proposition~\ref{prop:BBK}, the vector $\bm{v}_i = 
  \smat{\dim_\Bbbk \Hom_A(P_1, P_i), \dots, \dim_\Bbbk \Hom_A(P_{2m+1}, P_i)}$ 
  satisfies $\bm{v}_i = (\bm{e}_i + \bm{e}_{\nu(i)}) C^{-1}$.
  Denoting the $j$-th entry of $\bm{v}_i$ by $(\bm{v}_i)_j$, we obtain the following statements.
  \begin{itemize}
    \item If $i \in \{1, 2\}$, then we have
    \[
      (\bm{v}_i)_j = b_{1j} + b_{2j}.
    \]
    \item If $3 \le i \le 2m+1$, then we have
    \[
      (\bm{v}_i)_j = 2 b_{ij}.
    \]
  \end{itemize}
Therefore, $\dim_{\Bbbk} e_i A e_j$ is given by the following:
\[
\dim_\Bbbk e_i A e_j =
\begin{cases}
  m & (i, j \in \{1, 2\}), \\[1.5ex]
  2m + 2 - j & (i \in \{1, 2\},\; 3 \le j \le 2m+1), \\[0.5ex]
  2m + 2 - i & (3 \le i \le 2m+1,\; j \in \{1, 2\}), \\[0.5ex]
  4m + 4 - 2\max(i, j) & (3 \le i, j \le 2m+1).
\end{cases}
\]

Let $x_1=a_{1}^\ast a_1$, $x_2=a_{2}^\ast a_2$, and $x_3=a_3a_3^\ast$.
By the relation, $e_3 A e_3$ is generated by $x_1$, $x_2$, and $x_3$ as an algebra.
Furthermore we have 
\[
x_1+x_2+x_3=0,\ x_1^2=x_2^2=x_3^{2m-1}=0 
\]
In particular, by $\dim_\Bbbk e_3 A e_3=4m-2$, 
$\{e_3\}\cup  \{x_1 (x_2x_1)^k\mid 0 \le k \le m-2\}\cup\{(x_1x_2)^k\mid 1\le k \le m-1\}\cup 
\{x_2(x_1x_2)^k\mid 0 \le k \le m-2\}\cup\{(x_2x_1)^k\mid 1\le k \le m-1\}
\cup \{x_1(x_2x_1)^{m-1}=-x_2(x_1x_2)^{m-1}\}$
forms a basis of $e_3 A e_3$.
Furthermore, we have the following statement.
\begin{lemma}
  \label{lemma:basis_Dn}
  \begin{enumerate}[{\upshape (1)}]
    \item We have 
    \[
    e_1 A e_3 = \Bbbk a_1\oplus \Bbbk a_1 x_2 \oplus \Bbbk a_1 x_2x_1\oplus \cdots  \oplus \Bbbk a_1 (x_2x_1)^{m-1}.      
    \]
    \item We have 
    \[
    \begin{aligned}
    e_2 A e_3 &= \Bbbk a_2\oplus \Bbbk a_2 x_1 \oplus \Bbbk a_2 x_1x_2\oplus \cdots  \oplus \Bbbk a_2 (x_1x_2)^{m-1}\\
    e_2 A e_1 &= (e_2 A e_3)a_1^\ast = 
    \Bbbk a_2 a_1^\ast \oplus \Bbbk a_2 x_1x_2 a_1^\ast \oplus \Bbbk a_2(x_1x_2)^2 a_1^\ast\oplus \cdots \oplus \Bbbk a_2 (x_1 x_2)^{m-1} a_1^\ast
    \end{aligned}
    \]
    \item For $3\le i \le 2m+1$, we have (with $\{\spadesuit, \diamondsuit\} = \{1, 2\}$ depending on $i$)
    \[
    \begin{aligned}
    e_i A e_3 &= \Bbbk p_i\\ 
    &\oplus (\Bbbk p_i x_1\oplus \Bbbk p_i x_2)\\
    & \oplus (\Bbbk p_i x_1x_2\oplus \Bbbk p_i x_2x_1)\\
    &\vdots \\
    & \oplus (\Bbbk p_i \underset{2m-i+1}{\underbrace{x_1x_2\cdots x_{\spadesuit}}}\oplus \Bbbk p_i \underset{2m-i+1}{\underbrace{x_2x_1\cdots x_{\diamondsuit}}}) \\
    &\oplus \Bbbk p_i \underset{2m-i+2}{\underbrace{x_1x_2\cdots x_{\diamondsuit}}}(=-p_i \underset{2m-i+2}{\underbrace{x_2x_1\cdots x_{\spadesuit}}})   \\
    \end{aligned}
    \]
  \end{enumerate}
\end{lemma}
\begin{proof}
  Note that we have 
  \[
   e_i A e_3 = 
  \begin{cases}
    a_i (e_3 A e_3) & (i=1,2), \\
    p_i (e_3 A e_3) & (4 \le i\le 2m+1),
  \end{cases}
  \]
  where $p_i=a_{i-1}^\ast\cdots a_{3}^\ast $ for $4 \le i \le 2m+1$, and we set $p_3 := e_3$.
  Since $a_1 x_1=0$, $a_2 x_2=0$, $x_1 a_1^\ast=0$, $a_1(x_2x_1)^{m-1}x_2=0$, 
  $a_2(x_1x_2)^{m-1}x_1=0$, 
  $\dim_\Bbbk e_1 A e_3=\dim_\Bbbk e_2 A e_3=2m-1$, and 
  $\dim_{\Bbbk} e_2 A e_1=m$, we obtain (1) and (2).

  We now show (3). Since $x_1+x_2 = -a_3 a_3^\ast$ and $x_1^2 = x_2^2 = 0$, we have
  \[
  \begin{aligned}
  p_i\Bigl(\underset{2m-i+2}{\underbrace{x_1x_2\cdots x_{\diamondsuit}}} + \underset{2m-i+2}{\underbrace{x_2x_1\cdots x_{\spadesuit}}}\Bigr)
  &= p_i(-a_3 a_3^\ast)^{2m-i+2}\\
  &= \begin{cases}
      (-1)^{i}\, a_i a_{i+1}\cdots a_{2m} (a_{2m}^\ast a_{2m}) a_{2m}^\ast \cdots a_{i}^\ast p_i = 0 & (3 \le i \le 2m), \\
      -(a_{2m}^\ast a_{2m}) p_{2m+1} = 0 & (i = 2m+1).
    \end{cases}
  \end{aligned}
  \]
  Hence
  \[
  p_i \underset{2m-i+2}{\underbrace{x_1x_2\cdots x_{\diamondsuit}}}
  = -p_i \underset{2m-i+2}{\underbrace{x_2x_1\cdots x_{\spadesuit}}}.
  \]
  Multiplying both sides on the right by $x_1$ and $x_2$, we also see that $p_i w = 0$ for any alternating word $w$ in $x_1, x_2$ of length at least $2m-i+3$.
  Therefore, the listed elements span $e_i A e_3$, and the assertion follows from $\dim_\Bbbk e_i A e_3 = 4m+4-2i$.
\end{proof}

Set $M := P_2 \oplus P_3 \oplus \cdots \oplus P_{2m+1}$. Starting from $T_0 := A = P_1 \oplus M$, 
we consider the sequence of irreducible left mutations
\[
A = T_0 \to T_1 \to T_2 \to T_3 \to \cdots
\]
obtained by successively mutating at the unique indecomposable direct summand not belonging to $\add M$. Namely, we inductively set $T_k = X_k \oplus M$ ($k \ge 0$) with $X_0 = P_1$ and $T_{k} = \mu_{X_{k-1}}(T_{k-1})$ for $k \ge 1$.

\begin{proposition}
Let $T_k = X_k \oplus M$ be as above. Then the following assertions hold.
\begin{enumerate}[{\upshape (1)}]
  \item $T_3 = X_3 \oplus M$, where $X_3$ is the $4$-term complex
  \[
  X_3 = \complex{\smat{x_1 \\ a_2(x_1x_2)^{m-1}},\, x_1,\, a_1^\ast}
  = \left[ P_1 \xrightarrow{a_1^\ast} P_3 \xrightarrow{x_1} P_3 \xrightarrow{\smat{x_1 \\ a_2(x_1x_2)^{m-1}}} P_3 \oplus P_2 \right].
  \]
  \item The endomorphism algebra $\End_{\Kb(\proj A)}(X_3 \oplus P_3)$ contains the Kronecker algebra as a factor algebra.
\end{enumerate}
\end{proposition}
\begin{proof}

(1) We have $X_1=[P_1\xrightarrow{a_1^\ast} P_3]$.
By Lemma~\ref{lemma:basis_Dn}, we have 
\[
\{x\in e_i A e_3\mid xa_1^\ast=0\}=e_i A x_1.
\]
This shows $X_2=[P_1\xrightarrow{a_1^\ast} P_3\xrightarrow{x_1} P_3]$.
By Lemma~\ref{lemma:basis_Dn}, we have 
\[
\{x\in e_i A e_3\mid x x_1=0\}=\begin{cases}e_i A x_1 & (i\ne 2)\\ e_i A x_1\oplus \Bbbk a_2(x_1x_2)^{m-1} & (i=2)\end{cases}.
\]
This shows the assertion (1).

(2) Let $E := \End_{\Kb(\proj A)}(X_3 \oplus P_3)$, and let $e_{1} := [X_3\oplus P_3 \xrightarrow{p_{1}} X_3 \xrightarrow{i_1} X_3\oplus P_3]$
and $e_{2} := [X_3\oplus P_3 \xrightarrow{p_{2}} P_3 \xrightarrow{i_2} X_3\oplus P_3]$,
where $p_{\bullet}$ is the canonical projection and $i_{\bullet}$ is the canonical injection.
We identify $e_2 E e_1$ with $\Hom_{\Kb(\proj A)}(X_3,P_3)$.

Since $P_3$ is concentrated in degree $0$, any morphism $X_3 \to P_3$ in $\Kb(\proj A)$
is uniquely determined by its $0$-th term $\smat{u & v} \colon P_3\oplus P_2 \to P_3$, which we also denote simply by $\smat{u & v}$.
Recall that $\smat{u & v}$ defines a morphism of complexes $X_3 \to P_3$ if and only if
\[
\smat{u & v}\smat{x_1 \\ a_2(x_1x_2)^{m-1}} = u x_1 + v a_2(x_1x_2)^{m-1} = 0.
\]
In particular, $e_2 E e_1 = \Hom_{\Kb(\proj A)}(X_3,P_3)$ contains the two non-zero morphisms
\[
f := \smat{(x_1x_2)^{m-1} & a_2^\ast} \quad \text{and} \quad g := \smat{x_1 & 0}.
\]

Note that for any $\smat{u & v} \in \Hom_{\Kb(\proj A)}(X_3, P_3)$, we have $v = w a_2^\ast$ for 
some $w \in e_3 A e_3$ (since $e_3 A e_2 = (e_3 A e_3)a_2^\ast$),
and the relation $u x_1 = -w x_2(x_1x_2)^{m-1}$ automatically implies $u \in \rad(e_3 A e_3)$.
Since $e_3 A e_2 = (e_3 A e_3) a_2^\ast$, $e_2 A e_3 = a_2 (e_3 A e_3)$,
and $e_2 A e_2 = \Bbbk e_2 + a_2 (e_3 A e_3) a_2^\ast$, the $0$-th term of
any endomorphism $\varphi \in \End_{\Kb(\proj A)}(X_3)$ is of the form
\[
\varphi_0 = \smat{p & q a_2^\ast \\ a_2 r & c e_2 + a_2 s a_2^\ast} \colon P_3 \oplus P_2 \to P_3 \oplus P_2
\]
with $p, q, r, s \in e_3 A e_3$ and $c \in \Bbbk$ (note that $c = 0$ if $\varphi \in \rad \End_{\Kb(\proj A)}(X_3)$). 
Then, for any $\smat{u & w a_2^\ast} \in \Hom_{\Kb(\proj A)}(X_3, P_3)$, 
$\alpha \in \End_{\Kb(\proj A)}(P_3)$, and $\varphi \in \End_{\Kb(\proj A)}(X_3)$, 
the composite $\alpha \smat{u & w a_2^\ast} \varphi$ is given by
\[
\alpha \smat{u & w a_2^\ast} \smat{p & q a_2^\ast \\ a_2 r & c e_2 + a_2 s a_2^\ast}
= \smat{\alpha u p + \alpha w x_2 r & \alpha\big(u q + w x_2 s + c w\big) a_2^\ast}.
\]
From this formula, we obtain the following:
\begin{itemize}
  \item If $f$ is not irreducible in $\add(X_3\oplus P_3)$, then $f$ can be written in the form 
  $\sum_{i}\alpha_i \smat{u_i & w_i a_2^\ast} \varphi_i$, where, for each $i$, either $\alpha_i\in \rad \End_{\Kb(\proj A)}(P_3)$ or $\varphi_i\in \rad \End_{\Kb(\proj A)}(X_3)$.
  Comparing the second entries, we have $a_2^\ast \in \rad(e_3 A e_3)a_2^\ast$, which is a contradiction. 
  \item Setting $\smat{u & w a_2^\ast} = f$ (i.e., $u = (x_1x_2)^{m-1}$ and $w = e_3$), the first entry of $\alpha f \varphi$ is $\alpha (x_1x_2)^{m-1} p + \alpha x_2 r$, which implies that $g = \smat{x_1 & 0}$ cannot be written in the form $\sum_{i}\alpha_i f \varphi_i$.
\end{itemize}
Since $E$ is a $\Bbbk$-algebra of rank $2$,
we have $\dim_\Bbbk e_2 E e_1/e_2(\rad^2 E) e_1 \ge 2$ (Remark~\ref{remark:appendix}).
This shows assertion (2).
\end{proof}
\subsection{Type $\mathsf{E}_6$}
Let $Q = (Q_0, Q_1)$ be the quiver defined by the vertex set $Q_0 = \{1, 2, 3, 4, 5, 6\}$ and the arrow set
\[
Q_1 = \{ a_i \colon i \to i+1,\ a_i^\ast \colon i+1 \to i \mid 1 \le i \le 4 \} \cup \{ b \colon 3 \to 6,\ b^\ast \colon 6 \to 3 \}:
\]
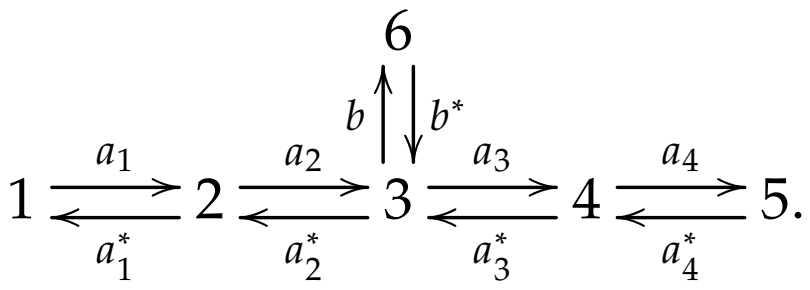
\[
\xymatrix@R=18pt{
 & & 6 \ar@<1mm>[d]^-{b^\ast} & & \\
1 \ar@<1mm>[r]^-{a_1} & 2 \ar@<1mm>[l]^-{a_1^\ast} \ar@<1mm>[r]^-{a_2} & 3 \ar@<1mm>[l]^-{a_2^\ast} \ar@<1mm>[u]^-{b} \ar@<1mm>[r]^-{a_3} & 4 \ar@<1mm>[l]^-{a_3^\ast} \ar@<1mm>[r]^-{a_4} & 5. \ar@<1mm>[l]^-{a_4^\ast}
}
\]
The preprojective algebra of type $\mathsf{E}_6$ is given by $A = \Bbbk Q / I$, where $I$ is the two-sided ideal generated by
\[
\begin{gathered}
a_1 a_1^\ast, \quad a_4^\ast a_4, \quad b^\ast b, \quad a_1^\ast a_1 - a_2 a_2^\ast, \quad a_3^\ast a_3 - a_4 a_4^\ast, \\
\text{and} \quad a_2^\ast a_2 + a_3 a_3^\ast + b b^\ast.
\end{gathered}
\]

The symmetric Cartan matrix $C = (c_{ij})_{1 \le i, j \le 6}$ is given by
\[
  C =
  \smat{
    2 & -1 & 0 & 0 & 0 & 0 \\
    -1 & 2 & -1 & 0 & 0 & 0 \\
    0 & -1 & 2 & -1 & 0 & -1 \\
    0 & 0 & -1 & 2 & -1 & 0 \\
    0 & 0 & 0 & -1 & 2 & 0 \\
    0 & 0 & -1 & 0 & 0 & 2
  }.
\]
Then $C^{-1} = (b_{ij})_{1 \le i, j \le 6}$ is given by
\[
  C^{-1} =
  \frac{1}{3}
  \smat{
    4 & 5 & 6 & 4 & 2 & 3 \\
    5 & 10 & 12 & 8 & 4 & 6 \\
    6 & 12 & 18 & 12 & 6 & 9 \\
    4 & 8 & 12 & 10 & 5 & 6 \\
    2 & 4 & 6 & 5 & 4 & 3 \\
    3 & 6 & 9 & 6 & 3 & 6
  }.
\]
For type $\mathsf{E}_6$, the Nakayama automorphism $\nu$ acts on $Q_0$ by
\[
  \nu(1) = 5, \quad \nu(2) = 4, \quad \nu(3) = 3, \quad \nu(4) = 2, \quad \nu(5) = 1, \quad \text{and} \quad \nu(6) = 6.
\]
By Proposition~\ref{prop:BBK}, the vector $\bm{v}_i = \smat{\dim_\Bbbk \Hom_A(P_1, P_i), \dots, \dim_\Bbbk \Hom_A(P_6, P_i)}$ satisfies $\bm{v}_i = (\bm{e}_i + \bm{e}_{\nu(i)}) C^{-1}$.
Denoting the $j$-th entry of $\bm{v}_i$ by $(\bm{v}_i)_j$, we obtain the following statements.
\begin{itemize}
  \item If $i \in \{1, 5\}$, then we have
  \[
    (\bm{v}_i)_j = b_{1j} + b_{5j}.
  \]
  \item If $i \in \{2, 4\}$, then we have
  \[
    (\bm{v}_i)_j = b_{2j} + b_{4j}.
  \]
  \item If $i \in \{3, 6\}$, then we have
  \[
    (\bm{v}_i)_j = 2 b_{ij}.
  \]
\end{itemize}
Therefore, the matrix $[\dim_\Bbbk e_i A e_j]_{1 \le i, j \le 6}$ is given by
\[
  [\dim_\Bbbk e_i A e_j]_{1 \le i, j \le 6} =
  \smat{
    2 & 3 & 4 & 3 & 2 & 2 \\
    3 & 6 & 8 & 6 & 3 & 4 \\
    4 & 8 & 12 & 8 & 4 & 6 \\
    3 & 6 & 8 & 6 & 3 & 4 \\
    2 & 3 & 4 & 3 & 2 & 2 \\
    2 & 4 & 6 & 4 & 2 & 4
  }.
\]
\begin{lemma}
  \label{lem:E6_e2Aei}
  \begin{enumerate}[{\upshape (1)}]
    \item Let $x=a_2^\ast a_2$ and $y=bb^\ast$.
    Then we have 
    \[e_3 A e_3= \Bbbk e_3 \oplus \Bbbk x \oplus \Bbbk y \oplus \Bbbk x^2 \oplus \Bbbk xy \oplus \Bbbk yx
    \oplus \Bbbk x^2y \oplus \Bbbk xyx \oplus \Bbbk yx^2 \oplus \Bbbk x^2yx \oplus \Bbbk xyx^2\oplus \Bbbk x^2yx^2.
    \]
    \item We have 
    \[
    e_i A e_2= 
    \begin{cases} 
      \Bbbk e_2\oplus \Bbbk a_2a_2^\ast  \oplus 
      \Bbbk a_2 y a_2^\ast  \oplus  
      \Bbbk a_2 xy a_2^\ast \oplus \Bbbk a_2yx a_2^\ast 
      \oplus  \Bbbk a_2 xyx a_2^\ast & (i=2)\\
      \Bbbk a_2^\ast  \oplus 
      \Bbbk x a_2^\ast \oplus \Bbbk y a_2^\ast  
       \oplus \Bbbk xy a_2^\ast 
       \oplus \Bbbk yx a_2^\ast 
       \oplus \Bbbk x^2y a_2^\ast 
       \oplus \Bbbk xyx a_2^\ast 
       \oplus \Bbbk x^2yx a_2^\ast  & (i=3)\\
      \Bbbk a_3^\ast a_2^\ast  
      \oplus \Bbbk a_3^\ast x a_2^\ast 
      \oplus \Bbbk a_3^\ast y a_2^\ast 
      \oplus \underset{=\Bbbk a_3^\ast yx a_2^\ast}{\underline{\Bbbk a_3^\ast xy a_2^\ast}}  
       \oplus \Bbbk a_3^\ast x^2y a_2^\ast 
       \oplus  \Bbbk a_3^\ast x^2yx a_2^\ast 
        & (i=4)\\
      \Bbbk a_4^\ast a_3^\ast a_2^\ast
      \oplus \underset{=\Bbbk a_4^\ast a_3^\ast y a_2^\ast}{\underline{\Bbbk a_4^\ast a_3^\ast x a_2^\ast}} 
       \oplus \Bbbk a_4^\ast a_3^\ast x^2y a_2^\ast 
       & (i=5)\\     
      \Bbbk b^\ast a_2^\ast  
      \oplus \Bbbk b^\ast x a_2^\ast 
      \oplus \Bbbk b^\ast xy a_2^\ast 
       \oplus \underset{= \Bbbk b^\ast xyx a_2^\ast}{\underline{\Bbbk b^\ast x^2y a_2^\ast}}  
      & (i=6)
    \end{cases} 
    \]
 
    \item We have 
    \[
    \{p\in e_i A e_2 \mid p a_2a_2^\ast =0 \}= 
    \begin{cases} 
      \Bbbk a_2a_2^\ast  \oplus \Bbbk a_2 yx a_2^\ast \oplus \Bbbk a_2 xyx a_2^\ast & (i=2)\\
      \Bbbk x a_2^\ast   
       \oplus  \Bbbk yx a_2^\ast
       \oplus  \Bbbk xyx a_2^\ast 
       \oplus  \Bbbk x^2yx a_2^\ast 
       & (i=3)\\
      \Bbbk a_3^\ast x a_2^\ast 
      \oplus\Bbbk a_3^\ast xy a_2^\ast  
      \oplus \Bbbk a_3^\ast x^2yx a_2^\ast 
        & (i=4)\\
       \Bbbk a_4^\ast a_3^\ast x a_2^\ast 
       \oplus \Bbbk a_4^\ast a_3^\ast x^2y a_2^\ast 
       & (i=5)\\     
       \Bbbk b^\ast x a_2^\ast 
       \oplus \Bbbk b^\ast xyx a_2^\ast  
      & (i=6)
    \end{cases} 
    \]
     \item We have 
    \[
    \{p\in e_i A e_2 \mid p a_1^\ast =0 \}= 
    \begin{cases} 
      \Bbbk a_2a_2^\ast  \oplus \Bbbk a_2 yx a_2^\ast \oplus \Bbbk a_2 xyx a_2^\ast & (i=2)\\
      \Bbbk x a_2^\ast   
       \oplus  \Bbbk yx a_2^\ast
       \oplus  \Bbbk xyx a_2^\ast 
       \oplus  \Bbbk x^2yx a_2^\ast 
       & (i=3)\\
      \Bbbk a_3^\ast x a_2^\ast 
      \oplus\Bbbk a_3^\ast xy a_2^\ast  
      \oplus \Bbbk a_3^\ast x^2yx a_2^\ast 
        & (i=4)\\
       \Bbbk a_4^\ast a_3^\ast x a_2^\ast  
       & (i=5)\\     
       \Bbbk b^\ast x a_2^\ast
       \oplus \Bbbk b^\ast xyx a_2^\ast  
      & (i=6)
    \end{cases} 
    \] 
  \end{enumerate}
\end{lemma}
\begin{proof}
  (1). 
  Let $z:=x+y=-a_3 a_3^\ast$.
  By the relation, $\{x,y,z\}$ generates $e_3 A e_3$ as an algebra and $x^3=y^2=z^3=0$ holds.
  Therefore, $\{x,y\}$ generates $e_3 A e_3$ and the following equation holds. 
  \[
   (\dagger)\  x^2y+xyx+yx^2+yxy=0.
  \]
  Then $(\dagger)$ induces the following equations:
  \begin{itemize}
  \item $yxy\in \Bbbk x^2y + \Bbbk xyx +\Bbbk yx^2$
  \item $xyxy=-x(x^2y+xyx+yx^2)=-x^2yx-xyx^2\in \Bbbk x^2yx + \Bbbk xyx^2$
  \item $yx^2y=-(x^2y+xyx+yxy)y=-xyxy\in \Bbbk x^2yx + \Bbbk xyx^2$ 
  \item $x^2yxy=x^2(yxy) \in \Bbbk x^2yx^2$
  \item $xyx^2y=-x(x^2y+xyx+yxy)y=-x^2 yxy\in \Bbbk x^2yx^2$
  \item $x^2yx^2y=x^2(yx^2y)=0$.
  \end{itemize}
  In particular, we have 
  \[
  e_3 A e_3 
  = \Bbbk e_3
  + \Bbbk x + \Bbbk y
  + \Bbbk x^2 + \Bbbk xy +\Bbbk yx
  + \Bbbk x^2y + \Bbbk xyx +\Bbbk yx^2
  + \Bbbk x^2yx + \Bbbk xyx^2
  + \Bbbk x^2yx^2.
  \]
  Since $\dim_\Bbbk e_3 A e_3=12$, we have the assertion (1).

  (2). 
  Assume $i=2$.
  Then we have $e_2A e_2=\Bbbk e_2 + a_2 (e_3 A e_3) a_2^\ast$.
  Since $a_2 x a_2^\ast= a_2 x^2 =  x^2 a_2^\ast =0$ and $\dim_{\Bbbk} e_2 A e_2=6$,
  the assertion follows from (1).

  Assume $i=3$.
  Then we have $e_3A e_2= (e_3 A e_3) a_2^\ast$.
  Since $x^2 a_2^\ast=  0$ and $\dim_{\Bbbk} e_3 A e_2=8$,
  the assertion follows from (1).

  Assume $i=4$.
  Then we have $e_4A e_2= a_3^\ast (e_3 A e_3) a_2^\ast$.
  Since $x^2 a_2^\ast =0$, it follows from (1) that
  \[
  e_4 A e_2 = \Bbbk a_3^\ast a_2^\ast  + 
      \Bbbk a_3^\ast x a_2^\ast + 
      \Bbbk a_3^\ast y a_2^\ast  
      +\Bbbk a_3^\ast xy a_2^\ast + \Bbbk a_3^\ast  yx a_2^\ast
      +\Bbbk a_3^\ast x^2y a_2^\ast + 
      \Bbbk a_3^\ast xyx a_2^\ast 
      +\Bbbk a_3^\ast x^2yx a_2^\ast.
  \]
  By $0=a_3^\ast z^2=a_3^\ast (x^2+xy+yx)$, we have 
  \[
  a_3^\ast xy a_2^\ast + a_3^\ast yx a_2^\ast =-a_3^\ast x^2 a_2^\ast =0.
  \]
  Furthermore, we have 
  \[
  a_3^\ast xyx a_2^\ast
  = a_3^\ast (z-y) y x a_2^\ast
  = a_3^\ast  zyx a_2^\ast
  = a_3^\ast  z(z-x)x a_2^\ast
  = a_3^\ast  z^2 x a_2^\ast-a_3^\ast  zx^2 a_2^\ast=0.
  \]
  Therefore, we have 
  \[
  e_4 A e_2 = \Bbbk a_3^\ast a_2^\ast  + 
      \Bbbk a_3^\ast x a_2^\ast + 
      \Bbbk a_3^\ast y a_2^\ast  
      +\Bbbk a_3^\ast xy a_2^\ast 
      +\Bbbk a_3^\ast x^2y a_2^\ast  
       +\Bbbk a_3^\ast x^2yx a_2^\ast.
  \]
  Then the assertion follows from $\dim_\Bbbk e_4 A e_2 =6$.

  Assume $i=5$.
  Then we have $e_5 A e_2 =a_4^\ast a_3^\ast (e_3 A e_3) a_2^\ast = a_4^\ast (e_4 A e_2)$.
  In particular, we have 
  \[
  e_5 A e_2 = \Bbbk a_4^\ast a_3^\ast a_2^\ast  + 
      \Bbbk a_4^\ast a_3^\ast x a_2^\ast + 
      \Bbbk a_4^\ast a_3^\ast y a_2^\ast  
      +\Bbbk a_4^\ast a_3^\ast xy a_2^\ast 
      +\Bbbk a_4^\ast a_3^\ast x^2y a_2^\ast + 
       \Bbbk a_4^\ast a_3^\ast x^2yx a_2^\ast.
  \]
  By $0=a_4^\ast a_3^\ast z=a_4^\ast a_3^\ast (x+y)$
  and $0=z^3=x^2y+xyx+yxy+yx^2$, we have the 
  following equalities:
  \begin{itemize}
    \item $a_4^\ast a_3^\ast x a_2^\ast + a_4^\ast a_3^\ast y a_2^\ast=0$
    \item $a_4^\ast a_3^\ast x^2yx a_2^\ast
    =-a_4^\ast a_3^\ast x(x^2y+yxy+yx^2) a_2^\ast
    =-a_4^\ast a_3^\ast xyxy a_2^\ast
    =-a_4^\ast a_3^\ast (z-y)yxy a_2^\ast
    =0$
  \end{itemize}
   Furthermore, we have 
  \[
  a_4^\ast a_3^\ast xy a_2^\ast=
  a_4^\ast a_3^\ast (z-y)y a_2^\ast=0.
  \]
  Therefore, we have 
    \[
  e_5 A e_2 = \Bbbk a_4^\ast a_3^\ast a_2^\ast  + 
      \Bbbk a_4^\ast a_3^\ast x a_2^\ast + 
       \Bbbk a_4^\ast a_3^\ast x^2y a_2^\ast.     
  \]
  Then the assertion follows from $\dim_\Bbbk e_5 A e_2 =3$.

  Assume $i=6$.
  Then we have $e_6A e_2= b^\ast (e_3 A e_3) a_2^\ast=b^\ast (e_3 A e_2)$. 
  Since $b^\ast y=0$, we have 
  \[
  e_6 A e_2 = \Bbbk b^\ast a_2^\ast  + 
      \Bbbk b^\ast x a_2^\ast 
      +\Bbbk b^\ast xy a_2^\ast  
      +\Bbbk b^\ast x^2y a_2^\ast + 
      \Bbbk b^\ast xyx a_2^\ast +
      \Bbbk b^\ast x^2yx a_2^\ast.
  \]
  By $0=z^3=x^2y+xyx+yxy+yx^2$, we have
  the following equalities: 
  \begin{itemize}
    \item $b^\ast x^2 y a_2^\ast+ b^\ast xy x a_2^\ast=-b^\ast (yxy+yx^2) a_2^\ast=0$
    \item $b^\ast x^2 y x a_2^\ast=-b^\ast (xyx+yxy+yx^2)x a_2^\ast=0$
  \end{itemize}
  Therefore, we have 
  \[
  e_6 A e_2 = \Bbbk b^\ast a_2^\ast  + 
      \Bbbk b^\ast x a_2^\ast  
      +\Bbbk b^\ast xy a_2^\ast  
      +\Bbbk b^\ast x^2y a_2^\ast.
  \]
  Then the assertion follows from $\dim_\Bbbk e_6 A e_2 =4$.

  (3).
  For $i\in \{2,3,4,5,6\}$, we define subspaces $V_i$ and $W_i$ of $e_i A e_2$ as follows:
  \[
  V_i=\begin{cases} 
      \Bbbk e_2\oplus 
      \Bbbk a_2 y a_2^\ast  \oplus  
      \Bbbk a_2 xy a_2^\ast 
       & (i=2)\\
      \Bbbk a_2^\ast  \oplus 
       \Bbbk y a_2^\ast  
       \oplus \Bbbk xy a_2^\ast  
       \oplus \Bbbk x^2y a_2^\ast  
       & (i=3)\\
      \Bbbk a_3^\ast a_2^\ast  
      \oplus \Bbbk a_3^\ast y a_2^\ast 
      % \oplus \underset{=\Bbbk a_3^\ast yx a_2^\ast}{\underline{\Bbbk a_3^\ast xy a_2^\ast}}  
       \oplus \Bbbk a_3^\ast x^2y a_2^\ast 
      %  \oplus  \Bbbk a_3^\ast x^2yx a_2^\ast 
        & (i=4)\\
      \Bbbk a_4^\ast a_3^\ast a_2^\ast
      % \oplus \underset{=\Bbbk a_4^\ast a_3^\ast y a_2^\ast}{\underline{\Bbbk a_4^\ast a_3^\ast x a_2^\ast}} 
      %  \oplus \Bbbk a_4^\ast a_3^\ast x^2y a_2^\ast 
       & (i=5)\\     
      \Bbbk b^\ast a_2^\ast \oplus \Bbbk b^\ast xy a_2^\ast 
      % + \Bbbk b^\ast x a_2^\ast 
      %  + \underset{= \Bbbk b^\ast xyx a_2^\ast}{\underline{\Bbbk b^\ast x^2y a_2^\ast}}  
      & (i=6)
    \end{cases},\ 
    W_i=
    \begin{cases} 
      \Bbbk a_2a_2^\ast  \oplus \Bbbk a_2 yx a_2^\ast \oplus \Bbbk a_2 xyx a_2^\ast & (i=2)\\
      \Bbbk x a_2^\ast   
       \oplus  \Bbbk yx a_2^\ast
       \oplus  \Bbbk xyx a_2^\ast 
       \oplus  \Bbbk x^2yx a_2^\ast 
       & (i=3)\\
      \Bbbk a_3^\ast x a_2^\ast 
      \oplus\Bbbk a_3^\ast xy a_2^\ast  
      \oplus \Bbbk a_3^\ast x^2yx a_2^\ast 
        & (i=4)\\
       \Bbbk a_4^\ast a_3^\ast x a_2^\ast 
       \oplus \Bbbk a_4^\ast a_3^\ast x^2y a_2^\ast 
       & (i=5)\\     
       \Bbbk b^\ast x a_2^\ast 
       \oplus \Bbbk b^\ast xyx a_2^\ast  
      & (i=6)
    \end{cases}
  \]
  Note that $e_i A e_2 =V_i\oplus W_i$ by (2)
  and we want to show $\{p\in e_i A e_2\mid pa_2a_2^\ast=0\}=W_i$.
  
  Since $xa_2^\ast (a_2 a_2^\ast)=x^2 a_2^\ast=0$ and 
  $a_4^\ast a_3^\ast x^2y a_2^\ast(a_2 a_2^\ast)=
  a_4^\ast a_3^\ast x^2y x a_2^\ast=0
  $ (as shown in the proof of (2)),
  we have 
  \[
  \{p\in e_i A e_2\mid pa_2a_2^\ast=0\}\supseteq W_i.
  \]
   By (2), the assignment $p\mapsto p a_2 a_2^\ast$ induces an injection
  $\iota_i:V_i \to e_i A e_2$. In particular, we have
  $V_i \cap \{p\in e_i A e_2\mid pa_2a_2^\ast=0\}=\{0\}$.
  This shows 
  \[
  \{p\in e_i A e_2\mid pa_2a_2^\ast=0\} \subseteq W_i.
  \]
  Therefore, we have the assertion (3).

   (4).
  For $i\in \{2,3,4,5,6\}$, we define subspaces $V'_i$ and $W'_i$ of $e_i A e_2$ as follows:
  \[
  V'_i=\begin{cases} 
      \Bbbk e_2\oplus 
      \Bbbk a_2 y a_2^\ast  \oplus  
      \Bbbk a_2 xy a_2^\ast 
       & (i=2)\\
      \Bbbk a_2^\ast  \oplus 
       \Bbbk y a_2^\ast  
       \oplus \Bbbk xy a_2^\ast  
       \oplus \Bbbk x^2y a_2^\ast  
       & (i=3)\\
      \Bbbk a_3^\ast a_2^\ast  
      \oplus \Bbbk a_3^\ast y a_2^\ast 
      % \oplus \underset{=\Bbbk a_3^\ast yx a_2^\ast}{\underline{\Bbbk a_3^\ast xy a_2^\ast}}  
       \oplus \Bbbk a_3^\ast x^2y a_2^\ast 
      %  \oplus  \Bbbk a_3^\ast x^2yx a_2^\ast 
        & (i=4)\\
      \Bbbk a_4^\ast a_3^\ast a_2^\ast 
      \oplus \Bbbk a_4^\ast a_3^\ast x^2 y a_2^\ast
      % \oplus \underset{=\Bbbk a_4^\ast a_3^\ast y a_2^\ast}{\underline{\Bbbk a_4^\ast a_3^\ast x a_2^\ast}} 
      %  \oplus \Bbbk a_4^\ast a_3^\ast x^2y a_2^\ast 
       & (i=5)\\     
      \Bbbk b^\ast a_2^\ast \oplus \Bbbk b^\ast xy a_2^\ast 
      % + \Bbbk b^\ast x a_2^\ast 
      %  + \underset{= \Bbbk b^\ast xyx a_2^\ast}{\underline{\Bbbk b^\ast x^2y a_2^\ast}}  
      & (i=6)
    \end{cases},\ 
    W'_i=
    \begin{cases} 
      \Bbbk a_2a_2^\ast  \oplus \Bbbk a_2 yx a_2^\ast \oplus \Bbbk a_2 xyx a_2^\ast & (i=2)\\
      \Bbbk x a_2^\ast   
       \oplus  \Bbbk yx a_2^\ast
       \oplus  \Bbbk xyx a_2^\ast 
       \oplus  \Bbbk x^2yx a_2^\ast 
       & (i=3)\\
      \Bbbk a_3^\ast x a_2^\ast 
      \oplus\Bbbk a_3^\ast xy a_2^\ast  
      \oplus \Bbbk a_3^\ast x^2yx a_2^\ast 
        & (i=4)\\
       \Bbbk a_4^\ast a_3^\ast x a_2^\ast 
       & (i=5)\\     
       \Bbbk b^\ast x a_2^\ast \oplus \Bbbk b^\ast xyx a_2^\ast 
      & (i=6)
    \end{cases}
  \]
  Note that $e_i A e_2 =V'_i\oplus W'_i$ by (2)
  and we want to show $\{p\in e_i A e_2\mid pa_1^\ast=0\}=W'_i$.
  
  Since $xa_2^\ast a_1^\ast=a_2^\ast a_1^\ast a_1 a_1^\ast=0$ 
  we have 
  \[
  \{p\in e_i A e_2\mid pa_1^\ast=0\}\supseteq W'_i.
  \]
  Since $e_i A e_1=(e_i A e_2)a_1^\ast$ and $\dim_\Bbbk V'_i=\dim_{\Bbbk} e_i A e_1$,
  the assignment $p\mapsto p a_1^\ast$ induces an isomorphism
  $\iota_i':V_i'\to e_i A e_1$.
  In particular, we have
  $V'_i \cap \{p\in e_i A e_2\mid pa_1^\ast=0\}=\{0\}$.
  This shows 
  \[
  \{p\in e_i A e_2\mid pa_1^\ast=0\} \subseteq W'_i.
  \]
  Therefore, we have the assertion (4).
\end{proof}
Set $M := P_2 \oplus P_3 \oplus \cdots \oplus P_6$. Starting from $T_0 := A = P_1 \oplus M$, we consider the sequence of irreducible left mutations
\[
A = T_0 \to T_1 \to T_2 \to T_3 \to \cdots
\]
obtained by successively mutating at the unique indecomposable direct summand not belonging to $\add M$. Namely, we inductively set $T_k = X_k \oplus M$ ($k \ge 0$) with $X_0 = P_1$ and $T_{k} = \mu_{X_{k-1}}(T_{k-1})$ for $k \ge 1$.

\begin{proposition}
Let $T_k = X_k \oplus M$ be as above. Then the following assertions hold.
\begin{enumerate}[{\upshape (1)}]
  \item $T_3 = X_3 \oplus M$, where $X_3$ is the $4$-term complex
  \[
  X_3 = \complex{\smat{a_2 a_2^\ast \\ p},\, a_2 a_2^\ast,\, a_1^\ast}
  = \left[ P_1 \xrightarrow{a_1^\ast} P_2 \xrightarrow{a_2 a_2^\ast} P_2 \xrightarrow{\smat{a_2 a_2^\ast \\ p}} P_2 \oplus P_5 \right],
  \]
  where $p = a_4^\ast a_3^\ast a_2^\ast a_2a_2^\ast a_2 b b^\ast a_2^\ast$.
  \item The endomorphism algebra $\End_{\Kb(\proj A)}(X_3 \oplus P_2)$ contains the Kronecker algebra as a factor algebra.
\end{enumerate}
\end{proposition}
\begin{proof}
(1) By definition, we have $X_1=[P_1\xrightarrow{a_1^{\ast}} P_2]$.
By Lemma~\ref{lem:E6_e2Aei} (4), we have $\{q\in e_i A e_2\mid q a_1^\ast=0\}= 
e_i A a_2 a_2^\ast$. Therefore, $X_2=[P_1\xrightarrow{a_1^{\ast}} P_2\xrightarrow{a_2 a_2^\ast} P_2]$.
By Lemma~\ref{lem:E6_e2Aei} (3), we have $\{q\in e_i A e_2\mid q a_2a_2^\ast=0\}= 
e_i A a_2 a_2^\ast + e_i A p$. 
Note that $p\not\in e_5 A (a_2a_2^\ast)$. Indeed,
if $p\in e_5 A (a_2 a_2^\ast)$, then $pa_1^\ast=0$. This is a contradiction. 
Therefore, we have 
\[
X_3 = \complex{\smat{a_2 a_2^\ast \\ p},\, a_2 a_2^\ast,\, a_1^\ast}
  = \left[ P_1 \xrightarrow{a_1^\ast} P_2 \xrightarrow{a_2 a_2^\ast} P_2 \xrightarrow{\smat{a_2 a_2^\ast \\ p}} P_2 \oplus P_5 \right].
\]

(2) Let $E=\End_{\Kb(\proj A)}(X_3\oplus P_2)$, $e_{1} := [X_3\oplus P_2 \xrightarrow{p_{1}} X_3 \xrightarrow{i_1} X_3\oplus P_2]$
and $e_{2} := [X_3\oplus P_2 \xrightarrow{p_{2}} P_2 \xrightarrow{i_2} X_3\oplus P_2]$,
where $p_{\bullet}$ is the canonical projection and $i_{\bullet}$ is the canonical injection.
We identify $e_1 E e_2$ with 
$\Hom_{\Kb(\proj A)}(P_2,X_3)$.

For a morphism $P_2 \to X_3$ in $\Kb(\proj A)$ 
whose $0$-th term is given by 
$\smat{u \\ v} \colon P_2 \to P_2 \oplus P_5$, 
we also denote it simply by $\smat{u \\ v}$.

Define $f,g\in e_1 E e_2=\Hom_{\Kb(\proj A)}(P_2,X_3)$
by $f:=\smat{e_2 \\ 0}$ and $g:=\smat{0 \\ a_4^\ast a_3^\ast a_2^\ast}$.
Note that $f$ is irreducible in $\add(X_3 \oplus P_2)$.
Suppose that $g$ is contained in the two-sided ideal of $E$
generated by $f$.
Then we can write 
\[
g=\sum_{i} \varphi_i f \lambda_i,
\]  
where $\varphi_i\in \End_{\Kb(\proj A)}(X_3)$ and $\lambda_i\in \End_{\Kb(\proj A)}(P_2)=e_2 A e_2$ for each $i$.
We denote by 
$\smat{ \alpha_i & \beta_i\\ \gamma_i & \delta_i}\in \smat{e_2 A e_2 & e_2 A e_5\\e_5 A e_2 & e_5 A e_5}$ 
the $0$-th term of $\varphi_i$
and by $\epsilon_i$ the $(-1)$-st term of $\varphi_i$.
Then (since $P_2$ is concentrated in degree $0$ and any null-homotopic morphism $P_2 \to X_3$ is of the form $\smat{a_2 a_2^\ast h \\ p h}$ for some $h \in e_2 A e_2$) we have 
\begin{enumerate}[{\upshape (i)}]
  \item $\smat{a_2 a_2^\ast \epsilon_i\\ p \epsilon_i}= \smat{\alpha_ia_2 a_2^\ast +\beta_i p\\\gamma_i a_2 a_2^\ast + \delta_i p}$,
  \item $\smat{0 \\ a_4^\ast a_3^\ast a_2^\ast}=\sum_i\smat{ \alpha_i & \beta_i\\ \gamma_i & \delta_i}\smat{e_2 \\ 0} \lambda_i + \smat{a_2 a_2^\ast h \\ p h}=\sum_{i} \smat{\alpha_i \lambda_i\\ \gamma_i\lambda_i} + \smat{a_2 a_2^\ast h \\ p h}$ for some $h \in e_2 A e_2$.
\end{enumerate}
Since $\gamma_i\in e_5 A e_2=a_4^\ast a_3^\ast a_2^\ast (e_2 A e_2)$, we can write 
$\gamma_i=a_4^\ast a_3^\ast a_2^\ast \gamma_i'$ ($\gamma_i'\in e_2 A e_2$).
By (ii), there exists $i$ such that $\gamma'_i\not \in \rad(e_2 A e_2)$.
This contradicts (i) (by comparing the coefficients of $a_4^\ast a_3^\ast a_2^\ast a_2 a_2^\ast$ in the second entry).
Therefore, we have $g\not\in \langle f\rangle$.
Since $E$ is a $\Bbbk$-algebra of rank $2$,
we have $\dim_\Bbbk e_1 E e_2/e_1(\rad^2 E) e_2 \ge 2$ (Remark~\ref{remark:appendix}).
This shows assertion (2).
\end{proof}

\end{document}